\documentclass[10pt]{article}
\usepackage{amsfonts}
\usepackage{authblk}
\usepackage{microtype}
\usepackage{amsmath,amssymb,amsthm,amsfonts,enumerate}
\usepackage{graphicx}
\usepackage{float}
\usepackage[scriptsize,nooneline]{subfigure}
\usepackage{indentfirst}
\usepackage{cite}
\usepackage{color}
\usepackage{mathrsfs}
\usepackage{epstopdf}
\usepackage{setspace}
\usepackage[labelfont=footnotesize,font=footnotesize]{caption}
\usepackage[colorlinks=true, pdfstartview=FitV, linkcolor=blue, citecolor=blue, urlcolor=blue, backref=page]{hyperref}
\usepackage{esint} 
\numberwithin{equation}{section}
\allowdisplaybreaks[3]
\newtheorem{theorem}{Theorem}[section]
\newtheorem{lemma}{Lemma}[section]
\newtheorem{definition}{Definition}[section]

\newtheorem{remark}{Remark}[section]
\newtheorem{corollary}{Corollary}[section]
\def\geq{\geqslant}\def\leq{\leqslant}

\begin{document}
	
\title{\bf Bounded Oscillatory Operators and Their Commutators on Abstract Grand Morrey Spaces and Applications}
\author[1]{Wei Wang}
\author[1]{Fate Shan}
\author[2]{Yichun Zhao}

\author{Jiang Zhou \thanks{Corresponding author E-mail: zhoujiang@xju.edu.cn. The first author was supported by the Research Innovation Program for Postgraduates of Xinjiang Uygur Autonomous Region (No. XJ2026G070). The corresponding author gratefully acknowledges support from the National Natural Science Foundation of China (No.12461021).}}
\affil[1]{College of Mathematics and System Sciences, Xinjiang University, Urumqi 830046, PR China.}
\affil[2]{School of Mathematics and Statistics, Yili Normal University, Yining 835000, PR China.}
\renewcommand*{\Affilfont}{\small\it} 
\renewcommand\Authands{ and } 
\date{} 
\maketitle
\baselineskip 15pt

\begin{abstract}
	
	We introduce abstract Grand Morrey spaces and their predual spaces on measure spaces equipped with a ball-basis. We study bounded oscillation operators and their commutators in this setting. We also prove an interpolation theorem and establish sparse domination and norm inequalities for these operators and their commutators. As applications, we show that the class of bounded oscillation operators includes the Hardy-Littlewood maximal operator, maximally modulated operators, and Calder\'on-Zygmund operators on spaces of homogeneous type, and derive the corresponding norm estimates.
	
	

\end{abstract}

\section{Introduction}

Grand Morrey spaces combine the local regularity features of Morrey spaces \cite{Morrey1938Solutions} with the refined integrability properties of Grand Lebesgue spaces \cite{Iwaniec1992Jacobian}, providing a natural framework for studying operators near critical integrability exponents. Consequently, the boundedness of classical harmonic analysis operators on Grand Morrey spaces has attracted considerable attention. In 2009, Meskhi \cite{Meskhi2009Maximal,Meskhi2011Maximal} introduced Grand Morrey spaces and established the boundedness of maximal operators and Calder\'on-Zygmund singular integral operators. In 2013, Rafeiro \cite{Rafeiro2013Boundedness} investigated the boundedness of Calder\'on-Zygmund operators on generalized Grand Morrey spaces, while Kokilashvili \cite{Kokilashvili2013Commutators} further established the boundedness of their commutators. In 2017, Kokilashvili  \cite{Kokilashvili2017WeightedGrand,Kokilashvili2019Commutators} obtained boundedness results for sublinear operators and their commutators on weighted Grand Morrey spaces. Further results on operators and their commutators on Grand Morrey spaces can be found in \cite{Zheng2015Boundedness,Kokilashvili2023Harmonic,Lu2025Bilinear}.

Beyond the boundedness of operators and their commutators, preduality and interpolation are also important components of the theory of Grand Morrey spaces. In 2017, Liu \cite{Liu2017Interpolation} employed block functions and the Gagliardo-Peetre method to investigate interpolation and preduality for generalized Grand Morrey spaces. In 2023, Meskhi \cite{Meskhi2023Duality} studied preduality and interpolation for weighted Grand Morrey spaces. Subsequently, they further developed the predual theory and Calder\'on constructions for these spaces and provided related applications \cite{Meskhi2024Predual}. For other results concerning the duality theory of Grand Morrey spaces, see \cite{Ho2023Grand,Sawano2020Predual}.

Sparse domination controls complicated singular integral operators by positive sparse operators with a simple structure and has become an important tool in modern harmonic analysis for obtaining quantitative weighted estimates. In 2012, Hyt\"onen \cite{hytonen2012sharp} resolved the celebrated \(A_2\) conjecture, providing a foundation for quantitative norm estimates for Calder\'on-Zygmund operators. The following year, Lerner \cite{lerner2013sharp} simplified the proof using a local mean oscillation decomposition and reduced norm estimates for Calder\'on-Zygmund singular integral operators to those for positive dyadic sparse operators \cite{lerner2013estimate}. Subsequently, Conde-Alonso \cite{conde2016pointwise} established pointwise domination for positive dyadic shifts. In 2015, Lacey \cite{lacey2017elementary} gave an elementary proof of pointwise sparse domination based on weak-type estimates and a recursive stopping-time argument. He also extended the method to martingale transforms, broadening its range of applications. Lerner \cite{lerner2016pointwise} subsequently provided a simpler proof of pointwise sparse domination for Calder\'on-Zygmund operators and extended the method to a class of nonsingular operators . These developments provide an effective approach to establishing operator norm estimates on various function spaces through sparse operators.

The preceding developments in Grand Morrey spaces and sparse domination have largely taken place in Euclidean spaces, quasi-metric spaces, or spaces of homogeneous type, where the local structure is typically described by Euclidean balls, cubes, or metric balls. However, the key properties underlying local averages, covering decompositions, and sparse domination can be extracted from these specific geometric structures. In 2019, Karagulyan \cite{Karagulyan2019abstract} introduced the notions of a ball-basis and a bounded oscillation operator ($\mathcal{BO}$ operator) on a general measure space. A ball-basis captures common properties of Euclidean balls, metric balls in spaces of homogeneous type, and suitable families of sets arising from martingale bases, thereby providing an abstract framework for local analysis that does not rely on a Euclidean distance or a standard dyadic structure. Within this framework, Karagulyan characterized the oscillation of operators on ball-basis through localization and connectivity conditions and combined these conditions with weak-type estimates to establish pointwise sparse domination and corresponding norm estimates for $\mathcal{BO}$ operators. This theory encompasses Hardy-Littlewood maximal operators, suitable maximally modulated operators, Calder\'on-Zygmund operators on spaces of homogeneous type, and martingale transforms, providing a foundation for studying operator boundedness on different function spaces within a unified framework.

In recent years, the theory of operators and function spaces in the ball-basis setting has developed further. Cao \cite{Cao2024multilinear} extended the theory of $\mathcal{BO}$ operators to the Banach-valued multilinear setting and established pointwise sparse domination for these operators and their commutators. Concerning function spaces, Zhou \cite{zhou2025Orlicz} studied generalized Orlicz spaces on abstract measure spaces equipped with a ball-basis and obtained boundedness results for $\mathcal{BO}$ operators through extrapolation. Shan \cite{Shan2026Morrey} introduced Morrey spaces on abstract measure spaces, established their preduality and interpolation theory, and obtained norm estimates for $\mathcal{BO}$ operators. Li \cite{Li2026WeightedMorrey} further extended these studies to abstract weighted Morrey spaces, while Wang \cite{Wang2026variable} investigated weighted variable exponent Lebesgue spaces and $\mathcal{BO}$ operators. In addition, Karagulyan \cite{Karagulyan2026BMO,Karagulyan2026oscillation} established boundedness from BMO to BLO for maximal operators with kernels, as well as boundedness on BMO for $\mathcal{BO}$ operators.

Although several classes of function spaces and associated operator theories have been developed on abstract measure spaces equipped with a ball-basis, the relationship between the structure of Grand Morrey spaces and $\mathcal{BO}$ operators requires further investigation. The present work is motivated by the following three considerations.

\begin{itemize}
	\item  The Grand Morrey norm combines local Morrey control with a supremum over an exponent perturbation parameter. Thus, Morrey space estimates at fixed exponents do not by themselves yield boundedness on Grand Morrey spaces; the dependence of the constants on the perturbation parameter must also be controlled. Moreover, the construction of the corresponding predual block space must be adapted to the Grand Morrey norm, with the block normalization incorporating both the local measure factor and the exponent perturbation factor.
	
	\item The general ball-basis framework does not rely on a Euclidean metric or a standard dyadic decomposition. It is therefore necessary to use the covering and enlargement properties of the ball-basis to establish suitable block decompositions and sparse operator estimates, and then to convert pointwise sparse domination into norm estimates on Grand Morrey spaces through the predual pairing.
	
	\item Commutators of $\mathcal{BO}$ operators involve both the local oscillation of the operator and the mean oscillation of the symbol. In addition to controlling the operator itself, one must therefore estimate the additional oscillation terms arising from the symbol in the sparse expressions for commutators and control the dependence of these estimates on the exponent perturbation parameter.
	
\end{itemize}

Motivated by these considerations, we study Grand Morrey spaces, bounded oscillation operators, and their commutators on abstract measure spaces equipped with a ball-basis. Our main contributions are as follows.

\begin{itemize}
	\item We introduce abstract Grand Morrey spaces and the corresponding block spaces. Through the integral pairing, we prove that the continuous dual of the block space is isometrically isomorphic to the Grand Morrey space, thereby establishing the predual relationship, and develop the corresponding interpolation theory. Combining maximal operator estimates with the block-space pairing, we further establish the boundedness of sparse operators on abstract Grand Morrey spaces, providing a foundation for subsequent norm estimates for operators and their commutators.
	
	\item We establish pointwise sparse domination for $\mathcal{BO}$ operators, with the domination constant controlled by the quantity \(\mathscr C_G(T)\), which combines the localization, connectivity, and weak-type constants (Theorem \(\ref{t1.1}\)). Together with the sparse operator estimates, this yields norm inequalities for $\mathcal{BO}$ operators on abstract Grand Morrey spaces (Theorem \(\ref{t1.2}\)). When the ball-basis satisfies the Besicovitch condition, we further obtain an estimate with explicit dependence on the sparsity parameter and the covering constant through the factor \(\eta^{-1}N_0^{1/\xi}\) (Theorem \(\ref{t1.3}\)).
	
	\item For symbols \(b\in\mathrm{osc}_{\exp L}(X,\mu)\), we establish pointwise sparse domination for commutators (Theorem \(\ref{t1.1}\)). By estimating the additional oscillation terms in the sparse expressions, we prove the boundedness of commutators on abstract Grand Morrey spaces, with their operator norms controlled by \(\mathscr C_G(T)\|b\|_{\mathrm{osc}_{\exp L}(X,\mu)}\) (Theorem \(\ref{t1.4}\)).
	
	\item We apply the abstract results to Hardy-Littlewood maximal operators, maximally modulated operators, and Calder\'on-Zygmund operators on spaces of homogeneous type. Under suitable assumptions, we obtain norm estimates for these operators on Grand Morrey spaces, demonstrating the applicability of the framework to different classes of operators.
\end{itemize}

Our main results are stated as follows.

\begin{theorem}\label{t1.1}
	Suppose that $(X,\mu)$ is equipped with a ball-basis \(\mathfrak{B}\) and satisfies \(\mu(X)<\infty\). Assume that $r\in[1,\infty),  0\leq\lambda<1, \theta \geq 0, 1\leq\xi<r$ and that $T$ is a
	$\mathcal{BO}$ operator associated with $\mathfrak{B}$. Suppose further
	that
	$
	T:
	M^{r,\lambda}_{\theta,\xi}(X,\mu)
	\longrightarrow
	WM^{r,\lambda}_{\theta,\xi}(X,\mu)
	$
	is bounded. Then, given
	$f\in M^{r,\lambda}_{\theta,\xi}(X,\mu)$ and
	$B\in\mathfrak{B}$, one can find two $\frac{1}{2\mathcal{C}^3_0}$-sparse collections
	$\mathcal{S}^{(1)}$ and $\mathcal{S}^{(2)}$ such that, with
	$
	\mathcal{S}
	:=
	\mathcal{S}^{(1)}\cup\mathcal{S}^{(2)},
	$
	the pointwise estimate
	\begin{align}\label{1.1}
		|Tf(x)|
		\lesssim
		\mathscr{C}_G(T)
		\mathcal{A}_{\mathcal{S},r}f(x)
	\end{align}
	holds for almost every $x\in B$.
	
	In addition, if
	$b\in\mathrm{osc}_{\exp L}(X,\mu)$, then the commutator $[T,b]$
	admits the estimate
	\begin{align}\label{1.2}
		|[T,b]f(x)|
		\lesssim
		\mathscr{C}_G(T)
		\mathcal{A}_{\mathcal{S},b,r}f(x)
	\end{align}
	for almost every $x\in B$. The quantity $\mathscr C_G(T)$ is defined by
	\begin{equation*}
		\mathscr C_G(T)
		:=
		\sup_{0<\varepsilon<r-\xi}
		\left(
		\mathscr C_1^{(\varepsilon)}(T)
		+
		\mathscr C_2^{(\varepsilon)}(T)
		+
		\|T\|_{L^{s_\varepsilon}(X,\mu)
			\to L^{s_\varepsilon,\infty}(X,\mu)}
		\right).
	\end{equation*}
\end{theorem}

\begin{theorem}\label{t1.2}
	Suppose that $(X,\mu)$ is equipped with a ball-basis \(\mathfrak{B}\) and satisfies \(\mu(X)<\infty\). Assume that $r\in[1,\infty), 0\leq\lambda<1, \theta \geq 0, 1\leq\xi<r$ and that $T$ is a
	$\mathcal{BO}$ operator associated with $\mathfrak{B}$. Suppose, in
	addition, that
	$
	T:
	M^{r,\lambda}_{\theta,\xi}(X,\mu)
	\longrightarrow
	WM^{r,\lambda}_{\theta,\xi}(X,\mu)
	$
	is bounded. Then
	\begin{align}
		\|T\|_{
			M^{r,\lambda}_{\theta,\xi}(X,\mu)
			\to
			M^{r,\lambda}_{\theta,\xi}(X,\mu)}
		\lesssim
		\mathscr C_G(T)\,
		\widehat{\mathcal{C}}_{p,\xi,\lambda}.
	\end{align}
	whereas $\widehat{\mathcal{C}}_{p,\xi,\lambda}$ is the constant
	introduced in \eqref{e6.5.3}.
\end{theorem}

\begin{theorem}\label{t1.3}
	Suppose that $(X,\mu)$ is equipped with a ball-basis \(\mathfrak{B}\) and satisfies \(\mu(X)<\infty\),
	$\mathfrak{B}$ satisfying the Besicovitch condition. Assume that
	$r\in[1,\infty), 0\leq\lambda<1, \theta \geq 0, 1\leq\xi<r$ and that $T$ is a $\mathcal{BO}$ operator associated
	with $\mathfrak{B}$. If
	$
	T:
	M^{r,\lambda}_{\theta,\xi}(X,\mu)
	\longrightarrow
	WM^{r,\lambda}_{\theta,\xi}(X,\mu)
	$
	is bounded, then
	\begin{align}
		\|T\|_{
			M^{r,\lambda}_{\theta,\xi}(X,\mu)
			\to
			M^{r,\lambda}_{\theta,\xi}(X,\mu)}
		\lesssim
		\mathscr C_G(T)\,
		\eta^{-1}N_0^{1/\xi}
		\mathcal{C}_{p,\xi,\lambda}^{3}.
	\end{align}
	Here, $\mathcal{C}_{p,\xi,\lambda}^{3}$ denotes the constant
	introduced in \eqref{c2}.
\end{theorem}

\begin{theorem}\label{t1.4}
	Suppose that $(X,\mu)$ is equipped with a ball-basis \(\mathfrak{B}\) and satisfies \(\mu(X)<\infty\).  Assume that
	$r\in[1,\infty), 0\leq\lambda<1, \theta \geq 0, 1\leq\xi<r$ and that $T$ is a $\mathcal{BO}$ operator associated
	with $\mathfrak{B}$. Suppose that there exists
	$r\in[1,\infty)$ such that
	$
	T:
	M^{r,\lambda}_{\theta,\xi}(X,\mu)
	\longrightarrow
	WM^{r,\lambda}_{\theta,\xi}(X,\mu)
	$
	is bounded. Then, for each
	$b\in\mathrm{osc}_{\exp L}(X,\mu)$, the corresponding commutator
	$[T,b]$ is bounded on $M^{r,\lambda}_{\theta,\xi}(X,\mu)$ and obeys
	\begin{align}
		\|[T,b]\|_{
			M^{r,\lambda}_{\theta,\xi}(X,\mu)
			\to
			M^{r,\lambda}_{\theta,\xi}(X,\mu)}
		\lesssim
		\mathscr C_G(T)\,
		\|b\|_{\mathrm{osc}_{\exp L}}.
	\end{align}
\end{theorem}

The main contents of this paper are summarized as follows.

First, we define a class of abstract Grand Morrey spaces on a measure space $(X,\mathfrak{M},\mu)$ equipped with a ball-basis $\mathfrak{B}$. We investigate their completeness and other basic properties and introduce the corresponding block spaces. Using block decompositions and integral pairings, we establish the preduality relation between the abstract Grand Morrey spaces and their block spaces.

Next, we prove an interpolation theorem for abstract Grand Morrey spaces. This theorem transfers uniform estimates on a family of classical Morrey-type spaces to estimates in the Grand Morrey norm, providing a foundation for studying the boundedness and norm estimates of $\mathcal{BO}$ operators.

We then investigate sparse operators associated with an abstract ball-basis and establish norm inequalities on Grand Morrey spaces and the corresponding block spaces. Building on these results, we use the covering structure of the ball-basis and the local oscillation properties of $\mathcal{BO}$ operators to obtain pointwise sparse domination for these operators and their commutators. Combining block spaces preduality with sparse operator estimates, we further establish the boundedness of $\mathcal{BO}$ operators and their commutators on abstract Grand Morrey spaces and derive the corresponding norm inequalities.

Finally, we verify that Hardy-Littlewood maximal operators and maximally modulated operators on abstract measure spaces satisfy the bounded oscillation conditions imposed in this paper. We also show that Calder\'on-Zygmund operators satisfying suitable kernel conditions on spaces of homogeneous type belong to the class of $\mathcal{BO}$ operators considered here. Consequently, our abstract results yield, within a unified framework, norm estimates and boundedness results for these operators and their commutators on Grand Morrey spaces.

\section{Preliminaries}
We introduce the theory of Grand Morrey spaces over abstract measure spaces, together with their associated ball-basis.

\subsection{Abstract measure Grand Morrey space}

\begin{definition}{\rm\cite{Karagulyan2019abstract}}\label{D2.1}
	Consider a measure space $(X,\mathfrak{M},\mu)$, where
	$\mathfrak{M}$ is a $\sigma$-algebra of subsets of $X$.
	A collection $\mathfrak{B}\subseteq\mathfrak{M}$ will be referred to
	as a ball-basis if the following properties are fulfilled:
	\begin{enumerate}[($B_1$)]
		\item Every $B\in\mathfrak{B}$ has finite positive measure; namely,
		\[
		0<\mu(B)<\infty.
		\]
		
		\item Given arbitrary $x,y\in X$, one can find
		$B\in\mathfrak{B}$ containing both points:
		\[
		\{x,y\}\subseteq B.
		\]
		
		\item Given $E\in\mathfrak{M}$ and $\varepsilon>0$, there is an
		at most countable collection
		$\{B_k\}_{k}\subseteq\mathfrak{B}$ for which
		\[
		\mu\!\left(
		E\triangle\bigcup_k B_k
		\right)<\varepsilon.
		\]
		
		\item Associated with each $B\in\mathfrak{B}$ is a ball
		$B^{[1]}\in\mathfrak{B}$ such that every
		$A\in\mathfrak{B}$ satisfying
		\[
		\bigcup_{\substack{
				A\in\mathfrak{B}\\
				A\cap B\neq\varnothing\\
				\mu(A)\leq2\mu(B)	}}
		A	\subseteq	B^{[1]}, \quad \text{and} \quad A \subset B \implies A^{[1]} \subset B^{[1]}.
		\]
		Moreover,
		\[
		\mu(B^{[1]})
		\leq
		\mathcal{C}_0\,\mu(B),
		\]
		where $\mathcal{C}_0>0$ is independent of the choice of $B$.
		The ball $B^{[1]}$ will be called a hull of $B$.
	\end{enumerate}
	When no confusion can arise, we abbreviate
	$(X,\mathfrak{M},\mu)$ to $(X,\mu)$.
\end{definition}

\begin{remark}
	The ball-basis $\mathfrak{B}$ will be said to be separable provided that,
	for every subcollection $\mathcal{G}\subseteq \mathfrak{B}$, possibly
	uncountable, the set
	\[
	\bigcup_{B\in\mathcal{G}} B
	\]
	is measurable. In particular, this assumption guarantees that the
	maximal operator generated by $\mathfrak{B}$ is measurable. In what
	follows, separability of the ball-basis will always be assumed.
\end{remark}

\begin{remark}
	A standard example of a ball-basis is given by the collection
	\[
	\mathfrak{B}
	=
	\{B(x,r):x\in\mathbb{R}^{n},\ r>0\}
	\]
	of all Euclidean balls in $\mathbb{R}^{n}$. Further examples of
	ball-bases can be found in \cite{Cao2024multilinear}.
\end{remark}

\begin{remark}
	Let $N_0$ be a positive integer. We say that the ball-basis
	$\mathfrak{B}$ has the Besicovitch property with multiplicity at most
	$N_0$ if the following holds: given an arbitrary subcollection
	$\mathcal{G}\subseteq\mathfrak{B}$, one can select a subcollection
	$\mathcal{G}'\subseteq\mathcal{G}$ satisfying
	\[
	\bigcup_{B\in\mathcal{G}'} B
	=
	\bigcup_{B\in\mathcal{G}} B,
	\]
	while its covering multiplicity is uniformly bounded by $N_0$, namely,
	\[
	\sup_{x\in X}
	\sum_{B\in\mathcal{G}'}\mathbf{I}_B(x)
	\leq N_0.
	\]
	Here $\mathbf{I}_B$ denotes the characteristic function of $B$, that is,
	\[
	\mathbf{I}_B(x)
	=
	\begin{cases}
		1, & x\in B,\\
		0, & x\notin B.
	\end{cases}
	\]
\end{remark}

We next formulate the Grand Morrey spaces in the framework of an abstract
measure space carrying a ball-basis $\mathfrak{B}$.

Consider a measure space $(X,\mathfrak{M},\mu)$, and write
$\mathcal{M}(X,\mu)$ for the space of measurable functions defined on $X$.
Let $\mathcal{S}(X,\mu)$ be a linear subspace of $\mathcal{M}(X,\mu)$.
A mapping
$
T:\mathcal{S}(X,\mu)\longrightarrow\mathcal{M}(X,\mu)
$
is said to be sublinear provided that, for arbitrary
$f,g\in\mathcal{S}(X,\mu)$ and $a\in\mathbb{R}$,
\[
|T(af)(x)|
=
|a|\,|Tf(x)|
\]
and
\[
|T(f+g)(x)|
\leq
|Tf(x)|+|Tg(x)|
\]
hold for almost every $x\in X$.

Throughout this paper, all function spaces consist of measurable functions identified up to equality almost everywhere. We assume that the operators under consideration are well defined on these equivalence classes and map their respective domains into $\mathcal{M}(X,\mu)$. We also assume that all auxiliary maximal expressions appearing in the proofs are measurable. Thus, all distribution functions are defined with respect to $\mu$, and no additional measurable-envelope construction is needed.

For a measurable function $f$, define its distribution function by
\[
\mu_f(\alpha)
:=
\mu\bigl(\{x\in X:|f(x)|>\alpha\}\bigr),
\qquad \alpha\geq 0.
\]
For $0<p<\infty$, the Lebesgue functional is given by
\[
\|f\|_{L^p(X,\mu)}
:=
\left(\int_X |f(x)|^p\,d\mu(x)\right)^{1/p}.
\]
By the layer-cake representation and Tonelli's theorem,
\begin{align*}
	\|f\|_{L^p(X,\mu)}^p
	&=
	\int_X
	\left(\int_0^{|f(x)|}p\,\alpha^{p-1}\,d\alpha\right)
	d\mu(x)\\
	&=
	\int_0^\infty
	p\,\alpha^{p-1}
	\mu\bigl(\{x\in X:|f(x)|>\alpha\}\bigr)
	\,d\alpha\\
	&=
	\int_0^\infty
	p\,\alpha^{p-1}\mu_f(\alpha)\,d\alpha.
\end{align*}
The weak Lebesgue quasi-norm is defined by
\[
\|f\|_{L^{p,\infty}(X,\mu)}
:=
\sup_{\alpha>0}
\alpha\,\mu_f(\alpha)^{1/p}.
\]
Accordingly, we set
\[
L^p(X,\mu)
:=
\left\{
f\in\mathcal{M}(X,\mu):
\|f\|_{L^p(X,\mu)}<\infty
\right\}
\]
and
\[
L^{p,\infty}(X,\mu)
:=
\left\{
f\in\mathcal{M}(X,\mu):
\|f\|_{L^{p,\infty}(X,\mu)}<\infty
\right\}.
\]
The functional $\|\cdot\|_{L^p(X,\mu)}$ is a norm for $1\leq p<\infty$ and a quasi-norm for $0<p<1$.

For each ball $B\in\mathfrak{B}$, the corresponding local functionals are
\[
\|f\|_{L^p(B)}
:=
\left(\int_B |f(x)|^p\,d\mu(x)\right)^{1/p}
\]
and
\[
\|f\|_{L^{p,\infty}(B)}
:=
\sup_{\alpha>0}
\alpha\,
\mu\bigl(\{x\in B:|f(x)|>\alpha\}\bigr)^{1/p}.
\]
Using these local functionals, we now define Grand Morrey spaces and their weak counterparts associated with the ball-basis $\mathfrak{B}$.

\begin{definition}[Grand Morrey space]
	Suppose that $(X,\mu)$ is equipped with a ball-basis \(\mathfrak{B}\) and satisfies \(\mu(X)<\infty\). Assume that
	$
	1<r<\infty, 0<\lambda<1, \theta\geq 0, 1\leq\xi<r.
	$
	The Grand Morrey space $M^{r,\lambda}_{\theta,\xi}(X,\mu)$
	is defined by
	\[
	M^{r,\lambda}_{\theta,\xi}(X,\mu)
	:=
	\left\{
	f\in\mathcal{M}(X,\mu):
	\|f\|_{M^{r,\lambda}_{\theta,\xi}(X,\mu)}<\infty
	\right\},
	\]
	where
	\[
	\|f\|_{M^{r,\lambda}_{\theta,\xi}(X,\mu)}
	:=
	\sup_{0<\varepsilon<r-\xi}
	\varepsilon^{\frac{\theta}{r-\varepsilon}}
	\sup_{B\in\mathfrak{B}}
	\left(
	\frac{1}{\mu(B)^\lambda}
	\int_B |f(x)|^{r-\varepsilon}\,d\mu(x)
	\right)^{\frac{1}{r-\varepsilon}}.
	\]
	Functions that agree almost everywhere are identified.
\end{definition}

\begin{definition}[Weak Grand Morrey space]
	Suppose that $(X,\mu)$ is equipped with a ball-basis \(\mathfrak{B}\) and satisfies \(\mu(X)<\infty\). Assume that
	$
	1<r<\infty, 0<\lambda<1, \theta\geq 0, 1\leq\xi<r,
	$
	the weak Grand Morrey space
	$WM^{r,\lambda}_{\theta,\xi}(X,\mu)$ is defined by
	\[
	WM^{r,\lambda}_{\theta,\xi}(X,\mu)
	:=
	\left\{
	f\in\mathcal{M}(X,\mu):
	\|f\|_{WM^{r,\lambda}_{\theta,\xi}(X,\mu)}<\infty
	\right\},
	\]
	where the quasi-norm is given by
	\begin{align*}
		\|f\|_{WM^{r,\lambda}_{\theta,\xi}(X,\mu)}
		&:=
		\sup_{0<\varepsilon<r-\xi}
		\varepsilon^{\frac{\theta}{r-\varepsilon}}
		\sup_{B\in\mathfrak{B}}
		\frac{
			\|f\|_{L^{r-\varepsilon,\infty}(B)}
		}{
			\mu(B)^{\frac{\lambda}{r-\varepsilon}}
		}
		\\
		&=
		\sup_{0<\varepsilon<r-\xi}
		\sup_{B\in\mathfrak{B}}
		\sup_{t>0}
		\varepsilon^{\frac{\theta}{r-\varepsilon}}
		\mu(B)^{-\frac{\lambda}{r-\varepsilon}}
		t\,
		\mu\bigl(
		\{x\in B:|f(x)|>t\}
		\bigr)^{\frac{1}{r-\varepsilon}}.
	\end{align*}
	Functions that agree almost everywhere are identified.
\end{definition}

\begin{remark}
	For every $f\in M^{r,\lambda}_{\theta,\xi}(X,\mu)$,
	\[
	\|f\|_{WM^{r,\lambda}_{\theta,\xi}(X,\mu)}
	\leq
	\|f\|_{M^{r,\lambda}_{\theta,\xi}(X,\mu)}.
	\]
	Indeed, for every $0<\varepsilon<r-\xi$,
	$B\in\mathfrak{B}$, and $t>0$, Chebyshev's inequality gives
	\[
	t^{r-\varepsilon}
	\mu\bigl(\{x\in B:|f(x)|>t\}\bigr)
	\leq
	\int_B |f(x)|^{r-\varepsilon}\,d\mu(x).
	\]
	Consequently,
	\[
	\|f\|_{L^{r-\varepsilon,\infty}(B)}
	\leq
	\|f\|_{L^{r-\varepsilon}(B)}.
	\]
	Multiplying by
	$\varepsilon^{\theta/(r-\varepsilon)}
	\mu(B)^{-\lambda/(r-\varepsilon)}$
	and taking the suprema over $B\in\mathfrak{B}$ and
	$0<\varepsilon<r-\xi$ yields the desired inequality.
	Thus, the embedding
	\[
	M^{r,\lambda}_{\theta,\xi}(X,\mu)
	\hookrightarrow
	WM^{r,\lambda}_{\theta,\xi}(X,\mu)
	\]
	is continuous.
\end{remark}

We next establish the nontriviality and completeness of abstract
Grand Morrey spaces and investigate their basic function-space
properties. 
Throughout this discussion, assume that
$
1<r<\infty, 0<\lambda<1, \theta\geq 0, 1\leq\xi<r.
$
Let
\[
\mathcal{M}^{+}(X,\mu)
:=
\left\{
f\in\mathcal{M}(X,\mu):
f\geq 0 \text{ almost everywhere on }X
\right\}
\]
denote its nonnegative cone.

For $f\in\mathcal{M}(X,\mu)$, define
\[
d(f)
:=
\sup_{0<\varepsilon<r-\xi}
\varepsilon^{\frac{\theta}{r-\varepsilon}}
\sup_{B\in\mathfrak{B}}
\left(
\frac{1}{\mu(B)^\lambda}
\int_B |f(x)|^{r-\varepsilon}\,d\mu(x)
\right)^{\frac{1}{r-\varepsilon}}.
\]
Thus,
\[
d(f)=\|f\|_{M^{r,\lambda}_{\theta,\xi}(X,\mu)}
\]
whenever this quantity is finite. Since $d(f)=d(|f|)$,
it suffices to formulate the lattice properties for
nonnegative functions.

The functional
\[
d:\mathcal{M}(X,\mu)\to[0,\infty]
\]
has the following properties. For all
$f,g,f_n\in\mathcal{M}^{+}(X,\mu)$, all scalars $a\geq 0$,
and all measurable sets $E\in\mathfrak{M}$:
\begin{enumerate}[(1)]
	\item
	$d(f)=0$ if and only if $f=0$ almost everywhere on $X$.
	
	\item
	$d(af)=a\,d(f)$, with the convention $0\cdot\infty=0$.
	
	\item
	$d(f+g)\leq d(f)+d(g)$.
	
	\item
	If $0\leq g\leq f$ almost everywhere on $X$, then
	$d(g)\leq d(f)$.
	
	\item
	If $0\leq f_n\uparrow f$ almost everywhere on $X$, then
	$d(f_n)\uparrow d(f)$.
	
	\item
	$d(\mathbf{1}_E)<\infty$.
	
	\item
	There exists a constant $C_E\in(0,\infty)$, independent
	of $f$, such that
	\[
	\int_E f\,d\mu\leq C_E\,d(f).
	\]
\end{enumerate}

\begin{proof}
	We first observe that $X\in\mathfrak{B}$. Indeed, let
	\[
	m:=\sup_{B\in\mathfrak{B}}\mu(B).
	\]
	Since $0<m\leq\mu(X)<\infty$, there exists
	$B_0\in\mathfrak{B}$ such that $\mu(B_0)>m/2$.
	Fix $y\in B_0$. For every $x\in X$, condition $(B_2)$
	provides a ball $A_x\in\mathfrak{B}$ containing both
	$x$ and $y$. Hence
	\[
	A_x\cap B_0\neq\varnothing,
	\qquad
	\mu(A_x)\leq m<2\mu(B_0).
	\]
	By condition $(B_4)$,
	$A_x\subseteq B_0^{[1]}$. Since $x\in X$ is arbitrary,
	we obtain $X=B_0^{[1]}\in\mathfrak{B}$.
	
	Property (1) now follows by taking $B=X$ in the
	definition of $d$, while properties (2) and (4)
	follow directly from the corresponding properties
	of the integral.
	
	To prove (3), fix $0<\varepsilon<r-\xi$ and set
	$s=r-\varepsilon>1$. Minkowski's inequality yields
	\[
	\mu(B)^{-\lambda/s}\|f+g\|_{L^s(B)}
	\leq
	\mu(B)^{-\lambda/s}\|f\|_{L^s(B)}
	+
	\mu(B)^{-\lambda/s}\|g\|_{L^s(B)}.
	\]
	Multiplying by $\varepsilon^{\theta/s}$ and taking
	the suprema over $B\in\mathfrak{B}$ and
	$0<\varepsilon<r-\xi$ proves (3).
	
	For (5), suppose that $0\leq f_n\uparrow f$ almost
	everywhere. By (4), the sequence $d(f_n)$ is
	nondecreasing and bounded above by $d(f)$. For each
	fixed $\varepsilon$ and $B$, the monotone convergence
	theorem gives
	\[
	\varepsilon^{\frac{\theta}{r-\varepsilon}}
	\mu(B)^{-\frac{\lambda}{r-\varepsilon}}
	\|f_n\|_{L^{r-\varepsilon}(B)}
	\uparrow
	\varepsilon^{\frac{\theta}{r-\varepsilon}}
	\mu(B)^{-\frac{\lambda}{r-\varepsilon}}
	\|f\|_{L^{r-\varepsilon}(B)}.
	\]
	Each expression on the left is bounded above by
	$d(f_n)$. Taking the limit and then the suprema
	over $\varepsilon$ and $B$ yields
	\[
	d(f)\leq\lim_{n\to\infty}d(f_n).
	\]
	This proves (5).
	
	To verify (6), observe that for every
	$B\in\mathfrak{B}$,
	\[
	\mu(B)^{-\lambda}
	\int_B \mathbf{1}_E\,d\mu
	=
	\frac{\mu(B\cap E)}{\mu(B)^\lambda}
	\leq
	\mu(B)^{1-\lambda}
	\leq
	\mu(X)^{1-\lambda}.
	\]
	Consequently,
	\[
	d(\mathbf{1}_E)
	\leq
	\sup_{0<\varepsilon<r-\xi}
	\varepsilon^{\frac{\theta}{r-\varepsilon}}
	\mu(X)^{\frac{1-\lambda}{r-\varepsilon}}
	<\infty.
	\]
	The last supremum is finite because
	$\xi<r-\varepsilon<r$, $\theta\geq 0$, and
	$0<\mu(X)<\infty$.
	
	Finally, choose
	\[
	\varepsilon_0:=\frac{r-\xi}{2},
	\qquad
	s_0:=r-\varepsilon_0=\frac{r+\xi}{2}>1.
	\]
	Since $X\in\mathfrak{B}$, the definition of $d$ gives
	\[
	\|f\|_{L^{s_0}(X,\mu)}
	\leq
	\varepsilon_0^{-\theta/s_0}
	\mu(X)^{\lambda/s_0}d(f).
	\]
	Therefore, by H\"older's inequality,
	\begin{align*}
		\int_E f\,d\mu
		&\leq
		\int_X f\,d\mu\\
		&\leq
		\mu(X)^{1-1/s_0}\|f\|_{L^{s_0}(X,\mu)}\\
		&\leq
		\varepsilon_0^{-\theta/s_0}
		\mu(X)^{1-(1-\lambda)/s_0}d(f).
	\end{align*}
	Thus, (7) holds; in fact, the constant can be chosen
	independently of $E$.
\end{proof}

\begin{remark}
	Properties (1)--(3), together with $d(f)=d(|f|)$,
	show that $M^{r,\lambda}_{\theta,\xi}(X,\mu)$ is a
	normed linear space. Property (4) is the lattice
	property, and property (5) is the Fatou property.
	Property (6) implies that the space contains all
	characteristic functions and, consequently, all
	bounded measurable functions. In particular, the
	space is nontrivial.
	
	Property (7) expresses control of local $L^1$
	integrals by the Grand Morrey norm. Under the
	present assumption $\mu(X)<\infty$, it also yields
	the continuous embedding
	\[
	M^{r,\lambda}_{\theta,\xi}(X,\mu)
	\hookrightarrow L^1(X,\mu).
	\]
	It does not, by itself, imply an embedding into
	$L^r(X,\mu)$.
\end{remark}

\begin{remark}
	Under the above assumptions,
	$M^{r,\lambda}_{\theta,\xi}(X,\mu)$ is a Banach
	function space.
\end{remark}

\subsection{Block Spaces Associated with Grand Morrey Spaces}

\begin{definition}[Block space]
	Suppose that $(X,\mu)$ is equipped with a ball-basis \(\mathfrak{B}\) and satisfies \(\mu(X)<\infty\). Assume that
	$
	1<p<\infty, 0\leq\lambda<1, \theta \geq 0, 1\leq\xi<p.
	$
	Set
	\[
	\varphi(\varepsilon)
	:=
	\varepsilon^{\frac{\theta}{p-\varepsilon}},
	\qquad 0<\varepsilon<p-\xi.
	\]
	A measurable function $b$ is called a
	$(p',\lambda,\varphi,\xi)$-block if it vanishes
	almost everywhere outside some ball
	$B\in\mathfrak{B}$ and satisfies
	\[
	\inf_{0<\varepsilon<p-\xi}
	\left[
	\varphi(\varepsilon)^{-1}
	\mu(B)^{\frac{\lambda}{p-\varepsilon}}
	\|b\|_{L^{(p-\varepsilon)'}(B)}
	\right]
	\leq1.
	\]
	
	The block space
	$B_{\varphi,\xi}^{p',\lambda}(X,\mu)$
	consists of all measurable functions $g$ admitting
	a representation
	\[
	g=\sum_{i=1}^{\infty}t_i b_i
	\qquad\text{almost everywhere on }X,
	\]
	where $\{t_i\}_{i=1}^{\infty}\in\ell^1$ and each
	$b_i$ is a $(p',\lambda,\varphi,\xi)$-block.
	Its norm is defined by
	\[
	\|g\|_{B_{\varphi,\xi}^{p',\lambda}(X,\mu)}
	:=
	\inf
	\left\{
	\sum_{i=1}^{\infty}|t_i|:
	g=\sum_{i=1}^{\infty}t_i b_i
	\text{ almost everywhere on }X
	\right\},
	\]
	where the infimum is taken over all such block
	representations. Functions that agree almost
	everywhere are identified.
\end{definition}

\begin{theorem}
	Under the assumptions of the preceding definition,
	\[
	\bigl(B_{\varphi,\xi}^{p',\lambda}(X,\mu)\bigr)^*
	=
	M_{\theta,\xi}^{p,\lambda}(X,\mu)
	\]
	under the integral pairing
	\[
	\langle f,g\rangle
	:=
	\int_X f(x)g(x)\,d\mu(x).
	\]
	More precisely:
	\begin{enumerate}[(1)]
		\item
		Every $f\in M_{\theta,\xi}^{p,\lambda}(X,\mu)$
		induces a bounded linear functional
		\[
		L_f(g):=\int_X f(x)g(x)\,d\mu(x)
		\]
		on $B_{\varphi,\xi}^{p',\lambda}(X,\mu)$.
		
		\item
		Conversely, every
		\[
		L\in
		\bigl(B_{\varphi,\xi}^{p',\lambda}(X,\mu)\bigr)^*
		\]
		admits a representation
		\[
		L(g)=\int_X f(x)g(x)\,d\mu(x),
		\qquad
		g\in B_{\varphi,\xi}^{p',\lambda}(X,\mu),
		\]
		for a unique
		$f\in M_{\theta,\xi}^{p,\lambda}(X,\mu)$,
		up to equality almost everywhere.
	\end{enumerate}
	Moreover, this identification is isometric:
	\[
	\|L_f\|_{\left(
		B_{\varphi,\xi}^{p',\lambda}(X,\mu)
		\right)^*}
	=
	\|f\|_{M_{\theta,\xi}^{p,\lambda}(X,\mu)}.
	\]
\end{theorem}

\begin{proof}
	For brevity, write
	\[
	\mathcal{G}
	:=
	M_{\theta,\xi}^{p,\lambda}(X,\mu),
	\qquad
	\mathcal{H}
	:=
	B_{\varphi,\xi}^{p',\lambda}(X,\mu).
	\]
	For each $\varepsilon\in(0,p-\xi)$, set
	\[
	s_{\varepsilon}:=p-\varepsilon,
	\qquad
	q_{\varepsilon}:=(p-\varepsilon)'
	=
	\frac{p-\varepsilon}{p-\varepsilon-1}.
	\]
	Since $1\leq\xi<p$, we have
	\[
	1<s_{\varepsilon}<\infty,
	\qquad
	1<q_{\varepsilon}<\infty,
	\qquad
	\frac{1}{s_{\varepsilon}}
	+
	\frac{1}{q_{\varepsilon}}
	=1.
	\]
	In this notation,
	\[
	\|f\|_{\mathcal{G}}
	=
	\sup_{0<\varepsilon<p-\xi}
	\varphi(\varepsilon)
	\sup_{B\in\mathfrak{B}}
	\mu(B)^{-\lambda/s_{\varepsilon}}
	\|f\|_{L^{s_{\varepsilon}}(B)}.
	\]
	
	We first verify that $X\in\mathfrak{B}$. Let
	\[
	m:=\sup_{B\in\mathfrak{B}}\mu(B).
	\]
	Since $0<m\leq\mu(X)<\infty$, there exists
	$B_0\in\mathfrak{B}$ such that $\mu(B_0)>m/2$.
	Fix $y\in B_0$. For every $x\in X$, condition
	$(B_2)$ provides a ball $A_x\in\mathfrak{B}$
	containing both $x$ and $y$. Thus,
	\[
	A_x\cap B_0\neq\varnothing,
	\qquad
	\mu(A_x)\leq m<2\mu(B_0).
	\]
	Condition $(B_4)$ implies that
	$A_x\subseteq B_0^{[1]}$. Since $x$ is arbitrary,
	\[
	X=B_0^{[1]}\in\mathfrak{B}.
	\]
	
	We next prove the integral estimate
	\begin{equation}\label{eq:grand-block-holder-xi}
		\int_X |fg|\,d\mu
		\leq
		\|f\|_{\mathcal{G}}\|g\|_{\mathcal{H}},
		\qquad
		f\in\mathcal{G},\quad g\in\mathcal{H}.
	\end{equation}
	Let $b$ be a $(p',\lambda,\varphi,\xi)$-block
	supported in $B\in\mathfrak{B}$. Given $\delta>0$,
	the definition of a block provides
	$\varepsilon\in(0,p-\xi)$ such that
	\[
	\varphi(\varepsilon)^{-1}
	\mu(B)^{\lambda/s_{\varepsilon}}
	\|b\|_{L^{q_{\varepsilon}}(B)}
	\leq1+\delta.
	\]
	Therefore, by H\"older's inequality,
	\begin{align*}
		\int_X |fb|\,d\mu
		&=
		\int_B |fb|\,d\mu\\
		&\leq
		\|f\|_{L^{s_{\varepsilon}}(B)}
		\|b\|_{L^{q_{\varepsilon}}(B)}\\
		&\leq
		\|f\|_{\mathcal{G}}\,
		\varphi(\varepsilon)^{-1}
		\mu(B)^{\lambda/s_{\varepsilon}}
		\|b\|_{L^{q_{\varepsilon}}(B)}\\
		&\leq
		(1+\delta)\|f\|_{\mathcal{G}}.
	\end{align*}
	Letting $\delta\downarrow0$, we obtain
	\begin{equation}\label{eq:single-block-holder-xi}
		\int_X |fb|\,d\mu
		\leq\|f\|_{\mathcal{G}}.
	\end{equation}
	
	Let
	\[
	g=\sum_{i=1}^{\infty}t_i b_i
	\]
	be any admissible block representation of $g$.
	By Tonelli's theorem and
	\eqref{eq:single-block-holder-xi},
	\begin{align*}
		\int_X |fg|\,d\mu
		&\leq
		\int_X
		\sum_{i=1}^{\infty}|t_i|\,|fb_i|\,d\mu\\
		&=
		\sum_{i=1}^{\infty}|t_i|
		\int_X |fb_i|\,d\mu\\
		&\leq
		\|f\|_{\mathcal{G}}
		\sum_{i=1}^{\infty}|t_i|.
	\end{align*}
	Taking the infimum over all block representations
	proves \eqref{eq:grand-block-holder-xi}.
	Consequently, $L_f$ is well defined and bounded,
	and
	\begin{equation}\label{eq:dual-upper-bound-xi}
		\|L_f\|_{\mathcal{H}^*}
		\leq\|f\|_{\mathcal{G}}.
	\end{equation}
	Notice also that $\mathbf{I}_X\in\mathcal{G}$,
	since
	\[
	\|\mathbf{I}_X\|_{\mathcal{G}}
	\leq
	\sup_{0<\varepsilon<p-\xi}
	\varphi(\varepsilon)
	\mu(X)^{(1-\lambda)/s_{\varepsilon}}
	<\infty.
	\]
	Applying \eqref{eq:single-block-holder-xi} with
	$f=\mathbf{I}_X$ shows that every admissible
	block series converges absolutely almost everywhere
	and in $L^1(X,\mu)$. Moreover,
	\[
	\|g\|_{L^1(X,\mu)}
	\leq
	\|\mathbf{I}_X\|_{\mathcal{G}}
	\|g\|_{\mathcal{H}}.
	\]
	In particular, the block norm is nondegenerate;
	its homogeneity and triangle inequality follow
	directly from the definition.
	
	We now prove that every bounded linear functional
	on $\mathcal{H}$ has the asserted integral
	representation. Let $L\in\mathcal{H}^*$ and set
	\[
	K:=\|L\|_{\mathcal{H}^*}.
	\]
	Fix $B\in\mathfrak{B}$ and
	$\varepsilon\in(0,p-\xi)$. For every
	$h\in L^{q_{\varepsilon}}(B)$, extended by zero
	outside $B$, we have
	\begin{equation}\label{eq:local-block-embedding-xi}
		\|h\|_{\mathcal{H}}
		\leq
		\varphi(\varepsilon)^{-1}
		\mu(B)^{\lambda/s_{\varepsilon}}
		\|h\|_{L^{q_{\varepsilon}}(B)}.
	\end{equation}
	Indeed, when $h\neq0$, the function
	\[
	b:=
	\frac{h}{
		\varphi(\varepsilon)^{-1}
		\mu(B)^{\lambda/s_{\varepsilon}}
		\|h\|_{L^{q_{\varepsilon}}(B)}
	}
	\]
	is a $(p',\lambda,\varphi,\xi)$-block, as can
	be seen by evaluating the infimum in the block
	definition at this fixed $\varepsilon$.
	It follows that
	\[
	|L(h)|
	\leq
	K\,
	\varphi(\varepsilon)^{-1}
	\mu(B)^{\lambda/s_{\varepsilon}}
	\|h\|_{L^{q_{\varepsilon}}(B)}.
	\]
	Thus, the restriction of $L$ to
	$L^{q_{\varepsilon}}(B)$ is bounded. By the
	classical $L^q$ duality theorem, there exists
	$f_{B,\varepsilon}\in L^{s_{\varepsilon}}(B)$
	such that
	\begin{equation}\label{eq:local-representation-xi}
		L(h)
		=
		\int_B f_{B,\varepsilon}(x)h(x)\,d\mu(x),
		\qquad h\in L^{q_{\varepsilon}}(B),
	\end{equation}
	and
	\begin{equation}\label{eq:local-density-bound-xi}
		\|f_{B,\varepsilon}\|_{L^{s_{\varepsilon}}(B)}
		\leq
		K\,
		\varphi(\varepsilon)^{-1}
		\mu(B)^{\lambda/s_{\varepsilon}}.
	\end{equation}
	
	We next show that these local representatives
	arise from a single measurable function.
	Choose
	\[
	\varepsilon_*:=\frac{p-\xi}{2}
	\in(0,p-\xi),
	\qquad
	f:=f_{X,\varepsilon_*}.
	\]
	This is possible because $X\in\mathfrak{B}$.
	In particular,
	\[
	f\in L^{(p+\xi)/2}(X,\mu)
	\subseteq L^1(X,\mu).
	\]
	For any $B\in\mathfrak{B}$,
	$\varepsilon\in(0,p-\xi)$, and bounded measurable
	function $h$ supported in $B$, we have
	\[
	h\in L^{q_{\varepsilon}}(B)
	\cap L^{q_{\varepsilon_*}}(X),
	\]
	because $\mu(X)<\infty$. Therefore,
	\[
	\int_B f_{B,\varepsilon}h\,d\mu
	=
	L(h)
	=
	\int_B fh\,d\mu.
	\]
	Since both $f_{B,\varepsilon}$ and $f$ are
	integrable on $B$, equality against all such
	test functions implies that
	\[
	f_{B,\varepsilon}=f
	\qquad\text{almost everywhere on }B.
	\]
	Substituting this identity into
	\eqref{eq:local-density-bound-xi} gives
	\[
	\varphi(\varepsilon)
	\mu(B)^{-\lambda/s_{\varepsilon}}
	\|f\|_{L^{s_{\varepsilon}}(B)}
	\leq K
	\]
	for every $B\in\mathfrak{B}$ and
	$\varepsilon\in(0,p-\xi)$. Hence
	\begin{equation}\label{eq:dual-lower-bound-xi}
		\|f\|_{\mathcal{G}}
		\leq K
		=
		\|L\|_{\mathcal{H}^*}.
	\end{equation}
	In particular, $f\in\mathcal{G}$.
	
	We must still verify that $L=L_f$ on all of
	$\mathcal{H}$. Let $b$ be a
	$(p',\lambda,\varphi,\xi)$-block supported in
	$B$. By its definition, there exists
	$\varepsilon\in(0,p-\xi)$ such that
	$b\in L^{q_{\varepsilon}}(B)$. Therefore,
	\eqref{eq:local-representation-xi} and the
	consistency of the local representatives imply
	\[
	L(b)=\int_X fb\,d\mu.
	\]
	
	For an arbitrary $g\in\mathcal{H}$, choose an
	admissible representation
	\[
	g=\sum_{i=1}^{\infty}t_i b_i
	\]
	and let
	\[
	g_N:=\sum_{i=1}^{N}t_i b_i.
	\]
	The tail of the representation yields
	\[
	\|g-g_N\|_{\mathcal{H}}
	\leq
	\sum_{i>N}|t_i|
	\longrightarrow0.
	\]
	By the continuity of $L$ and
	\eqref{eq:grand-block-holder-xi},
	\[
	L(g)
	=
	\lim_{N\to\infty}L(g_N)
	=
	\lim_{N\to\infty}\int_X fg_N\,d\mu
	=
	\int_X fg\,d\mu.
	\]
	
	Finally, suppose that $f_1,f_2\in\mathcal{G}$
	induce the same functional on $\mathcal{H}$.
	Since $X\in\mathfrak{B}$ and $\mu(X)<\infty$,
	\eqref{eq:local-block-embedding-xi} implies that
	every bounded measurable function belongs to
	$\mathcal{H}$. Consequently,
	\[
	\int_X (f_1-f_2)h\,d\mu=0
	\]
	for every bounded measurable function $h$.
	Both $f_1$ and $f_2$ belong to $L^1(X,\mu)$,
	so this implies that $f_1=f_2$ almost everywhere.
	
	Combining \eqref{eq:dual-upper-bound-xi} and
	\eqref{eq:dual-lower-bound-xi}, together with the
	uniqueness of the representing function, gives
	\[
	\|L_f\|_{\mathcal{H}^*}
	=
	\|f\|_{\mathcal{G}}.
	\]
	This proves the asserted isometric identification.
\end{proof}

\subsection{Sparse operator and Bounded oscillation operator}

To formulate sparse domination, we first fix the notation
for local averages. Throughout, $\mathfrak{B}$ denotes
the ball-basis introduced in Definition~\ref{D2.1}.
For $1\leq r<\infty$, $f\in L^r(X,\mu)$, and
$B\in\mathfrak{B}$, define
\begin{gather}
	\langle f\rangle_{B,r}
	:=
	\left(
	\frac{1}{\mu(B)}
	\int_B |f(x)|^r\,d\mu(x)
	\right)^{1/r},
	\\[4pt]
	\langle f\rangle_{B,r}^{*}
	:=
	\sup_{\substack{
			A\in\mathfrak{B}\\
			A\supseteq B
	}}
	\langle f\rangle_{A,r}.
\end{gather}
The second quantity measures the largest $L^r$ average
among balls containing $B$. For $r=1$, we use the
shortened notation
\[
\langle f\rangle_B:=\langle f\rangle_{B,1},
\qquad
\langle f\rangle_B^{*}:=\langle f\rangle_{B,1}^{*}.
\]

\begin{definition}{\rm\cite{Karagulyan2019abstract}}
	Let $0<\eta<1$. We call
	$\mathcal{S}\subseteq\mathfrak{B}$ an $\eta$-sparse family
	if there are measurable sets $E_B$, indexed by
	$B\in\mathcal{S}$, for which
	\[
	E_B\subseteq B,
	\qquad
	\frac{\mu(E_B)}{\mu(B)}\geq\eta,
	\]
	and
	\[
	E_B\cap E_{B'}=\varnothing
	\qquad
	\text{whenever } B\neq B',
	\quad B,B'\in\mathcal{S}.
	\]
\end{definition}

\begin{definition}{\rm\cite{Karagulyan2019abstract}}
	Suppose that $(X,\mu)$ is equipped with a ball-basis
	$\mathfrak{B}$ and satisfies $\mu(X) < \infty$ and let $\mathcal{S}\subseteq\mathfrak{B}$ be a $\eta-$sparse family where $0<\eta<1$. Let $1\leq r<\infty$. The corresponding sparse operator
	is defined by
	\[
	\mathcal{A}_{\mathcal{S},r}f(x)
	=
	\sum_{B\in\mathcal{S}}
	\langle f\rangle_{B,r}\,\mathbf{I}_B(x).
	\]
	For each $B\in\mathfrak{B}$ and $b\in L_{\mathrm{loc}}^1(X,\mu)$,
	denote
	\begin{align*}
		b_B
		&:=
		\frac{1}{\mu(B)}
		\int_B b(y)\,d\mu(y),
		\\
		\mathcal{A}_{\mathcal{S},b,r}^{1}f(x)
		&:=
		\sum_{B\in\mathcal{S}}
		|b(x)-b_B|
		\langle f\rangle_{B,r}
		\mathbf{1}_B(x),
		\\
		\mathcal{A}_{\mathcal{S},b,r}^{2}f(x)
		&:=
		\sum_{B\in\mathcal{S}}
		\langle (b-b_B)f\rangle_{B,r}
		\mathbf{1}_B(x),
	\end{align*}
	the sparse operator associated with the commutator is defined by
	\[
	\mathcal{A}_{\mathcal{S},b,r}f(x)
	:=
	\mathcal{A}_{\mathcal{S},b,r}^{1}f(x)
	+
	\mathcal{A}_{\mathcal{S},b,r}^{2}f(x).
	\]
\end{definition}

\begin{definition}\label{D2.6}
	Suppose that $(X,\mu)$ is equipped with a ball-basis
	$\mathfrak{B}$ and satisfies $\mu(X) < \infty$. Assume that
	$1<r<\infty$, $0\leq\lambda<1$, $\theta\geq0$, and
	$1<\xi<r-1$. For each $\varepsilon\in(0,r-\xi)$, set
	$
	s_\varepsilon:=r-\varepsilon.
	$
	A subadditive operator $T$ is called a $\mathcal{BO}$ operator
	with respect to $\mathfrak{B}$ if, for every
	$0<\varepsilon<r-\xi$, there exist constants
	$
	0<\mathscr{C}^{(\varepsilon)}_1(T),
	\mathscr{C}^{(\varepsilon)}_2(T)<\infty
	$
	such that the following conditions hold.
	
	\smallskip
	\noindent
	(T1) \textit{Localization.}
	For every $B\in\mathfrak{B}$ and every
	$f\in M^{r,\lambda}_{\theta,\xi}(X,\mu)$,
	\begin{align}\label{2.3}
		\sup_{x,y\in B}
		\bigl|
		T(f\mathbf{I}_{X\setminus B^{[1]}})(x)
		-
		T(f\mathbf{I}_{X\setminus B^{[1]}})(y)
		\bigr|
		\leq
		\mathscr{C}^{(\varepsilon)}_1(T)\,
		\langle f\rangle^*_{B,s_\varepsilon}.
	\end{align}
	
	\smallskip
	\noindent
	(T2) \textit{Connectivity.}
	For every $B_1\in\mathfrak{B}$ with $B_1^{[1]}\neq X$,
	there exists a ball $B_2\in\mathfrak{B}$ strictly containing 
	$B_1$ such that, for every
	$f\in M^{r,\lambda}_{\theta,\xi}(X,\mu)$,
	\begin{align}\label{2.4}
		\sup_{x\in B_1}
		\bigl|
		T(f\mathbf{I}_{B_2^{[1]}\setminus B_1^{[1]}})(x)
		\bigr|
		\leq
		\mathscr{C}^{(\varepsilon)}_2(T)\,
		\langle f\rangle_{B_2^{[1]},s_\varepsilon}.
	\end{align}
	
	Here, $B_1^{[1]}$ and $B_2^{[1]}$ denote the hulls of
	$B_1$ and $B_2$, respectively. The constants
	$\mathscr{C}^{(\varepsilon)}_1(T)$ and
	$\mathscr{C}^{(\varepsilon)}_2(T)$ are independent of the balls
	and the function $f$. Moreover, we assume that
	\[
	\sup_{0<\varepsilon<r-\xi}
	\left(
	\mathscr{C}^{(\varepsilon)}_1(T)
	+
	\mathscr{C}^{(\varepsilon)}_2(T)
	\right)
	<\infty.
	\]
\end{definition}

We next recall the exponential oscillation condition\cite{Cao2024multilinear}:

For a measurable function $h$, define the normalized
Luxemburg norm on $B$ by
\[
\|h\|_{\exp L,B}
:=
\inf\left\{
a>0:
\frac{1}{\mu(B)}
\int_B
\left(
\exp\left(\frac{|h(x)|}{a}\right)-1
\right)\,d\mu(x)
\leq1
\right\}.
\]

\begin{definition}{\rm \cite{Cao2024multilinear}}
	The space $\mathrm{osc}_{\exp L,\mathfrak{B}}$
	consists of all measurable functions $a$ that
	are integrable on every ball $B\in\mathfrak{B}$
	and satisfy
	\[
	\|a\|_{\mathrm{osc}_{\exp L,\mathfrak{B}}}
	:=
	\sup_{B\in\mathfrak{B}}
	\|a-a_B\|_{\exp L,B}
	<\infty.
	\]
\end{definition}

\begin{definition}{\rm \cite{Cao2024multilinear}}
	A measurable function $a$ belongs to
	$\mathrm{BMO}_{\mathfrak{B}}$ if it is integrable
	on every ball $B\in\mathfrak{B}$ and
	\[
	\|a\|_{\mathrm{BMO}_{\mathfrak{B}}}
	:=
	\sup_{B\in\mathfrak{B}}
	\frac{1}{\mu(B)}
	\int_B |a(x)-a_B|\,d\mu(x)
	<\infty.
	\]
	Both oscillation functionals are understood
	as seminorms.
\end{definition}

\begin{remark}{\rm \cite{Cao2024multilinear}}
	If the ball-basis $\mathfrak{B}$ satisfies a
	John--Nirenberg inequality, then
	\[
	\mathrm{osc}_{\exp L,\mathfrak{B}}
	=
	\mathrm{BMO}_{\mathfrak{B}}
	\]
	with equivalent seminorms. This applies, in
	particular, to the standard bases of Euclidean
	balls or cubes and to the metric-ball basis
	on a space of homogeneous type.
\end{remark}

\subsection{Geometric Properties of the Ball-Basis}

In this section we recall some basic properties of ball-bases and the covering
lemma on abstract measure spaces. Suppose that $(X,\mu)$ is equipped with a ball-basis \(\mathfrak{B}\) and satisfies \(\mu(X)<\infty\). We shall use the following elementary geometric
properties of ball-bases.

\begin{itemize}
	\item As a consequence of condition $(B_4)$ for the ball-basis
	$\mathfrak{B}$, whenever $B_1,B_2\in\mathfrak{B}$ satisfy
	\[
	B_1\cap B_2\neq\varnothing
	\qquad\text{and}\qquad
	\mu(B_1)\leq 2\mu(B_2),
	\]
	one has
	\[
	B_1\subseteq B_2^{[1]}.
	\]
	In what follows, we call this implication the two-ball relation.
	
	\item Given $B\in\mathfrak{B}$, define recursively
	\[
	B^{[0]}=B,
	\qquad
	B^{[m+1]}
	=
	\left(B^{[m]}\right)^{[1]},
	\qquad m\in\mathbb{N}_0.
	\]
	Repeated use of the defining property of the enlargement yields
	\[
	\mu\!\left(B^{[m+1]}\right)
	\leq
	\mathcal{C}_0\,
	\mu\!\left(B^{[m]}\right),
	\]
	and consequently,
	\[
	\mu\!\left(B^{[m]}\right)
	\leq
	\mathcal{C}_0^{\,m}\mu(B),
	\qquad m\in\mathbb{N}_0.
	\]
	
	\item We call a subset $E\subset X$ bounded whenever it is contained
	in some ball of the basis; equivalently, there exists
	$ B\in \mathfrak{B}$ for which
	\[
	E\subseteq B.
	\]
	
	\item Let $B_1,B_2\subset X$ be measurable. We write
	\[
	B_1\subseteq B_2 \quad \text{a.s.}
	\]
	if the part of $B_1$ lying outside $B_2$ is a null set, that is,
	\[
	\mu(B_1\setminus B_2)=0.
	\]
	In this case, $B_1$ is said to be contained in $B_2$ almost surely.
\end{itemize}

\begin{definition}{\rm \cite{Karagulyan2019abstract}}
	Let $\mathcal H\subset\mathfrak{B}$ be a family of balls. We say that
	$\mathcal H$ is doubling if there exists a constant $\eta>0$ such that, for
	every $B_1\in\mathcal H$ with $B_1^{[1]}\neq X$, one can find a ball
	$B_2\in\mathcal H$ satisfying
	\[
	B_1\subsetneq B_2,
	\qquad
	\mu(B_2)\leq \eta\,\mu(B_1).
	\]
\end{definition}

\begin{definition}{\rm\cite{Karagulyan2019abstract}}
	Let $F\subset X$ be measurable. We say that $x\in F$ is a density
	point of $F$ provided that, given any $\varepsilon>0$, one can find
	some $B\in\mathfrak{B}$ containing $x$ for which
	\[
	\frac{\mu(B\cap F)}{\mu(B)}>1-\varepsilon.
	\]
	Since
	\[
	\mu(B)=\mu(B\cap F)+\mu(B\setminus F),
	\]
	the preceding requirement may equivalently be written as
	\[
	\frac{\mu(B\setminus F)}{\mu(B)}<\varepsilon.
	\]
	We say that $\mathfrak{B}$ possesses the density property whenever,
	for each measurable $F\subset X$, the set of points in $F$ that are
	not density points has measure zero.
\end{definition}

\begin{remark}
	Property $(B_3)$ in the definition of the ball-basis $\mathfrak{B}$
	is precisely the condition that guarantees the density property.
	Consequently, $\mathfrak{B}$ enjoys the density property.
\end{remark}

\begin{lemma}{\rm\cite{Karagulyan2019abstract}}\label{l3.1}
	Suppose that $(X,\mu)$ is equipped with a ball-basis
	$\mathfrak{B}$. The following properties are valid.
	\begin{enumerate}[(1)]
		\item One can find a nested sequence
		$\{B_i\}_{i\geq1}\subset\mathfrak{B}$ satisfying
		\[
		B_i\subseteq B_{i+1},
		\qquad i\geq1,
		\]
		and
		\[
		X=\bigcup_{i\geq1}B_i.
		\]
		More precisely, if a ball $B\in\mathfrak{B}$ is prescribed in
		advance, the sequence may be selected so that
		\[
		\mu(B_{i+1})
		\leq
		\mathcal{C}_0\,\mu(B_i),
		\qquad i\geq1.
		\]
		
		\item Whenever $\mu(X)<\infty$, the whole space $X$ itself belongs
		to $\mathfrak{B}$. Moreover, there are balls
		$B_i\in\mathfrak{B}$, $i\geq1$, whose first enlargements cover
		$X$, namely,
		\[
		X=\bigcup_{i\geq1}B_i^{[1]}.
		\]
		
		\item Suppose that $F\subset X$ is bounded and that
		$\mathcal{H}\subset\mathfrak{B}$ covers $F$, in the sense that
		\[
		F\subseteq
		\bigcup_{H\in\mathcal{H}}H.
		\]
		It is then possible to select from $\mathcal{H}$ a pairwise
		disjoint subcollection $\{H_i\}$, containing at most countably
		many balls, for which
		\[
		F\subseteq
		\bigcup_i H_i^{[1]}.
		\]
		
		\item Let $\Lambda$ be an index set. Fix $A\in\mathfrak{B}$ and consider a pairwise disjoint
		collection
		\[
		\mathcal{H}
		=
		\{H_\alpha:\alpha\in\Lambda\}
		\subset\mathfrak{B}.
		\]
		Assume that every enlarged ball meets $A$,
		\[
		H_\alpha^{[1]}\cap A\neq\varnothing,
		\qquad \alpha\in\Lambda,
		\]
		and that their measures satisfy the uniform bounds
		\[
		0<a\leq\mu(H_\alpha)\leq b<\infty,
		\qquad \alpha\in\Lambda.
		\]
		Then $\Lambda$ is finite and
		\[
		\operatorname{card}(\Lambda)
		\lesssim
		\frac{\max\{b,\mu(A)\}}{a}.
		\]
	\end{enumerate}
\end{lemma}

\begin{lemma}{\rm\cite{Karagulyan2019abstract}}\label{l3.2}
	Suppose that $(X,\mu)$ admits a ball-basis $\mathfrak{B}$ for which
	$(B_3)$ and $(B_4)$ hold. Then the following statements are true.
	\begin{enumerate}[(1)]
		\item There is a number $\alpha\in(0,1)$, independent of the set
		under consideration, with the following property. Given any bounded
		measurable set $F\subset X$ with $\mu(F)>0$ and any
		$\varepsilon>0$, one may select a countable collection
		$\{G_j\}_{j\geq1}\subset\mathfrak{B}$ such that
		\[
		\mu\!\left(
		\left(\bigcup_{j\geq1}G_j\right)\setminus F
		\right)
		<\varepsilon,
		\]
		while
		\[
		\mu\!\left(
		F\setminus\bigcup_{j\geq1}G_j
		\right)
		<\alpha\,\mu(F).
		\]
		
		\item Given a bounded measurable set $F\subset X$, it is possible
		to choose balls $\{G_j\}_{j\geq1}\subset\mathfrak{B}$ for which
		\[
		\mu\!\left(
		F\setminus\bigcup_{j\geq1}G_j
		\right)=0
		\]
		and
		\[
		\sum_{j\geq1}\mu(G_j)
		\leq
		2\mathcal{C}_0\,\mu(F).
		\]
	\end{enumerate}
\end{lemma}

\section{Boundedness of the Hardy–Littlewood Maximal Operator}

\begin{definition}{\rm \cite{Karagulyan2019abstract}}\label{d4.1}
	Suppose that $(X,\mu)$ is equipped with a ball-basis
	$\mathfrak{B}$. For $1\leq r<\infty$, the Hardy--Littlewood maximal operator
	associated with $\mathfrak{B}$ is defined by
	\[
	M_{\mathfrak{B},r}f(x)
	:=
	\sup_{\substack{B\in\mathfrak{B}\\ x\in B}}
	\langle f\rangle_{B,r},
	\]
	where
	\[
	\langle f\rangle_{B,r}
	:=
	\left(\frac{1}{\mu(B)}\int_B |f(y)|^r\,d\mu(y)\right)^{1/r}.
	\]
	In the case $r=1$, we simply write
	\[
	M_{\mathfrak{B}}f:=M_{\mathfrak{B},1}f .
	\]
\end{definition}

\begin{lemma}{\rm \cite{Karagulyan2019abstract}}\label{l4.1}
	Let $1<r<\infty$. Then the maximal operator $M_{\mathfrak{B},r}$ satisfies
	the weak type $(r,r)$ estimate
	\[
	\|M_{\mathfrak{B},r}f\|_{L^{r,\infty}(X,\mu)}
	\leq
	\mathcal{C}_0^{1/r}\,
	\|f\|_{L^r(X,\mu)} .
	\]
	Equivalently,
	\[
	\|M_{\mathfrak{B},r}\|_{L^r(X,\mu)\to L^{r,\infty}(X,\mu)}
	\leq
	\mathcal{C}_0^{1/r}.
	\]
\end{lemma}

\begin{theorem}\label{t4.1}
	Suppose that $(X,\mu)$ is equipped with a ball-basis
	$\mathfrak{B}$ and satisfies $\mu(X) < \infty$. Assume that
	$
	1\leq \xi<r<\infty, 0\leq \lambda<1, \theta\geq 0 .
	$
	Then the Hardy--Littlewood maximal operator $M_{\mathfrak B}$ is bounded from
	the grand Morrey space $M^{r,\lambda}_{\theta,\xi}(X,\mu)$ into the weak grand
	Morrey space $WM^{r,\lambda}_{\theta,\xi}(X,\mu)$. More precisely,
	\[
	\|M_{\mathfrak B}f\|_{WM^{r,\lambda}_{\theta,\xi}(X,\mu)}
	\leq
	\mathcal C_0^{1/\xi}
	\|f\|_{M^{r,\lambda}_{\theta,\xi}(X,\mu)} .
	\]
\end{theorem}

\begin{proof}
	Fix $0<\varepsilon<r-\xi$ and put
	\[
	q:=r-\varepsilon .
	\]
	Then $q>\xi\geq 1$. By the Lemma \ref{l4.1},
	applied with exponent $q$, we have
	\[
	\|M_{\mathfrak B}f\|_{L^{q,\infty}(B)}
	\leq
	\|M_{\mathfrak B}f\|_{L^{q,\infty}(X,\mu)}
	\leq
	\mathcal C_0^{1/q}
	\|f\|_{L^q(X,\mu)} .
	\]
	In particular, applying the same estimate to $f\mathbf I_B$ gives the local
	bound
	\[
	\|M_{\mathfrak B}f\|_{L^{q,\infty}(B)}=\|M_{\mathfrak B}(f\mathbf I_B)\|_{L^{q,\infty}(X,\mu)}
	\leq
	\mathcal C_0^{1/q}\|f\|_{L^q(B)} .
	\]
	Consequently, By the definition of the grand Morrey norm,
	\[
	\|f\|_{L^q(B)}
	\leq
	\varepsilon^{-\theta/q}
	\mu(B)^{\lambda/q}
	\|f\|_{M^{r,\lambda}_{\theta,\xi}(X,\mu)} .
	\]
	Therefore,
	\[
	\|M_{\mathfrak B}f\|_{L^{q,\infty}(B)}
	\leq
	\mathcal C_0^{1/q}
	\varepsilon^{-\theta/q}
	\mu(B)^{\lambda/q}
	\|f\|_{M^{r,\lambda}_{\theta,\xi}(X,\mu)} .
	\]
	Multiplying both sides by
	$\varepsilon^{\theta/q}\mu(B)^{-\lambda/q}$ yields
	\[
	\varepsilon^{\theta/q}
	\mu(B)^{-\lambda/q}
	\|M_{\mathfrak B}f\|_{L^{q,\infty}(B)}
	\leq
	\mathcal C_0^{1/q}
	\|f\|_{M^{r,\lambda}_{\theta,\xi}(X,\mu)} .
	\]
	Since $q=r-\varepsilon>\xi$, we have
	\[
	\mathcal C_0^{1/q}\leq \mathcal C_0^{1/\xi}.
	\]
	Taking the supremum first over all $B\in\mathfrak B$ and then over all
	$0<\varepsilon<r-\xi$, we obtain
	\[
	\|M_{\mathfrak B}f\|_{WM^{r,\lambda}_{\theta,\xi}(X,\mu)}
	\leq
	\mathcal C_0^{1/\xi}
	\|f\|_{M^{r,\lambda}_{\theta,\xi}(X,\mu)} .
	\]
	This proves the theorem.
\end{proof}

We next introduce an interpolation theorem for grand Morrey spaces on measure spaces equipped with a ball-basis $\mathfrak{B}$.

\begin{lemma}\label{l4.interpolation}
	Suppose that $(X,\mu)$ is equipped with a ball-basis
	$\mathfrak{B}$ and satisfies $\mu(X) < \infty$. Assume that
	\[
	1<r_1<r<r_2<\infty,
	\qquad
	1<q_1<q<q_2<\infty,
	\]
	and let $0<t<1$ be determined by
	\[
	\frac1r=\frac{t}{r_1}+\frac{1-t}{r_2},
	\qquad
	\frac1q=\frac{t}{q_1}+\frac{1-t}{q_2}.
	\]
	Let $0\leq \lambda<1$, $\theta\geq0$, and assume that the parameter
	$\xi$ is admissible for all the grand Morrey spaces appearing below. Suppose
	that $T$ is a subadditive operator satisfying
	\[
	T:
	M_{\theta,\xi}^{r_1,\lambda}(X,\mu)
	\longrightarrow
	WM_{\theta,\xi}^{q_1,\lambda}(X,\mu)
	\]
	and
	\[
	T:
	M_{\theta,\xi}^{r_2,\lambda}(X,\mu)
	\longrightarrow
	WM_{\theta,\xi}^{q_2,\lambda}(X,\mu)
	\]
	boundedly. Then
	\[
	T:
	M_{\theta,\xi}^{r,\lambda}(X,\mu)
	\longrightarrow
	M_{\theta,\xi}^{q,\lambda}(X,\mu)
	\]
	is bounded. Moreover,
	\[
	\|T\|_{M_{\theta,\xi}^{r,\lambda}\to M_{\theta,\xi}^{q,\lambda}}
	\leq
	K
	\left(
	\|T\|_{M_{\theta,\xi}^{r_1,\lambda}
		\to WM_{\theta,\xi}^{q_1,\lambda}}
	\right)^t
	\left(
	\|T\|_{M_{\theta,\xi}^{r_2,\lambda}
		\to WM_{\theta,\xi}^{q_2,\lambda}}
	\right)^{1-t},
	\]
	where the constant $K>0$ depends only on
	$r_i,q_i,\theta,\xi,\lambda$ and $t$, $i=1,2$.
\end{lemma}

\begin{proof}
	Set
	\[
	X_i:=M_{\theta,\xi}^{r_i,\lambda}(X,\mu),
	\qquad
	Y_i:=WM_{\theta,\xi}^{q_i,\lambda}(X,\mu),
	\qquad i=1,2.
	\]
	
	Since $T$ is subadditive, the interpolation theorem for grand Morrey spaces
	\cite{Liu2017Interpolation} applies to the compatible couples
	$(X_1,X_2)$ and $(Y_1,Y_2)$. Hence, for
	\[
	\frac1r=\frac{t}{r_1}+\frac{1-t}{r_2},
	\qquad
	\frac1q=\frac{t}{q_1}+\frac{1-t}{q_2},
	\]
	one obtains
	\[
	\|T\|_{M_{\theta,\xi}^{r,\lambda}\to M_{\theta,\xi}^{q,\lambda}}
	\leq
	K
	\left(
	\|T\|_{M_{\theta,\xi}^{r_1,\lambda}
		\to WM_{\theta,\xi}^{q_1,\lambda}}
	\right)^t
	\left(
	\|T\|_{M_{\theta,\xi}^{r_2,\lambda}
		\to WM_{\theta,\xi}^{q_2,\lambda}}
	\right)^{1-t}.
	\]
	The proof is complete.
\end{proof}

\begin{corollary}\label{c4.endpoint}
	Suppose that $(X,\mu)$ is equipped with a ball-basis
	$\mathfrak{B}$ and satisfies $\mu(X) < \infty$. Assume that
	$
	1\leq r<p<\infty, 0\leq \lambda<1, \theta\geq0,
	$
	and let $\xi$ be admissible. Suppose that the maximal operator
	$M_{\mathfrak B,r}$ satisfies the endpoint weak estimate
	\[
	M_{\mathfrak B,r}:
	M^{r,\lambda}_{\theta,\xi}(X,\mu)
	\longrightarrow
	WM^{r,\lambda}_{\theta,\xi}(X,\mu)
	\]
	and the trivial bound
	\[
	M_{\mathfrak B,r}:L^\infty(X,\mu)\longrightarrow L^\infty(X,\mu).
	\]
	Then
	\[
	M_{\mathfrak B,r}:
	M^{p,\lambda}_{\theta,\xi}(X,\mu)
	\longrightarrow
	M^{p,\lambda}_{\theta,\xi}(X,\mu)
	\]
	is bounded. Moreover,
	\begin{align*}
		\|M_{\mathfrak B,r}\|_
		{M^{p,\lambda}_{\theta,\xi}(X,\mu)
			\to M^{p,\lambda}_{\theta,\xi}(X,\mu)}
		&\leq
		C_{p,r}
		\left(
		\|M_{\mathfrak B,r}\|_
		{M^{r,\lambda}_{\theta,\xi}(X,\mu)
			\to WM^{r,\lambda}_{\theta,\xi}(X,\mu)}
		\right)^{r/p} \\
		& \quad  \times \left(
		\|M_{\mathfrak B,r}\|_
		{L^\infty(X,\mu)\to L^\infty(X,\mu)}
		\right)^{1-r/p},
	\end{align*}
	where $C_{p,r}>0$ is independent of $f$.
\end{corollary}

\begin{proof}
	The conclusion follows from the Lemma \ref{l4.interpolation} between
	the weak endpoint estimate at exponent $r$ and the trivial $L^\infty$ estimate.
	Indeed, the interpolation parameter is determined by
	\[
	\frac1p=\frac{r/p}{r}+\frac{1-r/p}{\infty}.
	\]
	Applying the endpoint interpolation estimate to $M_{\mathfrak B,r}$ gives
	\begin{align*}
		\|M_{\mathfrak B,r}f\|_{M^{p,\lambda}_{\theta,\xi}(X,\mu)}
		&\leq
		C_{p,r}
		\left(
		\|M_{\mathfrak B,r}\|_
		{M^{r,\lambda}_{\theta,\xi}(X,\mu)
			\to WM^{r,\lambda}_{\theta,\xi}(X,\mu)}
		\right)^{r/p} \nonumber \\
		&\quad \times \left(
		\|M_{\mathfrak B,r}\|_
		{L^\infty(X,\mu)\to L^\infty(X,\mu)}
		\right)^{1-r/p}
		\|f\|_{M^{p,\lambda}_{\theta,\xi}(X,\mu)}.
	\end{align*}
	This proves the desired estimate.
\end{proof}

By the preceding boundedness result and the predual relation for grand Morrey
spaces, we obtain the following boundedness theorem on the block space.

\begin{theorem}\label{t4.block.maximal}
	Let $(X,\mu)$ be a measure space endowed with a ball-basis
	$\mathfrak{B}$ and satisfies $\mu(X) < \infty$. Assume that
	$
	1<\xi<p<\infty, 0\leq \lambda<1, \theta\geq0.
	$
	Put
	\begin{equation*}\label{e4.block.maximal.1}
		\varphi(\varepsilon)
		:=
		\varepsilon^{\theta/(p-\varepsilon)},
		\qquad 0<\varepsilon<p-\xi .
	\end{equation*}
	Suppose that the fixed-exponent block estimate for the Hardy--Littlewood
	maximal operator in \cite[Lemma~5]{Shan2026Morrey} holds uniformly for
	$s=p-\varepsilon$, $0<\varepsilon<p-\xi$. More precisely, assume that there
	exists a constant $C_*>0$ such that, for every
	$0<\varepsilon<p-\xi$, every $(s',\lambda)$-block $b$ with
	$s=p-\varepsilon$ satisfies
	\begin{equation}\label{e4.block.maximal.2}
		\|M_{\mathfrak B}b\|_{B^{s',\lambda}(X,\mu)}
		\leq C_* .
	\end{equation}
	Then the Hardy--Littlewood maximal operator $M_{\mathfrak B}$ is bounded on the grand block space $B_{\varphi,\xi}^{p',\lambda}(X,\mu)$. More precisely, one can find a constant $C>0$ for which
	\begin{equation}\label{e4.block.maximal.3}
		\|M_{\mathfrak B}f\|_{B_{\varphi,\xi}^{p',\lambda}(X,\mu)}
		\leq
		C\|f\|_{B_{\varphi,\xi}^{p',\lambda}(X,\mu)}
	\end{equation}
	for all $f\in B_{\varphi,\xi}^{p',\lambda}(X,\mu)$.
\end{theorem}

\begin{proof}
	We first prove the estimate for a single
	$(p',\lambda,\varphi,\xi)$-block. Let $b$ be such a block supported in a ball
	$B\in\mathfrak{B}$. By the definition of the grand block, for every
	$\delta>0$ there exists $\varepsilon\in(0,p-\xi)$ such that, with
	$
	s:=p-\varepsilon,
	$
	one has
	\begin{equation}\label{e4.block.maximal.4}
		\varphi(\varepsilon)^{-1}
		\mu(B)^{\lambda/s}
		\|b\|_{L^{s'}(B)}
		\leq 1+\delta .
	\end{equation}
	Define
	\begin{equation}\label{e4.block.maximal.5}
		\widetilde{b}:=
		\frac{{b}}{(1+\delta)\varphi(\varepsilon)} .
	\end{equation}
	Then $b$ is a fixed-exponent $(s',\lambda)$-block. Hence, by
	\cite[Lemma~5]{Shan2026Morrey}, or equivalently by
	\eqref{e4.block.maximal.2},
	\begin{equation}\label{e4.block.maximal.6}
		\|M_{\mathfrak B}\widetilde{b}\|_{B^{s',\lambda}(X,\mu)}
		\leq C_* .
	\end{equation}
	Since $M_{\mathfrak B}$ is positively homogeneous,
	\[
	M_{\mathfrak B}\widetilde{b}
	=
	(1+\delta)\varphi(\varepsilon)M_{\mathfrak B}b.
	\]
	Moreover, if $h\in B^{s',\lambda}(X,\mu)$, then
	$\varphi(\varepsilon)h\in B_{\varphi,\xi}^{p',\lambda}(X,\mu)$ and
	\begin{equation}\label{e4.block.maximal.7}
		\|\varphi(\varepsilon)h\|_{B_{\varphi,\xi}^{p',\lambda}(X,\mu)}
		\leq
		\|h\|_{B^{s',\lambda}(X,\mu)} .
	\end{equation}
	Applying this to $h=M_{\mathfrak B}a$, we obtain
	\begin{align}\label{e4.block.maximal.8}
		\|M_{\mathfrak B}\widetilde{b}\|_{B_{\varphi,\xi}^{p',\lambda}(X,\mu)}
		&=
		(1+\delta)
		\|\varphi(\varepsilon)M_{\mathfrak B}b\|
		_{B_{\varphi,\xi}^{p',\lambda}(X,\mu)}
		\nonumber\\
		&\leq
		(1+\delta)
		\|M_{\mathfrak B}b\|_{B^{s',\lambda}(X,\mu)}
		\nonumber\\
		&\leq
		(1+\delta)C_* .
	\end{align}
	Letting $\delta\to0$ gives
	\begin{equation}\label{e4.block.maximal.9}
		\|M_{\mathfrak B}\widetilde{b}\|_{B_{\varphi,\xi}^{p',\lambda}(X,\mu)}
		\leq C_* .
	\end{equation}
	
	Now let $f\in B_{\varphi,\xi}^{p',\lambda}(X,\mu)$. For any admissible block
	decomposition
	\begin{equation}\label{e4.block.maximal.10}
		f=\sum_{j=1}^{\infty}t_jb_j
		\quad \text{a.e. on } X,
	\end{equation}
	where $\{t_j\}\in\ell^1$ and each $b_j$ is a
	$(p',\lambda,\varphi,\xi)$-block, the sublinearity of $M_{\mathfrak B}$ gives
	\begin{equation}\label{e4.block.maximal.11}
		M_{\mathfrak B}f
		\leq
		\sum_{j=1}^{\infty}|t_j|M_{\mathfrak B}b_j
		\quad \text{a.e. on } X .
	\end{equation}
	Using the lattice property of the block space together with
	\eqref{e4.block.maximal.9}, we get
	\begin{align}\label{e4.block.maximal.12}
		\|M_{\mathfrak B}f\|_{B_{\varphi,\xi}^{p',\lambda}(X,\mu)}
		&\leq
		\sum_{j=1}^{\infty}|t_j|
		\|M_{\mathfrak B}b_j\|_{B_{\varphi,\xi}^{p',\lambda}(X,\mu)}
		\nonumber\\
		&\leq
		C_*\sum_{j=1}^{\infty}|t_j| .
	\end{align}
	Taking the infimum over all decompositions of $f$ yields
	\[
	\|M_{\mathfrak B}f\|_{B_{\varphi,\xi}^{p',\lambda}(X,\mu)}
	\leq
	C_*\|f\|_{B_{\varphi,\xi}^{p',\lambda}(X,\mu)} .
	\]
	This proves \eqref{e4.block.maximal.3}.
\end{proof}

\section{Properties of Bounded Oscillation Operators}

\begin{theorem}\label{t4.trunc.grand}
	Let $(X,\mu)$ be a measure space endowed with a ball-basis $\mathfrak{B}$.
	Assume that $1<\xi<r<\infty$, $0\leq\lambda<1$, and $\theta\geq0$.
	For $0<\varepsilon<r-\xi$, put $s_\varepsilon:=r-\varepsilon$.
	Let $T$ be a subadditive operator such that, for every
	$0<\varepsilon<r-\xi$, $T$ satisfies condition $(T1)$ with respect to the
	exponent $s_\varepsilon$ and satisfies the weak type
	$(s_\varepsilon,s_\varepsilon)$ estimate. Define
	\begin{equation}\label{e4.trunc.1}
		T^*f(x)
		:=
		\sup_{\substack{B\in\mathfrak{B}\\ x\in B}}
		\left|
		T\bigl(f\mathbf I_{X\setminus B^{[1]}}\bigr)(x)
		\right| .
	\end{equation}
	Assume moreover that
	\begin{equation}\label{e4.trunc.2}
		\mathscr K_G(T)
		:=
		\sup_{0<\varepsilon<r-\xi}
		\left(
		\mathscr C_1^{(\varepsilon)}(T)
		+
		\|T\|_{L^{s_\varepsilon}(X,\mu)
			\to L^{s_\varepsilon,\infty}(X,\mu)}
		\right)
		<\infty .
	\end{equation}
	Then $T^*$ satisfies the weak grand Morrey estimate
	\begin{equation}\label{e4.trunc.3}
		\|T^*f\|_{WM^{r,\lambda}_{\theta,\xi}(X,\mu)}
		\lesssim
		\mathscr K_G(T)
		\|f\|_{M^{r,\lambda}_{\theta,\xi}(X,\mu)} .
	\end{equation}
\end{theorem}

\begin{proof}
	Fix $0<\varepsilon<r-\xi$ and set $s_\varepsilon=r-\varepsilon$. By
	Karagulyan's fixed-exponent maximal truncation theorem, applied with the
	exponent $s_\varepsilon$, we have
	\begin{equation}\label{e4.trunc.4}
		\|T^*\|_{L^{s_\varepsilon}(X,\mu)
			\to L^{s_\varepsilon,\infty}(X,\mu)}
		\lesssim
		\mathscr C_1^{(\varepsilon)}(T)
		+
		\|T\|_{L^{s_\varepsilon}(X,\mu)
			\to L^{s_\varepsilon,\infty}(X,\mu)} .
	\end{equation}
	Hence, for every $h\in L^{s_\varepsilon}(X,\mu)$,
	\begin{equation}\label{e4.trunc.5}
		\|T^*h\|_{L^{s_\varepsilon,\infty}(X,\mu)}
		\lesssim
		\mathscr K_G(T)
		\|h\|_{L^{s_\varepsilon}(X,\mu)} .
	\end{equation}
	
	Applying \eqref{e4.trunc.5} to $h=f\mathbf I_B$, for any
	$B\in\mathfrak{B}$, gives
	\begin{equation}\label{e4.trunc.6}
		\|T^*(f\mathbf I_B)\|_{L^{s_\varepsilon,\infty}(X,\mu)}
		\lesssim
		\mathscr K_G(T)
		\|f\|_{L^{s_\varepsilon}(B)} .
	\end{equation}
	Therefore,
	\begin{equation}\label{e4.trunc.7}
		\|T^*f\|_{L^{s_\varepsilon,\infty}(B)}
		\lesssim
		\mathscr K_G(T)
		\|f\|_{L^{s_\varepsilon}(B)} .
	\end{equation}
	Consequently,
	\begin{equation}\label{e4.trunc.8}
		\mu(B)^{-\lambda/s_\varepsilon}
		\|T^*f\|_{L^{s_\varepsilon,\infty}(B)}
		\lesssim
		\mathscr K_G(T)
		\mu(B)^{-\lambda/s_\varepsilon}
		\|f\|_{L^{s_\varepsilon}(B)} .
	\end{equation}
	Multiplying by $\varepsilon^{\theta/s_\varepsilon}$ and taking the supremum
	over $B\in\mathfrak{B}$, we obtain
	\begin{equation}\label{e4.trunc.9}
		\varepsilon^{\theta/s_\varepsilon}
		\|T^*f\|_{WM^{s_\varepsilon,\lambda}(X,\mu)}
		\lesssim
		\mathscr K_G(T)
		\|f\|_{M^{r,\lambda}_{\theta,\xi}(X,\mu)} .
	\end{equation}
	Finally, taking the supremum over $0<\varepsilon<r-\xi$ yields
	\eqref{e4.trunc.3}.
\end{proof}

\begin{definition}\label{d4.3}
	Suppose that $(X,\mu)$ is equipped with a ball-basis
	$\mathfrak{B}$. Assume that
	$
	1\leq \xi<r<\infty, 0\leq\lambda<1, \theta\geq0.
	$
	For each $\varepsilon\in(0,r-\xi)$, set
	$
	s_\varepsilon=r-\varepsilon.
	$
	Consider a subadditive operator $T$. Given
	$B_1,B_2\in\mathfrak{B}$ with $B_1\subset B_2$, we introduce
	\begin{equation}\label{e4.25}
		\Delta_\varepsilon(B_1,B_2)
		:=
		\sup_{\substack{x\in B_1}}
		\frac{
			\left|
			T\!\left(
			f\mathbf I_{B_2^{[1]}\setminus B_1^{[1]}}
			\right)(x)
			\right|
		}{
			\langle f\rangle_{B_2^{[1]},s_\varepsilon}
		}.
	\end{equation}
	The corresponding grand oscillation increment is then given by
	\begin{equation}\label{e4.26}
		\Delta_G(B_1,B_2)
		:=
		\sup_{\varepsilon\in(0,r-\xi)}
		\Delta_\varepsilon(B_1,B_2).
	\end{equation}
\end{definition}

\begin{lemma}\label{t4.delta.grand}
	Suppose that $(X,\mu)$ is equipped with a ball-basis \(\mathfrak{B}\) and satisfies \(\mu(X)<\infty\), where
	$
	1\leq \xi<r<\infty,
	0\leq\lambda<1,
	\theta\geq0.
	$
	Let $T$ be subadditive. For each
	$\varepsilon\in(0,r-\xi)$, set
	$
	s_\varepsilon=r-\varepsilon.
	$
	Assume that, relative to the exponent $s_\varepsilon$, the operator
	$T$ fulfills $(T1)$ and $(T2)$ and admits the weak-type bound
	\[
	T:
	L^{s_\varepsilon}(X,\mu)
	\longrightarrow
	L^{s_\varepsilon,\infty}(X,\mu).
	\]
	Suppose in addition that
	\begin{equation}\label{e4.27}
		\mathscr{C}_G(T)
		:=
		\sup_{\varepsilon\in(0,r-\xi)}
		\left\{
		\mathscr{C}_1^{(\varepsilon)}(T)
		+
		\mathscr{C}_2^{(\varepsilon)}(T)
		+
		\|T\|_{
			L^{s_\varepsilon}(X,\mu)
			\to
			L^{s_\varepsilon,\infty}(X,\mu)}
		\right\}
		<\infty.
	\end{equation}
	Under these assumptions, the following estimates are valid.
	
	\begin{enumerate}[(1)]
		\item For any $E,F,G\in\mathfrak{B}$ satisfying
		$E\subset F\subset G$,
		\begin{equation}\label{e4.28}
			\Delta_G(E,F)
			\leq
			\Delta_G(E,G).
		\end{equation}
		
		\item Whenever $E,F\in\mathfrak{B}$ and $E\subset F$,
		\begin{equation}\label{e4.29}
			\Delta_G(E,F)
			\lesssim
			\mathscr{C}_G(T)
			\left(
			\frac{\mu(F)}{\mu(E)}
			\right)^{1/\xi}.
		\end{equation}
		
		\item Given $E,F,G\in\mathfrak{B}$ with
		$E\subset F\subset G$, one has
		\begin{equation}\label{e4.30}
			\Delta_G(E,G)
			\lesssim
			\left[
			\Delta_G(E,F)+\mathscr{C}_G(T)
			\right]
			\left(
			\frac{\mu(G)}{\mu(F)}
			\right)^{1/\xi}.
		\end{equation}
		
		\item For $E,F\in\mathfrak{B}$ with $E\subset F$ and any
		integer $k\geq1$,
		\begin{equation}\label{e4.31}
			\Delta_G(E,F^{[k]})
			\lesssim
			\mathcal{C}_0^{k/\xi}
			\left[
			\Delta_G(E,F)+\mathscr{C}_G(T)
			\right].
		\end{equation}
	\end{enumerate}
\end{lemma}

\begin{proof}
	Fix $0<\varepsilon<r-\xi$ and put
	$s_\varepsilon=r-\varepsilon$. For this fixed exponent, the corresponding
	statements are exactly the fixed-exponent estimates for $\Delta$ obtained in
	\cite{Karagulyan2019abstract}. Hence, for $E\subset F\subset G$, we have
	\[
	\Delta_\varepsilon(E,F)
	\leq
	\Delta_\varepsilon(E,G),
	\]
	and
	\[
	\Delta_\varepsilon(E,F)
	\lesssim
	\left(
	\mathscr C_1^{(\varepsilon)}(T)
	+
	\|T\|_{L^{s_\varepsilon}\to L^{s_\varepsilon,\infty}}
	\right)
	\left(\frac{\mu(F)}{\mu(E)}\right)^{1/s_\varepsilon}.
	\]
	Since $s_\varepsilon>\xi$ and $\mu(F)\geq\mu(E)$, we have
	\[
	\left(\frac{\mu(F)}{\mu(E)}\right)^{1/s_\varepsilon}
	\leq
	\left(\frac{\mu(F)}{\mu(E)}\right)^{1/\xi}.
	\]
	Taking the supremum over $0<\varepsilon<r-\xi$ gives
	\eqref{e4.28} and \eqref{e4.29}.
	
	Similarly, the fixed-exponent estimate gives
	\[
	\Delta_\varepsilon(E,G)
	\lesssim
	\left(
	\Delta_\varepsilon(E,F)
	+
	\mathscr C_1^{(\varepsilon)}(T)
	+
	\|T\|_{L^{s_\varepsilon}\to L^{s_\varepsilon,\infty}}
	\right)
	\left(\frac{\mu(G)}{\mu(F)}\right)^{1/s_\varepsilon}.
	\]
	Taking the supremum in $\varepsilon$ yields \eqref{e4.30}. Applying the same
	argument to $F^{[k]}$ and using
	\[
	\mu(F^{[k]})\leq \mathcal C_0^k\mu(F)
	\]
	gives \eqref{e4.31}. The proof is complete.
\end{proof}

\begin{theorem}\label{t4.grand.trunc.bo}
	Suppose that $(X,\mu)$ is equipped with a ball-basis \(\mathfrak{B}\) and satisfies \(\mu(X)<\infty\).
	Assume that $1<\xi<r<\infty$, $0\leq\lambda<1$, and $\theta\geq0$.
	For $0<\varepsilon<r-\xi$, put $s_\varepsilon:=r-\varepsilon$.
	Let $T$ be a subadditive operator such that, for every
	$0<\varepsilon<r-\xi$, $T$ is a $\mathcal{BO}$ operator with respect to
	$\mathfrak{B}$ and the exponent $s_\varepsilon$ and satisfies the weak
	$L^{s_\varepsilon}$ estimate. Assume also that
	\begin{equation}\label{e4.gtbo.1}
		\mathscr C_G(T)
		:=
		\sup_{0<\varepsilon<r-\xi}
		\left(
		\mathscr C_1^{(\varepsilon)}(T)
		+
		\mathscr C_2^{(\varepsilon)}(T)
		+
		\|T\|_{L^{s_\varepsilon}(X,\mu)
			\to L^{s_\varepsilon,\infty}(X,\mu)}
		\right)
		<\infty .
	\end{equation}
	Then, for every $0<\varepsilon<r-\xi$, the operator $T^*$ is a
	$\mathcal{BO}$ operator with respect to $\mathfrak{B}$ and the exponent
	$s_\varepsilon$. Moreover,
	\begin{equation}\label{e4.gtbo.3}
		\mathscr C_1^{(\varepsilon)}(T^*)
		\lesssim
		\mathscr C_1^{(\varepsilon)}(T)
		+
		\|T\|_{L^{s_\varepsilon}(X,\mu)
			\to L^{s_\varepsilon,\infty}(X,\mu)},
	\end{equation}
	and
	\begin{equation}\label{e4.gtbo.4}
		\mathscr C_2^{(\varepsilon)}(T^*)
		=
		\mathscr C_2^{(\varepsilon)}(T).
	\end{equation}
	In particular,
	\begin{equation}\label{e4.gtbo.5}
		\sup_{0<\varepsilon<r-\xi}
		\left(
		\mathscr C_1^{(\varepsilon)}(T^*)
		+
		\mathscr C_2^{(\varepsilon)}(T^*)
		\right)
		\lesssim
		\mathscr C_G(T).
	\end{equation}
	Furthermore, $T^*$ satisfies the weak grand Morrey estimate
	\begin{equation}\label{e4.gtbo.6}
		\|T^*f\|_{WM^{r,\lambda}_{\theta,\xi}(X,\mu)}
		\leq
		C\,\mathscr C_G(T)
		\|f\|_{M^{r,\lambda}_{\theta,\xi}(X,\mu)} .
	\end{equation}
\end{theorem}

\begin{proof}
	Fix $0<\varepsilon<r-\xi$ and set
	$s_\varepsilon=r-\varepsilon$. Since $T$ is a $\mathcal{BO}$ operator with
	respect to the exponent $s_\varepsilon$ and satisfies the weak
	$L^{s_\varepsilon}$ estimate, Karagulyan's fixed-exponent theorem for maximal
	truncations gives
	$
	T^*\in \mathcal{BO}_{\mathfrak B}
	$
	with respect to the same exponent $s_\varepsilon$, and
	\[
	\mathscr C_1^{(\varepsilon)}(T^*)
	\lesssim
	\mathscr C_1^{(\varepsilon)}(T)
	+
	\|T\|_{L^{s_\varepsilon}(X,\mu)
		\to L^{s_\varepsilon,\infty}(X,\mu)},
	\]
	while
	\[
	\mathscr C_2^{(\varepsilon)}(T^*)
	=
	\mathscr C_2^{(\varepsilon)}(T).
	\]
	Taking the supremum over $0<\varepsilon<r-\xi$ yields \eqref{e4.gtbo.5}.
	
	It remains to prove the weak grand Morrey estimate. Again by the
	fixed-exponent maximal truncation theorem, for every
	$0<\varepsilon<r-\xi$,
	\begin{equation}\label{e4.gtbo.7}
		\|T^*f\|_{WM^{s_\varepsilon,\lambda}(X,\mu)}
		\leq
		C
		\left(
		\mathscr C_1^{(\varepsilon)}(T)
		+
		\mathscr C_2^{(\varepsilon)}(T)
		+
		\|T\|_{L^{s_\varepsilon}(X,\mu)
			\to L^{s_\varepsilon,\infty}(X,\mu)}
		\right)
		\|f\|_{M^{s_\varepsilon,\lambda}(X,\mu)} .
	\end{equation}
	By the definition of the grand Morrey norm,
	\begin{equation}\label{e4.gtbo.8}
		\|f\|_{M^{s_\varepsilon,\lambda}(X,\mu)}
		\leq
		\varepsilon^{-\theta/s_\varepsilon}
		\|f\|_{M^{r,\lambda}_{\theta,\xi}(X,\mu)} .
	\end{equation}
	Combining \eqref{e4.gtbo.7} and \eqref{e4.gtbo.8}, we obtain
	\begin{equation}\label{e4.gtbo.9}
		\varepsilon^{\theta/s_\varepsilon}
		\|T^*f\|_{WM^{s_\varepsilon,\lambda}(X,\mu)}
		\leq
		C\,\mathscr C_G(T)
		\|f\|_{M^{r,\lambda}_{\theta,\xi}(X,\mu)} .
	\end{equation}
	Taking the supremum over $0<\varepsilon<r-\xi$ gives
	\eqref{e4.gtbo.6}. The proof is complete.
\end{proof}

\begin{theorem}\label{t4.grand.doubling}
	Let $(X,\mu)$ be a measure space with $\mu(X)<\infty$, and let
	$\mathfrak{B}$ be a doubling ball-basis on $X$ with doubling constant
	$\eta>0$. Let $1<\xi<r<\infty$, $0\leq\lambda<1$, and
	$\theta\geq0$. For $0<\varepsilon<r-\xi$, put
	$s_\varepsilon:=r-\varepsilon$. Let $T$ be a subadditive operator such that, for every
	$0<\varepsilon<r-\xi$, $T$ satisfies condition $(T1)$ with respect to the
	exponent $s_\varepsilon$. Assume also that
	\begin{equation}\label{e4.doubling.1}
		\mathscr{K}_G(T):=
		\sup_{0<\varepsilon<r-\xi}
		\left(
		\mathscr C_1^{(\varepsilon)}(T)
		+
		\|T\|_{L^{s_\varepsilon}(X,\mu)
			\to L^{s_\varepsilon,\infty}(X,\mu)}
		\right)
		<\infty .
	\end{equation}
	Then $T$ satisfies condition $(T2)$ uniformly for
	$0<\varepsilon<r-\xi$. More precisely,
	\begin{equation}\label{e4.doubling.2}
		\sup_{0<\varepsilon<r-\xi}
		\mathscr C_2^{(\varepsilon)}(T)
		\lesssim
		\sup_{0<\varepsilon<r-\xi}
		\eta^{1/s_\varepsilon}
		\left(
		\mathscr C_1^{(\varepsilon)}(T)
		+
		\|T\|_{L^{s_\varepsilon}(X,\mu)
			\to L^{s_\varepsilon,\infty}(X,\mu)}
		\right).
	\end{equation}
	In particular, since $s_\varepsilon>\xi$, we have
	\begin{equation}\label{e4.doubling.3}
		\sup_{0<\varepsilon<r-\xi}
		\mathscr C_2^{(\varepsilon)}(T)
		\lesssim
		\eta^{1/\xi} \mathscr{K}_G(T).
	\end{equation}
	Consequently, $T$ is a $\mathcal{BO}$ operator with respect to
	$\mathfrak{B}$ uniformly over the family of exponents
	$s_\varepsilon=r-\varepsilon$, $0<\varepsilon<r-\xi$.
\end{theorem}

\begin{proof}
	Fix $0<\varepsilon<r-\xi$ and set
	$s_\varepsilon=r-\varepsilon$. By assumption, $T$ satisfies condition $(T1)$
	with respect to the exponent $s_\varepsilon$ and is of weak type
	$(s_\varepsilon,s_\varepsilon)$. Since the ball-basis $\mathfrak{B}$ satisfies
	the doubling condition, Karagulyan's fixed-exponent theorem gives condition
	$(T2)$ for the same exponent. More precisely,
	\begin{equation}\label{e4.doubling.4}
		\mathscr C_2^{(\varepsilon)}(T)
		\lesssim
		\eta^{1/s_\varepsilon}
		\left(
		\mathscr C_1^{(\varepsilon)}(T)
		+
		\|T\|_{L^{s_\varepsilon}(X,\mu)
			\to L^{s_\varepsilon,\infty}(X,\mu)}
		\right).
	\end{equation}
	Taking the supremum over $0<\varepsilon<r-\xi$ yields
	\eqref{e4.doubling.2}. Since $s_\varepsilon>\xi$, we have
	\[
	\eta^{1/s_\varepsilon}\leq \eta^{1/\xi},
	\]
	whenever $\eta\geq1$. Combining this observation with
	\eqref{e4.doubling.1} yields \eqref{e4.doubling.3}. Hence the constants in
	condition $(T2)$ may be chosen independently of $\varepsilon$, which shows
	that $T$ is a $\mathcal{BO}$ operator uniformly for
	$s_\varepsilon=r-\varepsilon$.
\end{proof}

\begin{lemma}\label{l4.hatT}
	Suppose that $(X,\mu)$ is equipped with a ball-basis \(\mathfrak{B}\) and satisfies \(\mu(X)<\infty\).
	Assume that $1<\xi<r<\infty$, $0\leq\lambda<1$, and $\theta\geq0$.
	Let $T$ be a $\mathcal{BO}$ operator with respect to $\mathfrak{B}$ and assume
	that
	\[
	T:
	M^{r,\lambda}_{\theta,\xi}(X,\mu)
	\longrightarrow
	WM^{r,\lambda}_{\theta,\xi}(X,\mu)
	\]
	is bounded. Define
	\begin{equation}\label{e4.hatT.1}
		\widetilde{T} f(x)
		:=
		\max\left\{
		\mathscr C_G(T)M_{\mathfrak{B},r}f(x),\,|T^*f(x)|,\,
		|Tf(x)|	\right\}.
	\end{equation}
	Then $\widetilde T$ is bounded from
	$M^{r,\lambda}_{\theta,\xi}(X,\mu)$ to
	$WM^{r,\lambda}_{\theta,\xi}(X,\mu)$. More precisely,
	\begin{equation}\label{e4.hatT.2}
		\|\widetilde T f\|_{WM^{r,\lambda}_{\theta,\xi}(X,\mu)}
		\lesssim
		\mathscr C_G(T)
		\|f\|_{M^{r,\lambda}_{\theta,\xi}(X,\mu)} .
	\end{equation}
	Equivalently,
	\begin{equation}\label{e4.hatT.3}
		\|\widetilde T\|_
		{M^{r,\lambda}_{\theta,\xi}(X,\mu)
			\to WM^{r,\lambda}_{\theta,\xi}(X,\mu)}
		\lesssim
		\mathscr C_G(T).
	\end{equation}
\end{lemma}

\begin{proof}
	By the boundedness of $T$,
	\[
	\|Tf\|_{WM^{r,\lambda}_{\theta,\xi}(X,\mu)}
	\leq
	\|T\|_{M^{r,\lambda}_{\theta,\xi}
		\to WM^{r,\lambda}_{\theta,\xi}}
	\|f\|_{M^{r,\lambda}_{\theta,\xi}(X,\mu)} .
	\]
	By Theorem \ref{t4.trunc.grand}, the maximal truncation $T^*$ satisfies
	\[
	\|T_*f\|_{WM^{r,\lambda}_{\theta,\xi}(X,\mu)}
	\lesssim
	\mathscr C_G(T)
	\|f\|_{M^{r,\lambda}_{\theta,\xi}(X,\mu)} .
	\]
	Moreover, Theorem \ref{t4.1} gives
	\[
	\|M_{\mathfrak{B},r}f\|_{WM^{r,\lambda}_{\theta,\xi}(X,\mu)}
	\lesssim
	\|f\|_{M^{r,\lambda}_{\theta,\xi}(X,\mu)} .
	\]
	Since
	\[
	\widetilde T f
	\leq
	|Tf|+|T^*f|+\mathscr C_G(T)M_{\mathfrak{B},r}f,
	\]
	the quasi-triangle inequality in the weak grand Morrey space yields
	\[
	\|\widetilde T f\|_{WM^{r,\lambda}_{\theta,\xi}(X,\mu)}
	\lesssim
	\mathscr C_G(T)
	\|f\|_{M^{r,\lambda}_{\theta,\xi}(X,\mu)} .
	\]
	This proves the lemma.
\end{proof}

\section{Sparse Domination of $\mathcal{BO}$ Operators and Their Commutators}

We henceforth consider a measure space $(X,\mu)$ carrying a ball-basis
$\mathfrak{B}$. Let $T$ be a fixed $\mathfrak{BO}$ operator satisfying
\[
T:
M^{r,\lambda}_{\theta,\xi}(X,\mu)
\longrightarrow
WM^{r,\lambda}_{\theta,\xi}(X,\mu)
\]
boundedly.

\begin{lemma}{\rm\cite{Cao2024multilinear}}\label{l5.1}
	Let $t\geq 3\mathcal{C}_0^4$. Suppose that $B\in\mathfrak{B}$ and
	that $E\subset X$ is measurable with
	\[
	B\cap E\neq\varnothing,
	\qquad
	\frac{\mu(E)}{\mu(B)}\leq \frac{1}{t}.
	\]
	Then one can choose a subcollection
	$\widetilde{\mathfrak{B}}\subset\mathfrak{B}$ having the following
	properties:
	\begin{align}
		&F\cap E\cap B^{[1]}\neq\varnothing,
		\qquad
		F\in\widetilde{\mathfrak{B}},
		\label{5.1}\\
		&\mu\left(
		\left(E\cap B^{[1]}\right)
		\setminus
		\bigcup_{F\in\widetilde{\mathcal{B}}}F
		\right)=0,
		\label{5.2}\\
		&\mu\left(
		\bigcup_{F\in\widetilde{\mathfrak{B}}}F^{[1]}
		\right)
		\leq
		3\mathcal{C}_0^2\,t^{-1}\mu(B).
		\label{5.3}
	\end{align}
	Furthermore, associated with each
	$F\in\widetilde{\mathfrak{B}}$ there is a ball
	$\widetilde{F}\in\mathfrak{B}$ for which
	\begin{equation}\label{5.4}
		\widetilde{F}\setminus E\neq\varnothing,
		\qquad
		F^{[2]}\subset\widetilde{F}\subset B^{[1]},
		\qquad
		\Delta(F^{[2]},\widetilde{F})
		\lesssim
		\mathscr C_G(T).
	\end{equation}
\end{lemma}

\begin{lemma}{\rm\cite{Cao2024multilinear}}\label{l5.2}
	Fix $t\geq 3\mathcal C_0^4$ and $B_0\in\mathfrak B$.
	One may construct a collection
	$\mathcal G=\mathcal G(B_0)\subset\mathfrak B$ with the following
	property. Associated with each $C\in\mathcal G$ is a subcollection
	$\mathcal F_C\subset\mathcal G$ for which
	\begin{align}
		&C^{[1]}\cap B\neq\varnothing,
		\qquad B\in\mathcal F_C,
		\label{5.5}\\
		&\mu\left(
		\bigcup_{B\in\mathcal F_C}B^{[1]}
		\right)
		\leq
		3\mathcal C_0^2t^{-1}\mu(C),
		\label{5.6}\\
		&\widetilde T\!\left(f\mathbf I_{C^{[3]}}\right)(x)
		\lesssim
		\mathscr C_G(T)t^{1/r}
		\langle f\rangle_{C^{[3]},r} \qquad \text{for a.e. }
		x\in
		C^{[1]}\setminus
		\bigcup_{B\in\mathcal F_C}B.
		\label{5.7}
	\end{align}
	In addition, each $B\in\mathcal F_C$ admits a ball
	$\widehat B\in\mathfrak B$ and a point $y\in\widehat B$ satisfying
	\begin{align}
		&B^{[2]}
		\subset
		\widehat B
		\subset
		C^{[1]},
		\label{5.8}\\
		&\widetilde T\!\left(f\mathbf I_{C^{[3]}}\right)(y)
		\lesssim
		\mathscr C_G(T)t^{1/r}
		\langle f\rangle_{C^{[3]},r},
		\label{5.9}\\
		&\left|
		T\!\left(f\mathbf I_{\widehat B^{[1]}}\right)(x)
		-
		T\!\left(f\mathbf I_{B^{[3]}}\right)(x)
		\right|
		\lesssim
		\mathscr C_G(T)t^{1/r}
		\langle f\rangle_{C^{[3]},r},
		\qquad x\in B^{[2]}.
		\label{5.10}
	\end{align}
\end{lemma}

\begin{proof}[Proof of Theorem~\ref{t1.1}]
	Fix a constant $t>3\mathcal C_0^6$ and a reference ball
	$B_0\in\mathfrak B$. By Lemma~\ref{l5.2}, there exists a family
	$\mathcal G=\mathcal G(B_0)\subset\mathfrak B$ satisfying
	\eqref{5.5}--\eqref{5.10}. By the usual localization argument, it is enough
	to prove the desired estimate for $T(f\mathbf I_{B_0^{[3]}})$ on $B_0$.
	Thus, replacing $f$ by $f\mathbf I_{B_0^{[3]}}$, we may assume that
	$\operatorname{supp} f\subset B_0^{[3]}$.
	
	For each $B\in\mathcal G$, set
	\begin{equation}\label{5.11}
		r(B):=\left\lfloor
		\frac12\log_{\mathcal C_0}\mu(B)
		\right\rfloor .
	\end{equation}
	Let $k_0:=r(B_0)$ and define
	\[
	\mathcal G_{k_0}:=\{B_0\},
	\qquad
	\mathcal G_k:=\{B\in\mathcal G:r(B)=k\},
	\quad k<k_0 .
	\]
	Following the stopping-time construction in
	\cite[Lemmas~5.3--5.4]{Cao2024multilinear}, one can choose a subfamily
	\[
	\mathcal D\subset \mathcal G
	\]
	and decompose it as
	\[
	\mathcal D=\mathcal D_1\cup\mathcal D_2,
	\]
	where
	\[
	\mathcal D_1:=\{B\in\mathcal D:r(B)\ \text{is odd}\},
	\qquad
	\mathcal D_2:=\{B\in\mathcal D:r(B)\ \text{is even}\}.
	\]
	Moreover, both $\mathcal D_1$ and $\mathcal D_2$ are
	$\frac12$-sparse. Consequently,
	\begin{equation}\label{5.12}
		\mathcal S_i:=\{B^{[3]}:B\in\mathcal D_i\},
		\qquad i=1,2,
	\end{equation}
	are sparse families in $\mathfrak B$, with sparsity constant depending only
	on $\mathcal C_0$.
	
	By \cite[Lemma~5.4]{Cao2024multilinear}, there exists a null set $H_0$ such
	that, for every $B\in\mathcal D$,
	\begin{equation}\label{5.13}
		\widetilde T(f\mathbf I_{B^{[3]}})(x)
		\lesssim
		\mathscr C_G(T)\langle f\rangle_{B^{[3]},r},
		\qquad
		x\in
		\left(
		B^{[1]}
		\setminus
		\bigcup_{\substack{G\in\mathcal D\\ r(G)<r(B)}}G^{[1]}
		\right)\setminus H_0 .
	\end{equation}
	There is also a null set $H_1$ such that for every
	$x\in B_0\setminus(H_0\cup H_1)$, one can find a finite chain
	\[
	Q_0,Q_1,\ldots,Q_k\in\mathcal D
	\]
	satisfying
	\[
	Q_0=B_0,\qquad Q_{j+1}\in\mathcal F_{Q_j},
	\quad j=0,1,\ldots,k-1,
	\qquad Q_k=:Q,
	\]
	and
	\begin{equation}\label{5.14}
		x\in
		Q^{[1]}
		\setminus
		\bigcup_{\substack{G\in\mathcal D\\ r(G)<r(Q)}}G^{[1]} .
	\end{equation}
	For each $j=0,1,\ldots,k-1$, by \eqref{5.8}--\eqref{5.10}, there exist
	a ball $\widetilde Q_{j+1}\in\mathfrak B$ and a point
	$\xi_j\in\widetilde Q_{j+1}$ such that
	\begin{align}
		&Q_{j+1}^{[2]}\subset \widetilde Q_{j+1}\subset Q_j^{[1]},
		\label{5.15}\\
		&\widetilde T(f\mathbf I_{Q_j^{[3]}})(\xi_j)
		\lesssim
		\mathscr C_G(T)\langle f\rangle_{Q_j^{[3]},r},
		\label{5.16}\\
		&\left|
		T(f\mathbf I_{\widetilde Q_{j+1}^{[1]}})(x)
		-
		T(f\mathbf I_{Q_{j+1}^{[3]}})(x)
		\right|
		\lesssim
		\mathscr C_G(T)\langle f\rangle_{Q_j^{[3]},r},
		\qquad x\in Q_{j+1}^{[2]}.
		\label{5.17}
	\end{align}
	Since $x\in Q^{[1]}\subset Q_{j+1}^{[2]}$, \eqref{5.17} may be applied at
	the point $x$.
	
	We claim that
	\begin{equation}\label{5.18}
		\left|
		T(f\mathbf I_{Q_j^{[3]}})(x)
		-
		T(f\mathbf I_{Q_{j+1}^{[3]}})(x)
		\right|
		\lesssim
		\mathscr C_G(T)\langle f\rangle_{Q_j^{[3]},r},
		\qquad j=0,\ldots,k-1 .
	\end{equation}
	Indeed, write
	\begin{align}\label{5.19}
		&\left|
		T(f\mathbf I_{Q_j^{[3]}})(x)
		-
		T(f\mathbf I_{Q_{j+1}^{[3]}})(x)
		\right|
		\leq
		\mathcal I_1+\mathcal I_2+\mathcal I_3,
	\end{align}
	where
	\begin{align*}
		\mathcal I_1
		&:=
		\left|
		\bigl(
		T(f\mathbf I_{Q_j^{[3]}})
		-
		T(f\mathbf I_{\widetilde Q_{j+1}^{[1]}})
		\bigr)(x)
		-
		\bigl(
		T(f\mathbf I_{Q_j^{[3]}})
		-
		T(f\mathbf I_{\widetilde Q_{j+1}^{[1]}})
		\bigr)(\xi_j)
		\right|,\\
		\mathcal I_2
		&:=
		\left|
		T(f\mathbf I_{Q_j^{[3]}})(\xi_j)
		-
		T(f\mathbf I_{\widetilde Q_{j+1}^{[1]}})(\xi_j)
		\right|,\\
		\mathcal I_3
		&:=
		\left|
		T(f\mathbf I_{\widetilde Q_{j+1}^{[1]}})(x)
		-
		T(f\mathbf I_{Q_{j+1}^{[3]}})(x)
		\right|.
	\end{align*}
	Using condition $(T1)$ and \eqref{5.15}, we have
	\begin{align}\label{5.20}
		\mathcal I_1
		&\lesssim
		\mathscr C^{(\varepsilon)}_1(T)
		\langle f\mathbf I_{Q_j^{[3]}}\rangle_{\widetilde Q_{j+1}^{[1]},r}^{*}
		\nonumber\\
		&\lesssim
		\mathscr C_G(T)
		M_{\mathfrak B,r}(f\mathbf I_{Q_j^{[3]}})(\xi_j) \nonumber \\
		&\leq
		\widehat T(f\mathbf I_{Q_j^{[3]}})(\xi_j)
		\nonumber\\
		&\lesssim
		\mathscr C_G(T)\langle f\rangle_{Q_j^{[3]},r},
	\end{align}
	where the last inequality follows from \eqref{5.16}. Similarly, by the
	definition of $T_*$ and \eqref{5.16},
	\begin{equation}\label{5.21}
		\mathcal I_2
		\leq
		T_*(f\mathbf I_{Q_j^{[3]}})(\xi_j)
		\leq
		\widehat T(f\mathbf I_{Q_j^{[3]}})(\xi_j)
		\lesssim
		\mathscr C_G(T)\langle f\rangle_{Q_j^{[3]},r}.
	\end{equation}
	Finally, \eqref{5.17} gives
	\begin{equation}\label{5.22}
		\mathcal I_3
		\lesssim
		\mathscr C_G(T)\langle f\rangle_{Q_j^{[3]},r}.
	\end{equation}
	Combining \eqref{5.19}--\eqref{5.22} proves \eqref{5.18}.
	
	Using \eqref{5.13} for the terminal ball $Q=Q_k$ and summing
	\eqref{5.18} along the chain, we obtain
	\begin{align}\label{5.23}
		|Tf(x)|
		&=
		|T(f\mathbf I_{Q_0^{[3]}})(x)|
		\nonumber\\
		&\leq
		\sum_{j=0}^{k-1}
		\left|
		T(f\mathbf I_{Q_j^{[3]}})(x)
		-
		T(f\mathbf I_{Q_{j+1}^{[3]}})(x)
		\right|
		+
		|T(f\mathbf I_{Q^{[3]}})(x)|
		\nonumber\\
		&\lesssim
		\mathscr C_G(T)
		\sum_{j=0}^{k}\langle f\rangle_{Q_j^{[3]},r}
		\nonumber\\
		&\leq
		\mathscr C_G(T)
		\sum_{R\in\mathcal S_1\cup\mathcal S_2}
		\langle f\rangle_{R,r}\mathbf I_R(x).
	\end{align}
	Therefore,
	\begin{equation}\label{5.24}
		|Tf(x)|
		\lesssim
		\mathscr C_G(T)
		\left[
		\mathcal A_{\mathcal S^{(1)},r}f(x)
		+
		\mathcal A_{\mathcal S^{(2)},r}f(x)
		\right]
	\end{equation}
	for almost every $x\in B_0$. This proves the sparse domination of $T$.
	
	We now prove the corresponding sparse domination for the commutator. In this
	part we assume that $T$ is linear. Let $b\in L^1_{\mathrm{loc}}(X,\mu)$ and
	put
	\[
	[T,b]f:=bTf-T(bf).
	\]
	For $j=0,1,\ldots,k-1$, set
	\[
	c_j:=b_{Q_j^{[3]}}.
	\]
	Then
	\begin{align}\label{5.25}
		&[T,b](f\mathbf I_{Q_j^{[3]}})(x)
		-
		[T,b](f\mathbf I_{Q_{j+1}^{[3]}})(x)
		\nonumber\\
		&\quad =
		(b(x)-c_j)
		\left[
		T(f\mathbf I_{Q_j^{[3]}})(x)
		-
		T(f\mathbf I_{Q_{j+1}^{[3]}})(x)
		\right]
		\nonumber\\
		&\qquad -
		\left[
		T((b-c_j)f\mathbf I_{Q_j^{[3]}})(x)
		-
		T((b-c_j)f\mathbf I_{Q_{j+1}^{[3]}})(x)
		\right].
	\end{align}
	Applying \eqref{5.18} first to $f$ and then to $(b-c_j)f$, we get
	\begin{align}\label{5.26}
		&\left|
		[T,b](f\mathbf I_{Q_j^{[3]}})(x)
		-
		[T,b](f\mathbf I_{Q_{j+1}^{[3]}})(x)
		\right|
		\nonumber\\
		&\quad \lesssim
		\mathscr C_G(T)
		\left[
		|b(x)-b_{Q_j^{[3]}}|
		\langle f\rangle_{Q_j^{[3]},r}
		+
		\langle (b-b_{Q_j^{[3]}})f\rangle_{Q_j^{[3]},r}
		\right].
	\end{align}
	The terminal term is estimated in the same way by using \eqref{5.13}. Hence,
	for almost every $x\in B_0$,
	\begin{align}\label{5.27}
		|[T,b]f(x)|
		&\lesssim
		\mathscr C_G(T)
		\sum_{R\in\mathcal S_1\cup\mathcal S_2}
		\left[
		|b(x)-b_R|\langle f\rangle_{R,r}
		+
		\langle (b-b_R)f\rangle_{R,r}
		\right]\mathbf I_R(x).
	\end{align}
	Equivalently,
	\begin{align}\label{5.28}
		|[T,b]f(x)|
		&\lesssim
		\mathscr C_G(T)
		\left[\mathcal{A}_{\mathcal{S},b,r}^{1}f(x)
		+
		\mathcal{A}_{\mathcal{S},b,r}^{2}f(x)
		\right].
	\end{align}
	This proves the sparse domination of the commutator and completes the proof of
	Theorem~\ref{t1.1}.
\end{proof}

\section{Norm estimates}

\subsection{Proof of Theorem~\ref{t1.2}}

\begin{theorem}\label{t6.1}
	Suppose that $(X,\mu)$ is equipped with a ball-basis \(\mathfrak{B}\) and satisfies \(\mu(X)<\infty\). Assume that $1<p<\infty$,
	$0\leq\lambda<1$, $\theta\geq0$, and $1<\xi<p$.
	Suppose that, for every $0<\varepsilon<p-\xi$,
	\begin{equation}\label{E6.1-fixed}
		\|M_{\mathfrak{B}}\|_{
			M^{p-\varepsilon,\lambda}(X,\mu)
			\to
			M^{p-\varepsilon,\lambda}(X,\mu)}
		\leq
		\mathcal{C}_{p-\varepsilon,
			(p-\varepsilon)',\lambda},
	\end{equation}
	and that
	\begin{equation}\label{E6.1-uniform}
		\mathcal{C}_{p,\xi,\lambda}^{\,*}
		:=
		\sup_{0<\varepsilon<p-\xi}
		\mathcal{C}_{p-\varepsilon,
			(p-\varepsilon)',\lambda}
		<\infty.
	\end{equation}
	Then $M_{\mathfrak{B}}$ is bounded on
	$M^{p,\lambda}_{\theta,\xi}(X,\mu)$ and
	\begin{equation}\label{6.3}
		\|M_{\mathfrak{B}}\|_{
			M^{p,\lambda}_{\theta,\xi}(X,\mu)
			\to
			M^{p,\lambda}_{\theta,\xi}(X,\mu)}
		\leq
		\mathcal{C}_{p,\xi,\lambda}^{\,*}.
	\end{equation}
\end{theorem}

\begin{proof}
	Let $f\in M^{p,\lambda}_{\theta,\xi}(X,\mu)$. For
	$0<\varepsilon<p-\xi$, set $s_\varepsilon=p-\varepsilon$.
	By \cite[Theorem~4.1]{Shan2026Morrey}, or equivalently by
	the assumed estimate \eqref{E6.1-fixed}, we have
	\begin{equation}\label{E6.1-proof1}
		\|M_{\mathfrak{B}}f\|_
		{M^{s_\varepsilon,\lambda}(X,\mu)}
		\leq
		\mathcal{C}_{s_\varepsilon,
			s_\varepsilon',\lambda}
		\|f\|_{M^{s_\varepsilon,\lambda}(X,\mu)}.
	\end{equation}
	Multiplying both sides of \eqref{E6.1-proof1} by
	$\varepsilon^{\theta/s_\varepsilon}$ gives
	\begin{align}
		\varepsilon^{\frac{\theta}{s_\varepsilon}}
		\|M_{\mathfrak{B}}f\|_
		{M^{s_\varepsilon,\lambda}(X,\mu)}
		&\leq
		\mathcal{C}_{s_\varepsilon,
			s_\varepsilon',\lambda}
		\varepsilon^{\frac{\theta}{s_\varepsilon}}
		\|f\|_{M^{s_\varepsilon,\lambda}(X,\mu)}
		\nonumber\\
		&\leq
		\mathcal{C}_{p,\xi,\lambda}^{\,*}
		\|f\|_{M^{p,\lambda}_{\theta,\xi}(X,\mu)}.
		\label{E6.1-proof2}
	\end{align}
	Taking the supremum over $0<\varepsilon<p-\xi$ in
	\eqref{E6.1-proof2}, we obtain
	\[
	\|M_{\mathfrak{B}}f\|_
	{M^{p,\lambda}_{\theta,\xi}(X,\mu)}
	\leq
	\mathcal{C}_{p,\xi,\lambda}^{\,*}
	\|f\|_{M^{p,\lambda}_{\theta,\xi}(X,\mu)}.
	\]
	This proves \eqref{6.3}.
\end{proof}

\begin{theorem}\label{t6.3}
	Suppose that $(X,\mu)$ is equipped with a ball-basis \(\mathfrak{B}\) and satisfies \(\mu(X)<\infty\), and $\mathcal S\subset\mathfrak{B}$ be an
	$\eta$-sparse family, where $0<\eta<1$. Assume that
	$1<\xi<p\leq2$, $0\leq\lambda<1$, and $\theta\geq0$.
	For $0<\varepsilon<p-\xi$, set
	\[
	s_\varepsilon:=p-\varepsilon,
	\qquad
	s_\varepsilon'
	:=
	\frac{s_\varepsilon}{s_\varepsilon-1}.
	\]
	Suppose that the Hardy--Littlewood maximal operator satisfies
	\begin{equation}\label{e6.3.1}
		\|M_{\mathfrak B}f\|_{M^{s_\varepsilon,\lambda}(X,\mu)}
		\leq
		C_M(s_\varepsilon,\lambda)
		\|f\|_{M^{s_\varepsilon,\lambda}(X,\mu)}
	\end{equation}
	and
	\begin{equation}\label{e6.3.2}
		\|M_{\mathfrak B}g\|_{B^{s_\varepsilon',\lambda}(X,\mu)}
		\leq
		C_B(s_\varepsilon',\lambda)
		\|g\|_{B^{s_\varepsilon',\lambda}(X,\mu)}.
	\end{equation}
	Assume further that
	\begin{equation}\label{e6.3.3}
		\mathcal C_{p,\xi,\lambda}^{1}
		:=
		\sup_{0<\varepsilon<p-\xi}
		C_M(s_\varepsilon,\lambda)
		C_B(s_\varepsilon',\lambda)
		<\infty.
	\end{equation}
	Then $\mathcal A_{\mathcal S}$ is bounded on
	$M_{\theta,\xi}^{p,\lambda}(X,\mu)$ and
	\begin{equation}\label{e6.3.4}
		\|\mathcal A_{\mathcal S}\|_{
			M_{\theta,\xi}^{p,\lambda}(X,\mu)
			\to
			M_{\theta,\xi}^{p,\lambda}(X,\mu)}
		\lesssim
		\eta^{-1}
		\mathcal C_{p,\xi,\lambda}^{1}
		\leq
		\eta^{-\frac{1}{\xi-1}}
		\mathcal C_{p,\xi,\lambda}^{1}.
	\end{equation}
\end{theorem}

\begin{proof}
	Fix $0<\varepsilon<p-\xi$ and write
	$s=s_\varepsilon$. We first prove the corresponding
	fixed-exponent estimate
	\begin{equation}\label{e6.3.5}
		\|\mathcal A_{\mathcal S}f\|_{M^{s,\lambda}(X,\mu)}
		\lesssim
		\eta^{-1}
		C_M(s,\lambda)
		C_B(s',\lambda)
		\|f\|_{M^{s,\lambda}(X,\mu)}.
	\end{equation}
	
	Associate to each $B\in\mathcal S$ a measurable subset
	$E_B\subseteq B$ such that
	\[
	\mu(E_B)\geq \eta\,\mu(B),
	\]
	while the collection $\{E_B:B\in\mathcal S\}$ is pairwise disjoint.
	We may assume that $f\geq0$, since
	$\mathcal A_{\mathcal S}f=\mathcal A_{\mathcal S}(|f|)$.
	
	Let $g\in B^{s',\lambda}(X,\mu)$. Since
	$\mathcal A_{\mathcal S}$ is positive, Tonelli's theorem gives
	\begin{align}
		\int_X \mathcal A_{\mathcal S}f(x)|g(x)|\,d\mu(x)
		&=
		\sum_{B\in\mathcal S}
		\langle f\rangle_B
		\int_B |g(x)|\,d\mu(x)
		\nonumber\\
		&=
		\sum_{B\in\mathcal S}
		\langle f\rangle_B
		\langle |g|\rangle_B
		\mu(B).
		\label{e6.3.6}
	\end{align}
	Because $\mu(B)\leq\eta^{-1}\mu(E_B)$, we obtain
	\begin{align}
		\int_X \mathcal A_{\mathcal S}f\,|g|\,d\mu
		&\leq
		\eta^{-1}
		\sum_{B\in\mathcal S}
		\langle f\rangle_B
		\langle |g|\rangle_B
		\mu(E_B)
		\nonumber\\
		&\leq
		\eta^{-1}
		\sum_{B\in\mathcal S}
		\int_{E_B}
		M_{\mathfrak B}f(x)
		M_{\mathfrak B}(|g|)(x)\,d\mu(x)
		\nonumber\\
		&\leq
		\eta^{-1}
		\int_X
		M_{\mathfrak B}f(x)
		M_{\mathfrak B}(|g|)(x)\,d\mu(x).
		\label{e6.3.7}
	\end{align}
	By the H\"older-type inequality for Morrey spaces and their
	block spaces,
	\begin{align}
		\int_X \mathcal A_{\mathcal S}f\,|g|\,d\mu
		&\lesssim
		\eta^{-1}
		\|M_{\mathfrak B}f\|_{M^{s,\lambda}(X,\mu)}
		\|M_{\mathfrak B}(|g|)\|_
		{B^{s',\lambda}(X,\mu)}
		\nonumber\\
		&\leq
		\eta^{-1}
		C_M(s,\lambda)
		C_B(s',\lambda)
		\|f\|_{M^{s,\lambda}(X,\mu)}
		\|g\|_{B^{s',\lambda}(X,\mu)}.
		\label{e6.3.8}
	\end{align}
	Taking the supremum over all
	$g\in B^{s',\lambda}(X,\mu)$ satisfying
	$\|g\|_{B^{s',\lambda}(X,\mu)}\leq1$, and using the duality
	\[
	\bigl(B^{s',\lambda}(X,\mu)\bigr)^*
	=
	M^{s,\lambda}(X,\mu),
	\]
	we obtain \eqref{e6.3.5}.
	
	Multiplying \eqref{e6.3.5} by
	$\varepsilon^{\theta/s_\varepsilon}$ gives
	\begin{align}
		\varepsilon^{\frac{\theta}{s_\varepsilon}}
		\|\mathcal A_{\mathcal S}f\|_
		{M^{s_\varepsilon,\lambda}(X,\mu)}
		&\lesssim
		\eta^{-1}
		C_M(s_\varepsilon,\lambda)
		C_B(s_\varepsilon',\lambda)
		\varepsilon^{\frac{\theta}{s_\varepsilon}}
		\|f\|_{M^{s_\varepsilon,\lambda}(X,\mu)}
		\nonumber\\
		&\leq
		\eta^{-1}
		\mathcal C_{p,\xi,\lambda}^{1}
		\|f\|_{M_{\theta,\xi}^{p,\lambda}(X,\mu)}.
		\label{e6.3.9}
	\end{align}
	Taking the supremum over $0<\varepsilon<p-\xi$ yields
	\[
	\|\mathcal A_{\mathcal S}f\|_
	{M_{\theta,\xi}^{p,\lambda}(X,\mu)}
	\lesssim
	\eta^{-1}
	\mathcal C_{p,\xi,\lambda}^{1}
	\|f\|_{M_{\theta,\xi}^{p,\lambda}(X,\mu)}.
	\]
	
	Finally, since $1<\xi<p\leq2$, we have
	$1/(\xi-1)\geq1$. Hence, for $0<\eta<1$,
	\[
	\eta^{-1}
	\leq
	\eta^{-\frac{1}{\xi-1}}.
	\]
	This proves \eqref{e6.3.4}.
\end{proof}

\begin{remark}\label{r6.3}
	For each $0<\varepsilon<p-\xi$, the constants appearing in
	\eqref{e6.3.1} and \eqref{e6.3.2} are given by
	\[
	C_M(s_\varepsilon,\lambda)
	:=
	\|M_{\mathfrak B}\|_{
		M^{s_\varepsilon,\lambda}(X,\mu)
		\to
		M^{s_\varepsilon,\lambda}(X,\mu)}
	\]
	and
	\[
	C_B(s_\varepsilon',\lambda)
	:=
	\|M_{\mathfrak B}\|_{
		B^{s_\varepsilon',\lambda}(X,\mu)
		\to
		B^{s_\varepsilon',\lambda}(X,\mu)},
	\]
	respectively. Thus, $C_M(s_\varepsilon,\lambda)$ is the
	operator norm of the Hardy--Littlewood maximal operator on the
	fixed-exponent Morrey space
	$M^{s_\varepsilon,\lambda}(X,\mu)$, whereas
	$C_B(s_\varepsilon',\lambda)$ denotes its operator norm on the
	corresponding predual block space
	$B^{s_\varepsilon',\lambda}(X,\mu)$.
	These constants are independent of the functions under
	consideration, although they may depend on
	$s_\varepsilon$, $\lambda$, and the structural constants of the
	ball-basis.
	
	The fixed-exponent estimates \eqref{e6.3.1} and
	\eqref{e6.3.2} follow from the corresponding boundedness results
	for the Hardy--Littlewood maximal operator on Morrey spaces and
	their predual spaces; see, for example,
	\cite{Shan2026Morrey} and \cite{Karagulyan2019abstract},
	provided that all the hypotheses required in those references
	are satisfied.
	
	The uniformity condition \eqref{e6.3.3} is essential for passing
	from the family of fixed-exponent estimates to the grand Morrey
	estimate. More precisely, boundedness for each individual
	$s_\varepsilon$ does not by itself imply that
	\[
	\sup_{0<\varepsilon<p-\xi}
	C_M(s_\varepsilon,\lambda)
	C_B(s_\varepsilon',\lambda)
	<\infty.
	\]
	If explicit upper bounds for these two constants are available
	and are uniform for $\xi<s_\varepsilon<p$, then
	\eqref{e6.3.3} should be verified directly rather than imposed
	as an additional assumption.
\end{remark}

\begin{theorem}[Duality principle for sparse operators]\label{t6.4}
	Suppose that $(X,\mu)$ is equipped with a ball-basis \(\mathfrak{B}\) and satisfies \(\mu(X)<\infty\), and $\mathcal S\subset\mathfrak B$ be an
	$\eta$-sparse family, where $0<\eta<1$. Assume that $2<p<\infty$, $0\leq\lambda<1$,
	$\theta\geq0$, and $1<\xi<p$. Define
	\[
	\varphi(\varepsilon)
	:=
	\varepsilon^{\frac{\theta}{p-\varepsilon}},
	\qquad
	0<\varepsilon<p-\xi.
	\]
	Suppose that
	$B_{\varphi,\xi}^{p',\lambda}(X,\mu)$ is a predual of
	$M_{\theta,\xi}^{p,\lambda}(X,\mu)$ under the integral pairing
	\[
	\langle f,g\rangle
	:=
	\int_X f(x)g(x)\,d\mu(x).
	\]
	If $\mathcal A_{\mathcal S}$ is bounded on
	$B_{\varphi,\xi}^{p',\lambda}(X,\mu)$, then it is bounded on
	$M_{\theta,\xi}^{p,\lambda}(X,\mu)$. More precisely,
	\begin{equation}\label{E6.7}
		\|\mathcal A_{\mathcal S}\|_{
			M_{\theta,\xi}^{p,\lambda}(X,\mu)
			\to
			M_{\theta,\xi}^{p,\lambda}(X,\mu)}
		\lesssim
		\|\mathcal A_{\mathcal S}\|_{
			B_{\varphi,\xi}^{p',\lambda}(X,\mu)
			\to
			B_{\varphi,\xi}^{p',\lambda}(X,\mu)}.
	\end{equation}
	The implicit constant depends only on the constants in the
	Morrey--block duality.
\end{theorem}

\begin{proof}
	Let $f\in M_{\theta,\xi}^{p,\lambda}(X,\mu)$. Since
	$\mathcal A_{\mathcal S}$ is a positive operator, the
	Morrey--block duality gives
	\begin{align}
		\|\mathcal A_{\mathcal S}f\|_
		{M_{\theta,\xi}^{p,\lambda}(X,\mu)}
		&\lesssim
		\sup_{\substack{
				g\in B_{\varphi,\xi}^{p',\lambda}(X,\mu)\\
				\|g\|_{B_{\varphi,\xi}^{p',\lambda}(X,\mu)}
				\leq1}}
		\int_X
		\mathcal A_{\mathcal S}f(x)|g(x)|\,d\mu(x).
		\label{e6.4.1}
	\end{align}
	By the definition of $\mathcal A_{\mathcal S}$ and Tonelli's
	theorem,
	\begin{align}
		\int_X
		\mathcal A_{\mathcal S}f(x)|g(x)|\,d\mu(x)
		&=
		\sum_{B\in\mathcal S}
		\langle f\rangle_B
		\int_B |g(x)|\,d\mu(x)
		\nonumber\\
		&=
		\sum_{B\in\mathcal S}
		\frac{1}{\mu(B)}
		\left(\int_B|f(x)|\,d\mu(x)\right)
		\left(\int_B|g(x)|\,d\mu(x)\right)
		\nonumber\\
		&=
		\int_X
		|f(x)|\mathcal A_{\mathcal S}g(x)\,d\mu(x).
		\label{e6.4.2}
	\end{align}
	The H\"older-type inequality for Grand Morrey spaces and their
	block spaces therefore yields
	\begin{align}
		\int_X
		\mathcal A_{\mathcal S}f(x)|g(x)|\,d\mu(x)
		&\lesssim
		\|f\|_{M_{\theta,\xi}^{p,\lambda}(X,\mu)}
		\|\mathcal A_{\mathcal S}g\|_
		{B_{\varphi,\xi}^{p',\lambda}(X,\mu)}
		\nonumber\\
		&\leq
		\|\mathcal A_{\mathcal S}\|_{
			B_{\varphi,\xi}^{p',\lambda}(X,\mu)
			\to
			B_{\varphi,\xi}^{p',\lambda}(X,\mu)}
		\|f\|_{M_{\theta,\xi}^{p,\lambda}(X,\mu)}
		\|g\|_{B_{\varphi,\xi}^{p',\lambda}(X,\mu)}.
		\label{e6.4.3}
	\end{align}
	Substituting \eqref{e6.4.3} into \eqref{e6.4.1} and taking the
	supremum over all $g$ with
	$\|g\|_{B_{\varphi,\xi}^{p',\lambda}(X,\mu)}\leq1$, we obtain
	\[
	\|\mathcal A_{\mathcal S}f\|_
	{M_{\theta,\xi}^{p,\lambda}(X,\mu)}
	\lesssim
	\|\mathcal A_{\mathcal S}\|_{
		B_{\varphi,\xi}^{p',\lambda}(X,\mu)
		\to
		B_{\varphi,\xi}^{p',\lambda}(X,\mu)}
	\|f\|_{M_{\theta,\xi}^{p,\lambda}(X,\mu)}.
	\]
	This proves \eqref{E6.7}.
\end{proof}

\begin{theorem}\label{t6.5}
	Suppose that $(X,\mu)$ is equipped with a ball-basis \(\mathfrak{B}\) and satisfies \(\mu(X)<\infty\), and $\mathcal S\subset\mathfrak B$ be an
	$\eta$-sparse family, where $0<\eta<1$. Assume that
	$1<\xi<p<\infty$, $0\leq\lambda<1$, and $\theta\geq0$. Define
	\[
	\varphi(\varepsilon)
	:=
	\varepsilon^{\frac{\theta}{p-\varepsilon}},
	\qquad
	0<\varepsilon<p-\xi.
	\]
	Assume that one of the following conditions holds.
	
	\begin{enumerate}[(i)]
		\item If $1<\xi<p\leq2$, set
		\[
		s_\varepsilon:=p-\varepsilon,
		\qquad
		s_\varepsilon'
		:=
		\frac{s_\varepsilon}{s_\varepsilon-1}.
		\]
		Suppose that the maximal operator $M_{\mathfrak B}$ is
		bounded on both $M^{s_\varepsilon,\lambda}(X,\mu)$ and
		$B^{s_\varepsilon',\lambda}(X,\mu)$, and that
		\begin{equation}\label{e6.5.1}
			\mathcal C_{p,\xi,\lambda}^{1}
			:=
			\sup_{0<\varepsilon<p-\xi}
			C_M(s_\varepsilon,\lambda)
			C_B(s_\varepsilon',\lambda)
			<\infty.
		\end{equation}
		
		\item If $2<p<\infty$, suppose that
		$\mathcal A_{\mathcal S}$ is bounded on the block space $B_{\varphi,\xi}^{p',\lambda}(X,\mu)$, and set
		\begin{equation}\label{e6.5.2}
			\mathcal C_{p,\xi,\lambda}^{2}
			:=
			\|\mathcal A_{\mathcal S}\|_{
				B_{\varphi,\xi}^{p',\lambda}(X,\mu)
				\to
				B_{\varphi,\xi}^{p',\lambda}(X,\mu)}
			<\infty.
		\end{equation}
	\end{enumerate}
	
	Then $\mathcal A_{\mathcal S}$ is bounded on
	$M_{\theta,\xi}^{p,\lambda}(X,\mu)$. More precisely,
	\begin{equation}\label{e6.5.3}
		\|\mathcal A_{\mathcal S}\|_{
			M_{\theta,\xi}^{p,\lambda}(X,\mu)
			\to
			M_{\theta,\xi}^{p,\lambda}(X,\mu)}
		\lesssim
		\hat{\mathcal{C}}_{p,\xi,\lambda}:=
		\begin{cases}
			\eta^{-1}\mathcal C_{p,\xi,\lambda}^{1},
			&1<\xi<p\leq2,\\[4pt]
			\mathcal C_{p,\xi,\lambda}^{2},
			&2<p<\infty.
		\end{cases}
	\end{equation}
\end{theorem}

\begin{proof}
	We divide the proof into two cases.
	
	Suppose first that $1<\xi<p\leq2$. In this case, for every
	$0<\varepsilon<p-\xi$,
	\[
	1<\xi<s_\varepsilon=p-\varepsilon\leq2.
	\]
	Therefore, Theorem~\ref{t6.3} applies and gives
	\[
	\|\mathcal A_{\mathcal S}\|_{
		M_{\theta,\xi}^{p,\lambda}(X,\mu)
		\to
		M_{\theta,\xi}^{p,\lambda}(X,\mu)}
	\lesssim
	\eta^{-1}\mathcal C_{p,\xi,\lambda}^{1}.
	\]
	
	Now suppose that $2<p<\infty$. By assumption,
	$\mathcal A_{\mathcal S}$ is bounded on
	$B_{\varphi,\xi}^{p',\lambda}(X,\mu)$. Applying the duality
	principle in Theorem~\ref{t6.4}, we obtain
	\begin{align}
		\|\mathcal A_{\mathcal S}\|_{
			M_{\theta,\xi}^{p,\lambda}(X,\mu)
			\to
			M_{\theta,\xi}^{p,\lambda}(X,\mu)}
		&\lesssim
		\|\mathcal A_{\mathcal S}\|_{
			B_{\varphi,\xi}^{p',\lambda}(X,\mu)
			\to
			B_{\varphi,\xi}^{p',\lambda}(X,\mu)}
		\nonumber\\
		&=
		\mathcal C_{p,\xi,\lambda}^{2}.
		\label{e6.5.5}
	\end{align}
	The preceding arguments establish \eqref{e6.5.3} in both cases.
\end{proof}

\begin{proof}[Proof of Theorem~\ref{t1.2}]
	Invoking Theorem~\ref{t1.1}, we obtain two
	$\frac12$-sparse families
	$\mathcal S_1,\mathcal S_2\subset\mathfrak B$ for which
	\[
	|Tf(x)|
	\lesssim
	\mathscr C(T)
	\sum_{j=1}^{2}
	\mathcal A_{\mathcal S_j,r}f(x)
	\]
	for almost every $x\in X$. Taking the
	$M_{\theta,\xi}^{p,\lambda}(X,\mu)$ norm on both sides and
	applying Theorem~\ref{t6.5} to each sparse operator, we obtain
	\[
	\|Tf\|_{M_{\theta,\xi}^{p,\lambda}(X,\mu)}
	\lesssim
	\mathscr C(T)
	{\mathcal{\tilde{C}}}_{p,\xi,\lambda}
	\|f\|_{M_{\theta,\xi}^{p,\lambda}(X,\mu)}.
	\]
	This proves Theorem~\ref{t1.2}.
\end{proof}

\subsection{Proof of Theorem~\ref{t1.3}}

The estimates obtained above are valid without imposing any covering
multiplicity condition on the ball-basis. We next specialize to the
situation where $\mathfrak{B}$ enjoys the $N_0$-Besicovitch property.

\begin{lemma}[{\rm \cite[Theorem~6.3]{Karagulyan2019abstract}}]
	\label{l6.2}
	Let $(X,\mu)$ admit a ball-basis $\mathfrak{B}$ with Besicovitch
	constant $N_0$, and $\mu(X) < \infty$. For each $s\in(1,\infty)$, the associated
	Hardy--Littlewood maximal operator $M_{\mathfrak{B}}$ is bounded on
	$L^s(X,\mu)$ and obeys
	\begin{align}\label{6.2}
		\|M_{\mathfrak{B}}\|_
		{L^{s}(X,\mu)\to L^{s}(X,\mu)}
		\leq
		\mathcal{C}_{s}N_0^{1/s},
	\end{align}
	where the constant $\mathcal{C}_{s}>0$ depends only on $s$.
	Consequently, if $s=p-\varepsilon>1$, then
	\[
	\|M_{\mathfrak{B}}\|_
	{L^{p-\varepsilon}(X,\mu)\to L^{p-\varepsilon}(X,\mu)}
	\leq
	\mathcal{C}_{p-\varepsilon}
	N_0^{1/(p-\varepsilon)}.
	\]
\end{lemma}

\begin{theorem}\label{t6.2}
	Let $(X,\mu)$ admit a ball-basis $\mathfrak{B}$ with Besicovitch
	constant $N_0$, and $\mu(X) < \infty$.
	Assume that $1<p<\infty$, $0\leq\lambda<1$,
	$\theta\geq0$, and $1<\xi<p$. For each $0<\varepsilon<p-\xi$, suppose that
	\begin{equation}\label{E6.2-fixed}
		\|M_{\mathfrak{B}}\|_{
			M^{p-\varepsilon,\lambda}(X,\mu)
			\to
			M^{p-\varepsilon,\lambda}(X,\mu)}
		\leq
		\mathcal{C}_{p-\varepsilon,\lambda}
		N_0^{\frac{1}{p-\varepsilon}},
	\end{equation}
	where $\mathcal{C}_{p-\varepsilon,\lambda}>0$ is independent of
	$f$. Assume further that
	\begin{equation}\label{E6.2-uniform}
		\mathcal{C}_{p,\xi,\lambda}^{\,*, B}
		:=
		\sup_{0<\varepsilon<p-\xi}
		\mathcal{C}_{p-\varepsilon,\lambda}
		<\infty.
	\end{equation}
	Then $M_{\mathfrak{B}}$ is bounded on
	$M^{p,\lambda}_{\theta,\xi}(X,\mu)$ and
	\begin{equation}\label{E6.2-grand}
		\|M_{\mathfrak{B}}\|_{
			M^{p,\lambda}_{\theta,\xi}(X,\mu)
			\to
			M^{p,\lambda}_{\theta,\xi}(X,\mu)}
		\leq
		N_0^{\frac{1}{\xi}}
		\mathcal{C}_{p,\xi,\lambda}^{\,*, B}.
	\end{equation}
\end{theorem}

\begin{proof}
	Let $f\in M^{p,\lambda}_{\theta,\xi}(X,\mu)$. By the definition
	of the grand Morrey norm,
	\begin{equation}\label{E6.2-proof1}
		\|M_{\mathfrak{B}}f\|_
		{M^{p,\lambda}_{\theta,\xi}(X,\mu)}
		=
		\sup_{0<\varepsilon<p-\xi}
		\varepsilon^{\frac{\theta}{p-\varepsilon}}
		\|M_{\mathfrak{B}}f\|_
		{M^{p-\varepsilon,\lambda}(X,\mu)}.
	\end{equation}
	
	Applying the fixed-exponent estimate \eqref{E6.2-fixed}, we obtain
	\begin{align}
		\|M_{\mathfrak{B}}f\|_
		{M^{p,\lambda}_{\theta,\xi}(X,\mu)}
		&\leq
		\sup_{0<\varepsilon<p-\xi}
		\mathcal{C}_{p-\varepsilon,\lambda}
		N_0^{\frac{1}{p-\varepsilon}}
		\varepsilon^{\frac{\theta}{p-\varepsilon}}
		\|f\|_{M^{p-\varepsilon,\lambda}(X,\mu)}
		\nonumber\\
		&\leq
		\left(
		\sup_{0<\varepsilon<p-\xi}
		\mathcal{C}_{p-\varepsilon,\lambda}
		N_0^{\frac{1}{p-\varepsilon}}
		\right)
		\|f\|_{M^{p,\lambda}_{\theta,\xi}(X,\mu)}.
		\label{E6.2-proof2}
	\end{align}
	
	Since $p-\varepsilon>\xi$ and $N_0\geq1$, it follows that
	\begin{equation}\label{E6.2-proof3}
		N_0^{\frac{1}{p-\varepsilon}}
		\leq
		N_0^{\frac{1}{\xi}}.
	\end{equation}
	Consequently, by \eqref{E6.2-uniform},
	\begin{equation}\label{E6.2-proof4}
		\|M_{\mathfrak{B}}f\|_
		{M^{p,\lambda}_{\theta,\xi}(X,\mu)}
		\leq
		N_0^{\frac{1}{\xi}}
		\mathcal{C}_{p,\xi,\lambda}^{\,*, B}
		\|f\|_{M^{p,\lambda}_{\theta,\xi}(X,\mu)}.
	\end{equation}
	This proves \eqref{E6.2-grand}.
\end{proof}

\begin{remark}
	The fixed-exponent estimate \eqref{E6.2-fixed} may be obtained from
	the corresponding boundedness results for the Hardy--Littlewood
	maximal operator; see, for example,
	\cite[Theorem~4.1]{Shan2026Morrey} and
	\cite{Karagulyan2019abstract}, provided that all the hypotheses
	required there are satisfied.
	
	The uniformity condition \eqref{E6.2-uniform} is essential for
	passing from the family of fixed-exponent Morrey estimates to the
	grand Morrey estimate. If an explicit upper bound for
	$\mathcal{C}_{s,\lambda}$ is available for $\xi<s<p$, then
	\eqref{E6.2-uniform} should be verified directly rather than imposed
	as a separate assumption.
\end{remark}

\begin{theorem}\label{t6.6}
	Let $(X,\mu)$ admit a ball-basis $\mathfrak{B}$ with Besicovitch
	constant $N_0$, and $\mu(X) < \infty$
	and let $\mathcal S\subset\mathfrak B$ be a countable
	$\eta$-sparse family, where $0<\eta<1$.
	Assume that $1<\xi<p<\infty$, $0\leq\lambda<1$,
	and $\theta\geq0$. For $0<\varepsilon<p-\xi$, set
	$s_\varepsilon:=p-\varepsilon$.
	Suppose that the fixed-exponent maximal estimates
	\eqref{E6.2-fixed} and \eqref{e6.3.2} hold.
	Assume further that
	\begin{equation}\label{c2}
		\mathcal C_{p,\xi,\lambda}^{3}
		:=
		\sup_{0<\varepsilon<p-\xi}
		\mathcal C_{s_\varepsilon,\lambda}
		C_B(s_\varepsilon',\lambda)
		<\infty.
	\end{equation}
	Then $\mathcal A_{\mathcal S}$ is bounded on
	$M_{\theta,\xi}^{p,\lambda}(X,\mu)$, and
	\begin{align}\label{6.8}
		\|\mathcal A_{\mathcal S}\|_{
			M_{\theta,\xi}^{p,\lambda}(X,\mu)
			\to
			M_{\theta,\xi}^{p,\lambda}(X,\mu)}
		&\lesssim
		\eta^{-1}
		\sup_{0<\varepsilon<p-\xi}
		\left[
		N_0^{\frac{1}{s_\varepsilon}}
		\mathcal C_{s_\varepsilon,\lambda}
		C_B(s_\varepsilon',\lambda)
		\right]
		\nonumber\\
		&\leq
		\eta^{-1}N_0^{\frac{1}{\xi}}
		\mathcal C_{p,\xi,\lambda}^{3}.
	\end{align}
	Here the Morrey--block pairing is understood with its
	standard normalization; if equivalent norms are used,
	their equivalence constants are assumed to be uniform
	for $\xi<s_\varepsilon<p$.
\end{theorem}

\begin{proof}
	Fix $0<\varepsilon<p-\xi$ and write $s=s_\varepsilon$.
	We first establish the corresponding fixed-exponent estimate.
	
	Take $f\in M^{s,\lambda}(X,\mu)$. Since
	$
	\mathcal A_{\mathcal S}f = \mathcal A_{\mathcal S}(|f|),
	$
	it is enough to consider the case $f\geq0$. By the sparsity of
	$\mathcal S$, for every $B\in\mathcal S$ one may select a measurable
	subset $E_B\subseteq B$ such that
	\[
	\mu(E_B)\geq \eta\,\mu(B),
	\]
	and the family $\{E_B:B\in\mathcal S\}$ is pairwise disjoint.
	
	For any $g\in B^{s',\lambda}(X,\mu)$, Tonelli's theorem
	and the sparseness of $\mathcal S$ give
	\begin{align}
		\int_X\mathcal A_{\mathcal S}f\,|g|\,d\mu
		&=
		\sum_{B\in\mathcal S}
		\langle f\rangle_B
		\int_B|g|\,d\mu
		\nonumber\\
		&=
		\sum_{B\in\mathcal S}
		\langle f\rangle_B
		\langle |g|\rangle_B\mu(B)
		\nonumber\\
		&\leq
		\eta^{-1}
		\sum_{B\in\mathcal S}
		\langle f\rangle_B
		\langle |g|\rangle_B\mu(E_B)
		\nonumber\\
		&\leq
		\eta^{-1}
		\sum_{B\in\mathcal S}
		\int_{E_B}
		M_{\mathfrak B}f(x)M_{\mathfrak B}g(x)\,d\mu(x)
		\nonumber\\
		&\leq
		\eta^{-1}
		\int_XM_{\mathfrak B}f(x)M_{\mathfrak B}g(x)\,d\mu(x).
		\label{e6.6.1}
	\end{align}
	All integrands are nonnegative, so these identities and
	inequalities are valid initially in the extended sense.
	Here $M_{\mathfrak B}$ is defined using absolute values.
	
	By the Morrey--block H\"older inequality and the
	maximal estimates \eqref{E6.2-fixed} and \eqref{e6.3.2},
	\begin{align}
		\int_X\mathcal A_{\mathcal S}f\,|g|\,d\mu
		&\lesssim
		\eta^{-1}
		\|M_{\mathfrak B}f\|_{M^{s,\lambda}(X,\mu)}
		\|M_{\mathfrak B}g\|_{B^{s',\lambda}(X,\mu)}
		\nonumber\\
		&\leq
		\eta^{-1}N_0^{1/s}
		\mathcal C_{s,\lambda}C_B(s',\lambda)
		\|f\|_{M^{s,\lambda}(X,\mu)}
		\|g\|_{B^{s',\lambda}(X,\mu)}.
		\label{e6.6.2}
	\end{align}
	In particular, the integral on the left-hand side is finite.
	
	Taking the supremum over all
	$g\in B^{s',\lambda}(X,\mu)$ with
	$\|g\|_{B^{s',\lambda}(X,\mu)}\leq1$, and using the
	Morrey--block norm characterization for nonnegative
	measurable functions, with possibly infinite norms,
	we obtain
	\begin{equation}\label{e6.6.3}
		\|\mathcal A_{\mathcal S}f\|_{M^{s,\lambda}(X,\mu)}
		\lesssim
		\eta^{-1}N_0^{1/s}
		\mathcal C_{s,\lambda}C_B(s',\lambda)
		\|f\|_{M^{s,\lambda}(X,\mu)}.
	\end{equation}
	
	Now let $f\in M_{\theta,\xi}^{p,\lambda}(X,\mu)$.
	For every $0<\varepsilon<p-\xi$, the definition of the
	Grand Morrey norm implies that
	$f\in M^{s_\varepsilon,\lambda}(X,\mu)$.
	Multiplying \eqref{e6.6.3} by
	$\varepsilon^{\theta/s_\varepsilon}$ gives
	\begin{align*}
		\varepsilon^{\theta/s_\varepsilon}
		\|\mathcal A_{\mathcal S}f\|_
		{M^{s_\varepsilon,\lambda}(X,\mu)}
		&\lesssim
		\eta^{-1}N_0^{1/s_\varepsilon}
		\mathcal C_{s_\varepsilon,\lambda}
		C_B(s_\varepsilon',\lambda)
		\varepsilon^{\theta/s_\varepsilon}
		\|f\|_{M^{s_\varepsilon,\lambda}(X,\mu)}\\
		&\leq
		\eta^{-1}N_0^{1/s_\varepsilon}
		\mathcal C_{s_\varepsilon,\lambda}
		C_B(s_\varepsilon',\lambda)
		\|f\|_{M_{\theta,\xi}^{p,\lambda}(X,\mu)}.
	\end{align*}
	Taking the supremum over $0<\varepsilon<p-\xi$, we deduce
	\begin{align*}
		\|\mathcal A_{\mathcal S}f\|_
		{M_{\theta,\xi}^{p,\lambda}(X,\mu)}
		&\lesssim
		\eta^{-1}
		\sup_{0<\varepsilon<p-\xi}
		\left[
		N_0^{1/s_\varepsilon}
		\mathcal C_{s_\varepsilon,\lambda}
		C_B(s_\varepsilon',\lambda)
		\right]
		\|f\|_{M_{\theta,\xi}^{p,\lambda}(X,\mu)}.
	\end{align*}
	Finally, since $s_\varepsilon>\xi$ and $N_0\geq1$,
	we have $N_0^{1/s_\varepsilon}\leq N_0^{1/\xi}$.
	Using \eqref{c2}, we conclude that
	\[
	\|\mathcal A_{\mathcal S}f\|_
	{M_{\theta,\xi}^{p,\lambda}(X,\mu)}
	\lesssim
	\eta^{-1}N_0^{1/\xi}
	\mathcal C_{p,\xi,\lambda}^{3}
	\|f\|_{M_{\theta,\xi}^{p,\lambda}(X,\mu)}.
	\]
	This proves \eqref{6.8}.
\end{proof}

\begin{proof}[Proof of Theorem~\ref{t1.3}]
	By Theorem~\ref{t1.1}, there exist two $\frac12$-sparse
	families $\mathcal S_1,\mathcal S_2\subset\mathfrak B$ such that
	\[
	|Tf(x)|
	\lesssim
	\mathscr C(T)
	\sum_{j=1}^{2}
	\mathcal A_{\mathcal S_j,r}f(x)
	\]
	for almost every $x\in X$. Taking the
	$M_{\theta,\xi}^{p,\lambda}(X,\mu)$ norm on both sides and
	applying Theorem~\ref{t6.5} to each sparse operator, we obtain
	\[
	\|Tf\|_{M_{\theta,\xi}^{p,\lambda}(X,\mu)}
	\lesssim
	\mathscr C(T)
	\eta^{-1}N_0^{1/\xi}
	\mathcal C_{p,\xi,\lambda}^{3}
	\|f\|_{M_{\theta,\xi}^{p,\lambda}(X,\mu)}.
	\]
	This proves Theorem~\ref{t1.3}.
\end{proof}

\subsection{Proof of Theorem~\ref{t1.4}}

\begin{proof}[Proof of Theorem~\ref{t1.4}]
	Let
	\[
	s_\varepsilon:=r-\varepsilon,
	\qquad
	0<\varepsilon<r-\xi.
	\]
	Fix $f\in M_{\theta,\xi}^{r,\lambda}(X,\mu)$ and
	$b\in\operatorname{osc}_{\exp L}(X,\mu)$.
	
	We shall prove that
	\[
	\|[T,b]f\|_{M_{\theta,\xi}^{r,\lambda}(X,\mu)}
	\lesssim
	\mathscr C_G(T)
	\|b\|_{\operatorname{osc}_{\exp L}}
	\|f\|_{M_{\theta,\xi}^{r,\lambda}(X,\mu)}.
	\]
	
	Fix $\varepsilon\in(0,r-\xi)$ and $B_0\in\mathfrak B$.
	By the sparse domination for the commutator obtained in
	Theorem~\ref{t1.1}, there exist two $\frac{1}{2\mathcal{C}^3_0}$-sparse
	collections
	$
	\mathcal S_{B_0}^{(1)},
	\mathcal S_{B_0}^{(2)}
	\subset\mathfrak B
	$
	such that, for almost every $x\in B_0$,
	\begin{align}\label{comm-sparse-proof}
		|[T,b]f(x)|
		\lesssim
		\mathscr C_G(T)
		\sum_{j=1}^{2}
		\left[
		\mathcal A_{\mathcal S_{B_0}^{(j)},b,r}^{1}f(x)
		+
		\mathcal A_{\mathcal S_{B_0}^{(j)},b,r}^{2}f(x)
		\right].
	\end{align}
	Since $s_\varepsilon=r-\varepsilon\geq \xi\geq1$,
	$L^{s_\varepsilon}(B_0)$ is a normed space. Hence,
	by \eqref{comm-sparse-proof} and the triangle inequality,
	\begin{align*}
		\|[T,b]f\|_{L^{s_\varepsilon}(B_0)}
		&\lesssim
		\mathscr C_G(T)
		\sum_{j=1}^{2}
		\bigg(
		\|
		\mathcal A_{\mathcal S_{B_0}^{(j)},b,r}^{1}f
		\|_{L^{s_\varepsilon}(B_0)}
		+
		\|
		\mathcal A_{\mathcal S_{B_0}^{(j)},b,r}^{2}f
		\|_{L^{s_\varepsilon}(B_0)}
		\bigg).
	\end{align*}
	Multiplying both sides by
	$
	\varepsilon^{\frac{\theta}{s_\varepsilon}}
	\mu(B_0)^{-\frac{\lambda}{s_\varepsilon}},
	$
	we obtain
	\begin{align*}
		&
		\varepsilon^{\frac{\theta}{s_\varepsilon}}
		\mu(B_0)^{-\frac{\lambda}{s_\varepsilon}}
		\|[T,b]f\|_{L^{s_\varepsilon}(B_0)}
		\lesssim
		\mathscr C_G(T)
		\sum_{j=1}^{2}
		\varepsilon^{\frac{\theta}{s_\varepsilon}}
		\mu(B_0)^{-\frac{\lambda}{s_\varepsilon}}
		\bigg(
		\|
		\mathcal A_{\mathcal S_{B_0}^{(j)},b,r}^{1}f
		\|_{L^{s_\varepsilon}(B_0)}
		+
		\|
		\mathcal A_{\mathcal S_{B_0}^{(j)},b,r}^{2}f
		\|_{L^{s_\varepsilon}(B_0)}
		\bigg).
	\end{align*}
	By the definition of
	$M_{\theta,\xi}^{r,\lambda}(X,\mu)$, for $i=1,2$,
	\[
	\varepsilon^{\frac{\theta}{s_\varepsilon}}
	\mu(B_0)^{-\frac{\lambda}{s_\varepsilon}}
	\|
	\mathcal A_{\mathcal S_{B_0}^{(j)},b,r}^{i}f
	\|_{L^{s_\varepsilon}(B_0)}
	\leq
	\|
	\mathcal A_{\mathcal S_{B_0}^{(j)},b,r}^{i}f
	\|_{M_{\theta,\xi}^{r,\lambda}(X,\mu)}.
	\]
	Therefore,
	\begin{align*}
		\varepsilon^{\frac{\theta}{s_\varepsilon}}
		\mu(B_0)^{-\frac{\lambda}{s_\varepsilon}}
		\|[T,b]f\|_{L^{s_\varepsilon}(B_0)}
		\lesssim
		\mathscr C_G(T)
		\sum_{j=1}^{2}\sum_{i=1}^{2}
		\|
		\mathcal A_{\mathcal S_{B_0}^{(j)},b,r}^{i}f
		\|_{M_{\theta,\xi}^{r,\lambda}(X,\mu)}.
	\end{align*}
	Using the boundedness of the commutator sparse operators
	established previously, we have, uniformly with respect to
	every $\frac{1}{2\mathcal{C}^3_0}$-sparse collection $\mathcal S$,
	\[
	\|
	\mathcal A_{\mathcal S,b,r}^{i}f
	\|_{M_{\theta,\xi}^{r,\lambda}(X,\mu)}
	\lesssim
	\|b\|_{\operatorname{osc}_{\exp L}(X,\mu)}
	\|f\|_{M_{\theta,\xi}^{r,\lambda}(X,\mu)},
	\qquad i=1,2.
	\]
	Hence
	\begin{align*}
		\varepsilon^{\frac{\theta}{s_\varepsilon}}
		\mu(B_0)^{-\frac{\lambda}{s_\varepsilon}}
		\|[T,b]f\|_{L^{s_\varepsilon}(B_0)}
		\lesssim
		\mathscr C_G(T)
		\|b\|_{\operatorname{osc}_{\exp L}(X,\mu)}
		\|f\|_{M_{\theta,\xi}^{r,\lambda}(X,\mu)}.
	\end{align*}
	The implicit constant is independent of
	$\varepsilon$, $B_0$, $f$, and $b$.
	
	We now take the supremum over $B_0\in\mathfrak B$.
	This gives
	\begin{align*}
		\varepsilon^{\frac{\theta}{s_\varepsilon}}
		\|[T,b]f\|_{M^{s_\varepsilon,\lambda}(X,\mu)}
		\lesssim
		\mathscr C_G(T)
		\|b\|_{\operatorname{osc}_{\exp L}(X,\mu)}
		\|f\|_{M_{\theta,\xi}^{r,\lambda}(X,\mu)}.
	\end{align*}
	Finally, taking the supremum over
	$0<\varepsilon<r-\xi$, we obtain
	\[
	\|[T,b]f\|_{M_{\theta,\xi}^{r,\lambda}(X,\mu)}
	\lesssim
	\mathscr C_G(T)
	\|b\|_{\operatorname{osc}_{\exp L}(X,\mu)}
	\|f\|_{M_{\theta,\xi}^{r,\lambda}(X,\mu)}.
	\]
	Since $f\in M_{\theta,\xi}^{r,\lambda}(X,\mu)$ was arbitrary,
	it follows that
	\[
	\|[T,b]\|_{
		M_{\theta,\xi}^{r,\lambda}(X,\mu)
		\to
		M_{\theta,\xi}^{r,\lambda}(X,\mu)}
	\lesssim
	\mathscr C_G(T)
	\|b\|_{\operatorname{osc}_{\exp L}(X,\mu)}.
	\]
	This proves the theorem.
\end{proof}

\section{Applications}

\subsection{Maximal operators}

\begin{theorem}\label{t7.1}
	Suppose that $(X,\mu)$ is equipped with a ball-basis \(\mathfrak{B}\) and satisfies \(\mu(X)<\infty\). Assume that
	$
	1<r<\infty, 0\leq\lambda<1, \theta\geq0, 1<\xi<r-1.
	$
	Then the Hardy--Littlewood maximal operator
	\[
	M_{\mathfrak{B}}f(x)
	:=
	\sup_{\substack{B\in\mathfrak{B}\\x\in B}}
	\frac{1}{\mu(B)}
	\int_B |f(y)|\,d\mu(y)
	\]
	is a $\mathcal{BO}$ operator with respect to
	$\mathfrak{B}$ in the sense of Definition~\ref{D2.6}.
\end{theorem}

\begin{proof}
	For each $0<\varepsilon<r-\xi$, set
	$
	s_\varepsilon:=r-\varepsilon.
	$
	Since $s_\varepsilon>\xi>1$, H\"older's inequality yields
	\begin{equation}\label{e7.1}
		\langle f\rangle_{B,1}
		\leq
		\langle f\rangle_{B,s_\varepsilon}
	\end{equation}
	for every $B\in\mathfrak{B}$.
	Moreover, $M_{\mathfrak{B}}$ is subadditive. We therefore only
	need to verify conditions $(T1)$ and $(T2)$.
	
	We first prove $(T1)$. Fix $B_0\in\mathfrak{B}$ and let
	$x,y\in B_0$. Put
	\[
	g:=f\mathbf I_{X\setminus B_0^{[1]}}.
	\]
	Without loss of generality, suppose that
	\[
	M_{\mathfrak{B}}g(x)
	\geq
	M_{\mathfrak{B}}g(y).
	\]
	For any $\delta>0$, by the definition of
	$M_{\mathfrak{B}}$, there exists a ball
	$B_1\in\mathfrak{B}$ containing $x$ such that
	\begin{equation}\label{e7.2}
		M_{\mathfrak{B}}g(x)
		\leq
		\frac{1}{\mu(B_1)}
		\int_{B_1}|g|\,d\mu+\delta.
	\end{equation}
	
	We distinguish two cases. If
	$\mu(B_1)\leq\mu(B_0)$, then
	$B_1\cap B_0\neq\varnothing$, and the two-balls relation gives
	\[
	B_1\subset B_0^{[1]}.
	\]
	Since $g=0$ on $B_0^{[1]}$, it follows that
	\[
	\int_{B_1}|g|\,d\mu=0.
	\]
	Hence, by \eqref{e7.2},
	\[
	0\leq
	M_{\mathfrak{B}}g(x)-M_{\mathfrak{B}}g(y)
	\leq\delta.
	\]
	
	Suppose now that
	$\mu(B_1)>\mu(B_0)$. Since
	$B_1\cap B_0\neq\varnothing$, the two-balls relation yields
	\[
	B_0\subset B_1^{[1]}.
	\]
	Using the hull property
	$\mu(B_1^{[1]})\leq\mathcal C_0\mu(B_1)$, we obtain
	\begin{align*}
		\frac{1}{\mu(B_1)}
		\int_{B_1}|g|\,d\mu
		&\leq
		\frac{1}{\mu(B_1)}
		\int_{B_1}|f|\,d\mu
		\\
		&\leq
		\frac{\mu(B_1^{[1]})}{\mu(B_1)}
		\frac{1}{\mu(B_1^{[1]})}
		\int_{B_1^{[1]}}|f|\,d\mu
		\\
		&\leq
		\mathcal C_0
		\langle f\rangle_{B_1^{[1]},1}
		\\
		&\leq
		\mathcal C_0
		\langle f\rangle^*_{B_0,s_\varepsilon}.
	\end{align*}
	Consequently,
	\[
	M_{\mathfrak{B}}g(x)
	-
	M_{\mathfrak{B}}g(y)
	\leq
	\mathcal C_0
	\langle f\rangle^*_{B_0,s_\varepsilon}
	+\delta.
	\]
	Letting $\delta\to0$ and interchanging $x$ and $y$ if necessary,
	we conclude that
	\[
	\sup_{x,y\in B_0}
	\left|
	M_{\mathfrak{B}}
	(f\mathbf I_{X\setminus B_0^{[1]}})(x)
	-
	M_{\mathfrak{B}}
	(f\mathbf I_{X\setminus B_0^{[1]}})(y)
	\right|
	\leq
	\mathcal C_0
	\langle f\rangle^*_{B_0,s_\varepsilon}.
	\]
	Thus condition $(T1)$ holds, and we may take
	\begin{equation}\label{e7.3}
		\mathscr C_1^{(\varepsilon)}
		(M_{\mathfrak{B}})
		\leq\mathcal C_0.
	\end{equation}
	
	We next verify $(T2)$. Let $B_0\in\mathfrak{B}$ satisfy
	$B_0^{[1]}\neq X$, and define
	\[
	\mathcal G(B_0)
	:=
	\left\{
	B\in\mathfrak{B}:
	B\cap B_0\neq\varnothing,\ 
	\mu(B)>\mu(B_0)
	\right\}.
	\]
	Set
	\[
	\gamma
	:=
	\inf_{B\in\mathcal G(B_0)}\mu(B).
	\]
	The family $\mathcal G(B_0)$ is nonempty. Indeed, choose
	$x_0\in B_0$ and
	$y_0\in X\setminus B_0^{[1]}$. By the ball-basis property,
	there exists a ball containing both $x_0$ and $y_0$.
	Its measure must be strictly larger than $\mu(B_0)$;
	otherwise, the two-balls relation would imply that this ball is
	contained in $B_0^{[1]}$, which contradicts
	$y_0\notin B_0^{[1]}$.
	
	Choose $B_1\in\mathcal G(B_0)$ such that
	\[
	\gamma\leq\mu(B_1)<2\gamma
	\]
	and set
	\[
	B_2:=B_1^{[1]}.
	\]
	Since $B_1\cap B_0\neq\varnothing$ and
	$\mu(B_0)<\mu(B_1)$, the two-balls relation gives
	\[
	B_0\subset B_1^{[1]}=B_2.
	\]
	This inclusion is strict. Indeed, if $B_2=B_0$, then
	$B_1\subset B_0$, which would imply
	$\mu(B_1)\leq\mu(B_0)$, a contradiction.
	
	Now put
	\[
	h
	:=
	f\mathbf I_{B_2^{[1]}\setminus B_0^{[1]}}
	\]
	and fix $x\in B_0$. For an arbitrary $\delta>0$, choose
	$B_3\in\mathfrak{B}$ containing $x$ such that
	\begin{equation}\label{e7.4}
		M_{\mathfrak{B}}h(x)
		\leq
		\frac{1}{\mu(B_3)}
		\int_{B_3}|h|\,d\mu+\delta.
	\end{equation}
	
	If $\mu(B_3)\leq\mu(B_0)$, then
	$B_3\cap B_0\neq\varnothing$, and hence
	$
	B_3\subset B_0^{[1]}.
	$
	Therefore,
	\[
	\int_{B_3}|h|\,d\mu=0.
	\]
	It remains to consider the case
	$\mu(B_3)>\mu(B_0)$. In this case
	$B_3\in\mathcal G(B_0)$, and hence
	\[
	\mu(B_3)\geq\gamma
	>
	\frac{\mu(B_1)}{2}.
	\]
	On the other hand,
	\[
	B_2^{[1]}=B_1^{[2]},
	\]
	so the hull property gives
	\[
	\mu(B_2^{[1]})
	=
	\mu(B_1^{[2]})
	\leq
	\mathcal C_0^2\mu(B_1).
	\]
	Consequently,
	\[
	\mu(B_3)
	>
	\frac{\mu(B_2^{[1]})}
	{2\mathcal C_0^2}.
	\]
	It follows that
	\begin{align*}
		\frac{1}{\mu(B_3)}
		\int_{B_3}|h|\,d\mu
		&\leq
		\frac{1}{\mu(B_3)}
		\int_{B_2^{[1]}}|f|\,d\mu
		\\
		&\leq
		2\mathcal C_0^2
		\frac{1}{\mu(B_2^{[1]})}
		\int_{B_2^{[1]}}|f|\,d\mu
		\\
		&=
		2\mathcal C_0^2
		\langle f\rangle_{B_2^{[1]},1}
		\\
		&\leq
		2\mathcal C_0^2
		\langle f\rangle_{B_2^{[1]},s_\varepsilon}.
	\end{align*}
	Combining this estimate with \eqref{e7.4} and letting
	$\delta\to0$, we obtain
	\[
	\sup_{x\in B_0}
	M_{\mathfrak{B}}
	\bigl(
	f\mathbf I_{B_2^{[1]}\setminus B_0^{[1]}}
	\bigr)(x)
	\leq
	2\mathcal C_0^2
	\langle f\rangle_{B_2^{[1]},s_\varepsilon}.
	\]
	Thus condition $(T2)$ is satisfied, and we may choose
	\begin{equation}\label{e7.5}
		\mathscr C_2^{(\varepsilon)}
		(M_{\mathfrak{B}})
		\leq
		2\mathcal C_0^2.
	\end{equation}
	
	Finally, the constants in \eqref{e7.3} and \eqref{e7.5}
	are independent of $\varepsilon$. Therefore,
	\[
	\sup_{0<\varepsilon<r-\xi}
	\left(
	\mathscr C_1^{(\varepsilon)}
	(M_{\mathfrak{B}})
	+
	\mathscr C_2^{(\varepsilon)}
	(M_{\mathfrak{B}})
	\right)
	\leq
	\mathcal C_0+2\mathcal C_0^2
	<\infty.
	\]
	Hence $M_{\mathfrak{B}}$ is a $\mathcal{BO}$ operator with
	respect to $\mathfrak{B}$ in the sense of
	Definition~\ref{D2.6}.
\end{proof}

\begin{theorem}
	Suppose that $(X,\mu)$ is equipped with a ball-basis \(\mathfrak{B}\) and satisfies \(\mu(X)<\infty\). Suppose that
	$
	1<p<\infty,  
	0\leq\lambda<1,  
	\theta\geq 0,  
	1<\xi<p-1.
	$
	For every $0<\varepsilon<p-\xi$, one has
	\begin{align*}
		\|M_{\mathfrak{B},p}\|_{
			M^{p,\lambda}_{\theta,\xi}(X,\mu)
			\to
			M^{p,\lambda}_{\theta,\xi}(X,\mu)}
		\lesssim
		\mathscr C_G (M_{\mathfrak{B},p})\,
		\widehat{\mathcal{C}}_{p,\xi,\lambda}.
	\end{align*}
	Moreover, when $\mathfrak{B}$ has the $N_0$-Besicovitch property,
	we have the sharper estimate
	\begin{align*}
		\|M_{\mathfrak{B},p}\|_{
			M^{p,\lambda}_{\theta,\xi}(X,\mu)
			\to
			M^{p,\lambda}_{\theta,\xi}(X,\mu)}
		\lesssim
		\mathscr C_G (M_{\mathfrak{B},p})\,
		\eta^{-1}N_0^{1/\xi}
		\mathcal{C}_{p,\xi,\lambda}^{3}.
	\end{align*}
\end{theorem}

\begin{proof}
	The result follows directly from Theorems \ref{t1.2}, \ref{t1.3}, and \ref{t7.1}.
\end{proof}

\subsection{Maximally Modulated Operators}  

\begin{theorem}\label{t7.modulated}
	Let $(X,\mu)$ be a measure space equipped with a ball-basis
	$\mathfrak{B}$. Assume that
	$
	1<r<\infty, 0\leq\lambda<1, \theta\geq0, 1<\xi<r-1,
	$
	and, for each $0<\varepsilon<r-\xi$, set
	$
	s_\varepsilon:=r-\varepsilon.
	$
	Let $\{T_\alpha\}_{\alpha\in\mathcal I}$ be a family of
	$\mathcal{BO}$ operators with respect to $\mathfrak{B}$ in the
	sense of Definition~\ref{D2.6}. Suppose that, for every
	$0<\varepsilon<r-\xi$, each $T_\alpha$ is of weak type
	$(s_\varepsilon,s_\varepsilon)$ and that
	\begin{align}\label{e7.uniform.family}
		\sup_{0<\varepsilon<r-\xi}
		\sup_{\alpha\in\mathcal I}
		\bigg(
		\mathscr C_1^{(\varepsilon)}(T_\alpha)
		+
		\mathscr C_2^{(\varepsilon)}(T_\alpha)
		+
		\|T_\alpha\|_{
			L^{s_\varepsilon}(X,\mu)
			\to
			L^{s_\varepsilon,\infty}(X,\mu)}
		\bigg)
		<\infty.
	\end{align}
	Define
	\[
	\mathcal Tf(x)
	:=
	\sup_{\alpha\in\mathcal I}|T_\alpha f(x)|,
	\]
	and assume that $\mathcal Tf$ is measurable. Then
	$\mathcal T$ is also a $\mathcal{BO}$ operator with respect to
	$\mathfrak{B}$. Moreover, for every
	$0<\varepsilon<r-\xi$,
	\begin{align}
		\mathscr C_1^{(\varepsilon)}(\mathcal T)
		&\lesssim
		\sup_{\alpha\in\mathcal I}
		\mathscr C_1^{(\varepsilon)}(T_\alpha),
		\label{e7.mod.c1}
		\\
		\mathscr C_2^{(\varepsilon)}(\mathcal T)
		&\lesssim
		\sup_{\alpha\in\mathcal I}
		\bigg(
		\mathscr C_1^{(\varepsilon)}(T_\alpha)
		+
		\mathscr C_2^{(\varepsilon)}(T_\alpha)
		+
		\|T_\alpha\|_{
			L^{s_\varepsilon}(X,\mu)
			\to
			L^{s_\varepsilon,\infty}(X,\mu)}
		\bigg).
		\label{e7.mod.c2}
	\end{align}
	In particular,
	\[
	\sup_{0<\varepsilon<r-\xi}
	\left(
	\mathscr C_1^{(\varepsilon)}(\mathcal T)
	+
	\mathscr C_2^{(\varepsilon)}(\mathcal T)
	\right)
	<\infty.
	\]
\end{theorem}

\begin{theorem}\label{t7.modulated}
	Let $(X,\mu)$ be a measure space equipped with a ball-basis
	$\mathfrak{B}$ and suppose that $\mu(X)<\infty$.
	Assume that
	$
	1<r<\infty, 0\leq\lambda<1,\theta\geq0, 1<\xi<r-1.
	$
	For each $0<\varepsilon<r-\xi$, set
	$
	s_\varepsilon:=r-\varepsilon.
	$
	Assume that each $T_\alpha$
	is of weak type $(s_\varepsilon,s_\varepsilon)$ for every
	$0<\varepsilon<r-\xi$, $\mathcal T$ is also a $\mathcal{BO}$ operator with respect to $\mathfrak{B}$. Moreover, for every
	$0<\varepsilon<r-\xi$,
	\begin{align}
		\mathscr C_1^{(\varepsilon)}(\mathcal T)
		&\leq
		\sup_{\alpha\in\mathcal I}
		\mathscr C_1^{(\varepsilon)}(T_\alpha),
		\label{e7.c1}
		\\
		\mathscr C_2^{(\varepsilon)}(\mathcal T)
		&\lesssim
		\sup_{\alpha\in\mathcal I}
		\Bigl(
		\mathscr C_1^{(\varepsilon)}(T_\alpha)
		+
		\mathscr C_2^{(\varepsilon)}(T_\alpha)
		+
		\|T_\alpha\|_{
			L^{s_\varepsilon}(X,\mu)
			\to
			L^{s_\varepsilon,\infty}(X,\mu)}
		\Bigr).
		\label{e7.c2}
	\end{align}
	In particular,
	\[
	\sup_{0<\varepsilon<r-\xi}
	\left(
	\mathscr C_1^{(\varepsilon)}(\mathcal T)
	+
	\mathscr C_2^{(\varepsilon)}(\mathcal T)
	\right)
	<\infty.
	\]
\end{theorem}

\begin{proof}
	Fix $0<\varepsilon<r-\xi$ and set
	$
	s:=s_\varepsilon=r-\varepsilon.
	$
	We verify conditions $(T1)$ and $(T2)$ for the fixed exponent $s$.
	
	To prove $(T1)$, fix $B_0\in\mathfrak B$ and set
	\[
	h:=f\mathbf I_{X\setminus B_0^{[1]}}.
	\]
	For any $x,y\in B_0$, we have
	\begin{align*}
		|\mathcal Th(x)-\mathcal Th(y)|
		&\leq
		\sup_{\alpha}
		\bigl|
		|T_\alpha h(x)|-|T_\alpha h(y)|
		\bigr|
		\\
		&\leq
		\sup_{\alpha}
		|T_\alpha h(x)-T_\alpha h(y)|
		\\
		&\leq
		\sup_{\alpha}
		\mathscr C_1^{(\varepsilon)}(T_\alpha)
		\langle f\rangle_{B_0,s}^{*}.
	\end{align*}
	Hence
	\[
	\mathscr C_1^{(\varepsilon)}(\mathcal T)
	\leq
	\sup_{\alpha}
	\mathscr C_1^{(\varepsilon)}(T_\alpha).
	\]
	
	Before proving $(T2)$, we record a simple consequence of $(T1)$
	and the weak-type estimate. Suppose that $B,D\in\mathfrak B$,
	\[
	\mu(D)\leq K\mu(B),
	\]
	and
	\[
	v=u\mathbf I_{D\setminus B^{[1]}}.
	\]
	Then, for $x\in B$,
	\begin{equation}\label{e7.local}
		|T_\alpha v(x)|
		\lesssim
		K^{1/s}
		\left(
		\mathscr C_1^{(\varepsilon)}(T_\alpha)
		+
		\|T_\alpha\|_{
			L^s(X,\mu)\to L^{s,\infty}(X,\mu)}
		\right)
		\langle u\rangle_{D,s}.
	\end{equation}
	Indeed, if $B'\supset B$ and
	$\mu(B')\leq2\mu(B)$, then the two-balls relation gives
	$B'\subset B^{[1]}$, and hence
	$\langle v\rangle_{B',s}=0$. If
	$\mu(B')>2\mu(B)$, then
	\[
	\langle v\rangle_{B',s}
	\leq
	K^{1/s}\langle u\rangle_{D,s}.
	\]
	Thus
	\[
	\langle v\rangle_{B,s}^{*}
	\lesssim
	K^{1/s}\langle u\rangle_{D,s}.
	\]
	By the weak-type $(s,s)$ estimate, there exists $y\in B$ such
	that
	\[
	|T_\alpha v(y)|
	\lesssim
	K^{1/s}
	\|T_\alpha\|_{
		L^s(X,\mu)\to L^{s,\infty}(X,\mu)}
	\langle u\rangle_{D,s}.
	\]
	Combining this with $(T1)$ gives \eqref{e7.local}.
	
	We now prove $(T2)$. Fix $B_0\in\mathfrak B$ with
	$B_0^{[1]}\neq X$ and put
	\[
	\gamma
	:=
	\inf\left\{
	\mu(B): B\in\mathfrak B,\ B\supsetneq B_0
	\right\}.
	\]
	Choose $B_1\supsetneq B_0$ such that
	\[
	\gamma\leq\mu(B_1)<2\gamma.
	\]
	We claim that $B_1$ is admissible for $(T2)$ of $\mathcal T$.
	
	Set
	\[
	g:=f\mathbf I_{B_1^{[1]}\setminus B_0^{[1]}}
	\]
	and fix $x\in B_0$. For any $\delta>0$, choose $\alpha$ such that
	\[
	\mathcal Tg(x)
	\leq
	|T_\alpha g(x)|+\delta.
	\]
	Since $T_\alpha$ satisfies $(T2)$, there exists
	$B_2\supsetneq B_0$ such that
	\[
	\sup_{z\in B_0}
	\left|
	T_\alpha
	\bigl(
	u\mathbf I_{B_2^{[1]}\setminus B_0^{[1]}}
	\bigr)(z)
	\right|
	\leq
	\mathscr C_2^{(\varepsilon)}(T_\alpha)
	\langle u\rangle_{B_2^{[1]},s}.
	\]
	Since $\mu(B_2)\geq\gamma$ and
	$\mu(B_1)<2\gamma$, the hull property gives
	\[
	\mu(B_1^{[1]})
	\leq
	\mathcal C_0\mu(B_1)
	<
	2\mathcal C_0\mu(B_2).
	\]
	
	By subadditivity,
	\begin{align*}
		|T_\alpha g(x)|
		\leq
		\left|T_\alpha \bigl( g\mathbf I_{B_2^{[1]}\setminus B_0^{[1]}}
		\bigr)(x)
		\right|
		+
		\left|T_\alpha \bigl( g\mathbf I_{B_1^{[1]}\setminus B_2^{[1]}}
		\bigr)(x)
		\right|.
	\end{align*}
	The first term satisfies
	\begin{align*}
		\left|
		T_\alpha
		\bigl(
		g\mathbf I_{B_2^{[1]}\setminus B_0^{[1]}}
		\bigr)(x)
		\right|
		\leq
		\mathscr C_2^{(\varepsilon)}(T_\alpha)
		\langle g\rangle_{B_2^{[1]},s}
		\lesssim
		\mathscr C_2^{(\varepsilon)}(T_\alpha)
		\langle f\rangle_{B_1^{[1]},s}.
	\end{align*}
	For the second term, applying \eqref{e7.local} with
	$B=B_2$ and $D=B_1^{[1]}$ yields
	\begin{align*}
		&\left|
		T_\alpha
		\bigl(
		g\mathbf I_{B_1^{[1]}\setminus B_2^{[1]}}
		\bigr)(x)
		\right|
		\lesssim
		\left(
		\mathscr C_1^{(\varepsilon)}(T_\alpha)
		+
		\|T_\alpha\|_{
			L^s(X,\mu)\to L^{s,\infty}(X,\mu)}
		\right)
		\langle f\rangle_{B_1^{[1]},s}.
	\end{align*}
	Therefore,
	\begin{align*}
		\mathcal T
		\bigl(
		f\mathbf I_{B_1^{[1]}\setminus B_0^{[1]}}
		\bigr)(x)
		\lesssim
		\sup_\alpha
		\Bigl(
		\mathscr C_1^{(\varepsilon)}(T_\alpha)
		+
		\mathscr C_2^{(\varepsilon)}(T_\alpha)
		+
		\|T_\alpha\|_{
			L^s(X,\mu)\to L^{s,\infty}(X,\mu)}
		\Bigr)
		\langle f\rangle_{B_1^{[1]},s}
		+\delta.
	\end{align*}
	Letting $\delta\to0$ and taking the supremum over $x\in B_0$,
	we obtain
	\[
	\mathscr C_2^{(\varepsilon)}(\mathcal T)
	\lesssim
	\sup_\alpha
	\left(
	\mathscr C_1^{(\varepsilon)}(T_\alpha)
	+
	\mathscr C_2^{(\varepsilon)}(T_\alpha)
	+
	\|T_\alpha\|_{
		L^{s_\varepsilon}(X,\mu)
		\to L^{s_\varepsilon,\infty}(X,\mu)}
	\right).
	\]
	
	Finally, taking the supremum over
	$0<\varepsilon<r-\xi$ and using the uniform assumption gives
	\[
	\sup_{0<\varepsilon<r-\xi}
	\left(
	\mathscr C_1^{(\varepsilon)}(\mathcal T)
	+
	\mathscr C_2^{(\varepsilon)}(\mathcal T)
	\right)
	<\infty.
	\]
	Hence $\mathcal T$ is a $\mathcal{BO}$ operator in the sense of
	Definition~\ref{D2.6}.
\end{proof}

\begin{theorem}
	Suppose that $(X,\mu)$ is equipped with a ball-basis \(\mathfrak{B}\) and satisfies \(\mu(X)<\infty\). Assume that
	$1<p<\infty$, $0\leq\lambda<1$, $\theta\geq0$, and
	$1<\xi<p-1$. Then, for every $0<\varepsilon<p-\xi$,
	\begin{align*}
		\|T\|_{
			M^{p,\lambda}_{\theta,\xi}(X,\mu)
			\to M^{p,\lambda}_{\theta,\xi}(X,\mu)}
		\lesssim
		\mathscr C_G (T)\,
		\hat{\mathcal{C}}_{p,\xi,\lambda}.
	\end{align*}
	If, in addition, $\mathfrak{B}$ satisfies the Besicovitch
	condition, then
	\begin{align*}
		\|T\|_{
			M^{p,\lambda}_{\theta,\xi}(X,\mu)
			\to M^{p,\lambda}_{\theta,\xi}(X,\mu)}
		\lesssim
		\mathscr C_G(T)\,
		\eta^{-1}N_0^{1/\xi}
		\mathcal C_{p,\xi,\lambda}^{3}.
	\end{align*}
\end{theorem}

\subsection{Calderón-Zygmund operators}

A triple $(X,d,\mu)$ is called a \textbf{quasi-metric measure space} if 
$(X,\mu)$ is a measure space and 
\[
d:X\times X\longrightarrow [0,\infty)
\]
satisfies the following conditions:
\begin{enumerate}[(1)]
	\item $d(x_1,x_2)=0$ if and only if $x_1=x_2$;
	
	\item $d(x_1,x_2)=d(x_2,x_1)$ for all $x_1,x_2\in X$;
	
	\item there exists a constant $\gamma\geq 1$ such that
	\[
	d(x_1,x_2)
	\leq
	\gamma\bigl[d(x_1,x_3)+d(x_3,x_2)\bigr]
	\]
	for all $x_1,x_2,x_3\in X$.
\end{enumerate}

For $x_1\in X$ and $r>0$, the quasi-metric ball centered at $x_1$ with
radius $r$ is defined by
\[
B(x_1,r):=\{x_2\in X:d(x_1,x_2)<r\}.
\]
Throughout, we assume that every quasi-metric ball is measurable and
has positive finite measure, that is,
\[
0<\mu(B(x_1,r))<\infty.
\]

The measure $\mu$ is said to be a \textbf{doubling measure} if there
exists a constant $R\geq 1$ such that
\[
\mu(B(x_1,2r))
\leq
R\,\mu(B(x_1,r))
\]
for every $x_1\in X$ and $r>0$.

A quasi-metric measure space $(X,d,\mu)$ endowed with a doubling
measure $\mu$ is called a \textbf{space of homogeneous type}.

Let $\mathfrak{B}$ denote the family of all quasi-metric balls in $X$.
For a ball $B=B(x,r)\in\mathfrak{B}$, we write
\[
c(B):=x,
\qquad
r(B):=r,
\]
and, for $a>0$, define
\[
aB
:=
B\bigl(c(B),a\,r(B)\bigr).
\]

By iterating the doubling condition, for every integer $k\geq0$,
\[
\mu(2^kB)
\leq
R^k\mu(B).
\]
Consequently, for every $a\geq1$, choosing
$
k=\lceil\log_2 a\rceil,
$
we have
\[
aB\subseteq 2^kB,
\]
and hence
\begin{equation}
	\mu(aB)
	\leq
	\mu(2^kB)
	\leq
	R^k\mu(B)
	=
	R^{\lceil\log_2a\rceil}\mu(B).
	\label{doubling-dilation}
\end{equation}
Since
\[
\lceil\log_2a\rceil
\leq
1+\log_2a,
\]
it follows that
\begin{equation}
	\mu(aB)
	\leq
	R^{1+\log_2a}\mu(B)
	=
	R\,a^{\log_2R}\mu(B),
	\qquad a\geq1.
	\label{polynomial-growth}
\end{equation}

\begin{definition} 
	Let $(X,d,\mu)$ be a space of homogeneous type, where $d$ is a 
	quasi-metric with quasi-triangle constant $\gamma\geq 1$ and $\mu$ 
	is a doubling measure. For $x_1,x_2\in X$ with $x_1\neq x_2$, set 
	\[ 
	V(x_1,x_2):=\mu\bigl(B(x_1,d(x_1,x_2))\bigr). 
	\] 
	A measurable function 
	\[ 
	K:X\times X\setminus\{(x_1,x_1):x_1\in X\}\longrightarrow \mathbb{C} 
	\] 
	is called a \textbf{Calderón--Zygmund kernel} if there exist constants 
	$C>0$ and $\delta\in(0,1]$ such that the following conditions hold. 
	
	First, for all $x_1,x_2\in X$ with $x_1\neq x_2$, 
	\[ 
	|K(x_1,x_2)| 
	\leq 
	\frac{C}{V(x_1,x_2)}. 
	\] 
	
	Second, whenever 
	\[ 
	d(x_1,x_3) 
	\leq 
	\frac{1}{2\gamma}\,d(x_1,x_2), 
	\] 
	we have 
	\[ 
	|K(x_1,x_2)-K(x_3,x_2)| 
	\leq 
	\frac{C}{V(x_1,x_2)} 
	\left( 
	\frac{d(x_1,x_3)}{d(x_1,x_2)} 
	\right)^{\delta}. 
	\] 
	
	Third, whenever 
	\[ 
	d(x_2,y') 
	\leq 
	\frac{1}{2\gamma}\,d(x_1,x_2), 
	\] 
	we have 
	\[ 
	|K(x_1,x_2)-K(x_1,y')| 
	\leq 
	\frac{C}{V(x_1,x_2)} 
	\left( 
	\frac{d(x_2,y')}{d(x_1,x_2)} 
	\right)^{\delta}. 
	\] 
	
	A linear operator $T$, initially defined on bounded measurable 
	functions with bounded support, is called a 
	\textbf{Calderón--Zygmund operator} if $T$ extends to a bounded 
	operator on $L^2(X,\mu)$ and there exists a Calderón--Zygmund kernel 
	$K$ such that, for every boundedly supported function $f$ and every 
	$x_1\notin\operatorname{supp}f$, 
	\[ 
	Tf(x_1) 
	= 
	\int_X K(x_1,x_2)f(x_2)\,d\mu(x_2). 
	\] 
\end{definition}

\begin{theorem}\label{t7.5} 
	Let $(X,d,\mu)$ be a space of homogeneous type and let 
	$\mathfrak{B}$ be the ball-basis generated by $d$. 
	Suppose that $T$ is a Calderón--Zygmund operator,   
	then for every $1\leq s<\infty$, $T$ is a 
	$\mathfrak{BO}$-operator. 
\end{theorem} 

\begin{proof} 
	We verify conditions {\rm (T1)} and {\rm (T2)}. 
	Let $B\in\mathfrak{B}$ and $x_1,x_3\in B$. For $k\geq0$, set 
	\[ 
	E_k:=2^{k+1}B^{[1]}\setminus 2^kB^{[1]}. 
	\] 
	For $x_2\in E_k$, the geometry of quasi-metric balls yields 
	\[ 
	d(x_1,x_2)\simeq 2^k r(B^{[1]}), 
	\qquad 
	\frac{d(x_1,x_3)}{d(x_1,x_2)} 
	\lesssim 2^{-k}, 
	\] 
	and, by the doubling property, 
	\[ 
	V(x_1,x_2)\gtrsim \mu(2^{k+1}B^{[1]}). 
	\] 
	Hence, by the regularity condition of the kernel, 
	\[ 
	|K(x_1,x_2)-K(x_3,x_2)| 
	\lesssim 
	\frac{2^{-k\delta}} 
	{\mu(2^{k+1}B^{[1]})}. 
	\] 
	Therefore, 
	\begin{align*} 
		&\left| 
		T(f\mathbf{1}_{X\setminus B^{[1]}})(x_1) 
		- 
		T(f\mathbf{1}_{X\setminus B^{[1]}})(x_3) 
		\right| \\ 
		&\quad\lesssim 
		\sum_{k=0}^{\infty} 
		2^{-k\delta} 
		\frac{1}{\mu(2^{k+1}B^{[1]})} 
		\int_{2^{k+1}B^{[1]}}|f(x_2)|\,d\mu(x_2) \\ 
		&\quad\lesssim 
		\sum_{k=0}^{\infty} 
		2^{-k\delta} 
		\langle f\rangle_{B,s}^{[1]} 
		\lesssim 
		\langle f\rangle_{B,s}^{*}. 
	\end{align*} 
	Thus condition {\rm (T1)} holds. 
	
	Next, let $B'\in\mathfrak{B}$ with $B'^{[1]}\neq X$. 
	By the doubling property of the ball-basis, there exists 
	$B\supsetneq B'$ such that 
	\[ 
	\mu(B)\lesssim\mu(B'), 
	\] 
	and consequently 
	\[ 
	\mu(B^{[1]})\lesssim\mu(B'^{[1]}). 
	\] 
	For $x_1\in B'$ and $x_2\in B^{[1]}\setminus B'^{[1]}$, we have 
	\[ 
	V(x_1,x_2)\gtrsim \mu(B'^{[1]}). 
	\] 
	Using the size estimate of the kernel, 
	\begin{align*} 
		|T(f\mathbf{1}_{B^{[1]}\setminus B'^{[1]}})(x_1)| 
		&\lesssim 
		\frac{1}{\mu(B'^{[1]})} 
		\int_{B^{[1]}}|f(x_2)|\,d\mu(x_2) \\ 
		&\lesssim 
		\frac{1}{\mu(B^{[1]})} 
		\int_{B^{[1]}}|f(x_2)|\,d\mu(x_2) \\ 
		&\leq 
		\langle f\rangle_{B^{[1]},s}. 
	\end{align*} 
	Hence condition {\rm (T2)} also holds. Therefore, 
	$ T $ is a $\mathfrak{BO}$ operator. 
\end{proof}

\begin{theorem}
	Suppose that $(X,\mu)$ is equipped with a ball-basis \(\mathfrak{B}\) and satisfies \(\mu(X)<\infty\). Assume that
	$1<p<\infty$, $0\leq\lambda<1$, $\theta\geq0$, and
	$1<\xi<p-1$. Then, for every
	$0<\varepsilon<p-\xi$,
	\begin{align*}
		\|T\|_{M^{p,\lambda}_{\theta,\xi}(X,\mu)
			\to M^{p,\lambda}_{\theta,\xi}(X,\mu)}
		\lesssim
		\mathscr C_G(T)\,
		\hat{\mathcal{C}}_{p,\xi,\lambda}.
	\end{align*}
	If, in addition, the ball-basis $\mathfrak{B}$ satisfies the
	Besicovitch condition, then
	\begin{align*}
		\|T\|_{M^{p,\lambda}_{\theta,\xi}(X,\mu)
			\to M^{p,\lambda}_{\theta,\xi}(X,\mu)}
		\lesssim
		\mathscr C_G(T)\,
		\eta^{-1}N_0^{1/\xi}
		\mathcal C_{p,\xi,\lambda}^{3}.
	\end{align*}
\end{theorem}

\begin{proof}
	The result follows directly from Theorems \ref{t1.2}, \ref{t1.3}, and \ref{t7.5}.
\end{proof}

\medskip

\section*{Funding}

This work was supported by the Research Innovation Program for
Postgraduates of Xinjiang Uygur Autonomous Region
[grant number XJ2026G070] and the National Natural Science
Foundation of China [grant number 12461021].

\end{document}